\documentclass[11pt]{article}
\usepackage{authblk}
\usepackage{csvsimple}
\usepackage[margin=1in]{geometry}
\usepackage{amsmath,amsfonts,amssymb,amsthm}
\usepackage{graphicx}
\usepackage{enumerate}
\usepackage{csvsimple}
\usepackage{bbm}
\usepackage{verbatim}
\usepackage{hyperref,color}
\usepackage[capitalize,nameinlink]{cleveref}
\usepackage[dvipsnames]{xcolor}
\hypersetup{
	colorlinks=true,
	pdfpagemode=UseNone,
    citecolor=OliveGreen,
    linkcolor=NavyBlue,
    urlcolor=Magenta,
	pdfstartview=FitW
}
\usepackage{mathtools}
\usepackage{appendix}
\crefname{claim}{Claim}{Claims}
\crefname{lemma}{Lemma}{Lemmas}
\crefname{appsec}{Appendix}{Appendices}
\crefname{lemma}{Lemma}{Lemmas}
\crefname{theorem}{Theorem}{Theorems}
\crefname{definition}{Definition}{Definitions}
\crefname{fact}{Fact}{Facts}
\crefname{claim}{Claim}{Claims}
\crefname{proposition}{Proposition}{Propositions}
\usepackage{tikz}
\usepackage{mathrsfs}
\usepackage{algorithm}
\usepackage{algpseudocode}
\algnewcommand\algorithmicinput{\textbf{Input:}}
\algnewcommand\algorithmicoutput{\textbf{Output:}}
\algnewcommand\Input{\item[\algorithmicinput]}
\algnewcommand\Output{\item[\algorithmicoutput]}
\usepackage{array}
\usepackage{caption}
\newcommand{\hatfp}{(\hat{X},\hat{Y})}
\newcommand{\tilfp}{(\tilde{X},\tilde{Y})}
\theoremstyle{plain}
\newtheorem{theorem}{Theorem}[section]
\newtheorem{proposition}[theorem]{Proposition}
\newtheorem{lemma}[theorem]{Lemma}

\newtheorem{claim}[theorem]{Claim}

\newtheorem{corollary}[theorem]{Corollary}

\crefname{theorem}{Theorem}{Theorems}
\crefname{lemma}{Lemma}{Lemmas}
\crefname{claim}{Claim}{Claims}
\crefname{proposition}{Proposition}{Propositions}

\usepackage{cleveref}

\usepackage{titlesec}

\titleclass{\subsubsubsection}{straight}[\subsection]
\newcounter{subsubsubsection}[subsubsection]

\renewcommand\thesubsubsubsection{\thesubsubsection.\arabic{subsubsubsection}}

\titleformat{\subsubsubsection}
  {\normalfont\normalsize\bfseries}{\thesubsubsubsection}{1em}{}
\titlespacing*{\subsubsubsection}
  {0pt}{3.25ex plus 1ex minus .2ex}{1.5ex plus .2ex}
\usepackage[utf8]{inputenc}
\usepackage{newunicodechar}
\usepackage{csvsimple}

\newunicodechar{α}{\ensuremath{\alpha}}
\theoremstyle{definition}
\newtheorem{definition}[theorem]{Definition}

\newtheorem*{assumption*}{Assumption}

\theoremstyle{remark}
\newtheorem{remark}[theorem]{Remark}

\usepackage{dsfont}
\usepackage{booktabs}

\newcommand{\E}{\mathbb{E}}
\newcommand{\Var}{\mathrm{Var}}

\DeclareMathOperator*{\argmin}{arg\,min}

\newcommand{\N}{\mathbb{N}}
\newcommand{\Z}{\mathbb{Z}}

\newcommand{\R}{\mathbb{R}}

\newcommand{\p}{\mathbb{P}}
\newcommand{\Exp}{\mathrm{Exp}}

\newcommand{\poi}{\text{Poi}}

\newcommand{\opt}{\mathrm{opt}}
\usepackage{todonotes}

\makeatletter
\providecommand{\leftsquigarrow}{\mathrel{\mathpalette\reflect@squig\relax}}
\newcommand{\reflect@squig}[2]{\reflectbox{$\m@th#1\rightsquigarrow$}}
\makeatother

\usepackage[
  separate-uncertainty = true,
  multi-part-units = repeat
]{siunitx}
\usepackage[maxbibnames=99,backend=biber,style=alphabetic]{biblatex}
\title{Improved Recovery of Planted Spanning Trees and Perfect Matchings via Noisy Maximum Likelihood}
\author[1]{Zongchen Chen}
\author[2]{Souvik Dhara}
\author[1]{Aditya Lonkar}
\affil[1]{Department of Computer Science, Georgia Institute of Technology}
\affil[2]{H. Milton Stewart School of Industrial and Systems Engineering, Georgia Institute of Technology}
\date{\today}

\begin{document}

\maketitle
\begin{abstract}
We study the problem of recovering planted subgraphs from sparse graph families in Erd\H{o}s--R\'enyi random graphs. In this setup, we have a labeled sparse graph family $\mathcal{H}_n$, and a member $H_n\in\mathcal{H}_n$ is chosen uniformly at random. We observe a sparse Erd\H{o}s--R\'enyi random graph $G(n,\frac{c}{n})$ for some fixed $c>0$ along with the planted graph $H_n$, and the objective is to recover as many edges of the planted graph as possible by outputting a member $\hat{H}_n\in \mathcal{H}_n$. We develop a novel estimator that we call the Noisy Maximum Likelihood Estimator (NMLE) and establish exact asymptotic fractional recovery guarantees for spanning trees and perfect matchings. Our analysis involves an asymptotic local characterization of the NMLE. 
\end{abstract}

\newpage
\tableofcontents
\newpage

\section{Introduction}
\label{sec:introduction}
The \emph{planted subgraph problem} asks how much of a hidden combinatorial structure can be reconstructed from noisy observations that depend on it. Let $\mathcal H_n$ be a family of labeled subgraphs of the complete graph $K_n$, and choose $H_n^\star$ uniformly from $\mathcal H_n$. Conditional on $H_n^\star$, we observe independent random variables $\{w(e):e\in E(K_n)\}$ with
\begin{equation} \label{eq:model}
      w(e)\sim
    P_n,  \quad\text{if } e\in E(H_n^\star),\quad \text{and} \quad  
    w(e)\sim Q_n,  \quad \text{if } e\notin E(H_n^\star), 
\end{equation}
where $P_n$ and $Q_n$ are two prescribed probability distributions. The planted graph $H_n^\star$ is hidden, and the task is to construct an estimator $\hat H_n\in\mathcal H_n$ from the observed values of $\{w(e): e\in E(K_n)\}$. The accuracy of the estimator can be measured by the fractional overlap
\begin{equation} \label{eq:overlap}
  r_{H_n^\star}(\hat H_n)
  :=\frac{|E(\hat H_n)\cap E(H_n^\star)|}{|E(H_n^\star)|}.
\end{equation}
The goal is to obtain estimators that can achieve 
\emph{partial recovery} with
$\liminf_{n\to\infty}\mathbb E[r_{H_n^\star}(\hat H_n)]>0$, or 
\emph{almost exact recovery} with
$\mathbb E[r_{H_n^\star}(\hat H_n)]\to1$, or
\emph{exact recovery} with
$\mathbb P(\hat H_n=H_n^\star)\to1$, as $n \to \infty$. 
Two classical families of problems have shaped much of the rich literature on planted subgraph recovery: planted clique and its variants, where $H_n^\star$ is a clique, and community detection in the stochastic block model, where $H_n^\star$ can be represented as a complete partite graph. Both Bernoulli and Gaussian observation models have been extensively studied. These problems have driven a rich development characterizing the regimes of statistical impossibility, statistically possible recovery with evidence of computational hardness, and recovery by efficient algorithms; we refer readers to the following surveys for an overview~\cite{Abbe2018,WuXu2023,Lugosi2017,Mossel2023,MassoulieStephan2023}.

In both these classes, the planted subgraph is dense. Recovery of sparse planted structures is much less understood, but has attracted increasing attention in recent years.
Examples include planting a perfect matching~\cite{moharrami2021planted,DingWuXuYang2023}, a spanning tree~\cite{MoharramiMooreXu2025}, a Hamiltonian cycle~\cite{BagariaEtAl2020}, a nearest-neighbor graph~\cite{DingWuXuYang2020}, a path or tree on a subset of the vertices~\cite{MassoulieStephanTowsley2019}, or a $k$-factor~\cite{GaudioSandonXuYang2025}.
For sparse planted subgraphs, the aggregate signal at a typical vertex $v$ from planted edges $\sum_{e\in E(H^\star):\,v\in e} w_e$ is of constant order and comparable to that from unplanted edges $\sum_{e\notin E(H^\star):\,v\in e} w_e$, making it challenging to distinguish planted from unplanted edges incident to $v$.
For general families $\mathcal H_n$ satisfying suitable sparsity conditions, \cite{HouLiu2026} show that outside a multiplicative margin around the first-moment threshold, the maximum likelihood estimator (MLE) achieves almost exact recovery above the threshold. In contrast, almost exact recovery is impossible below the threshold.
Although broadly applicable, these guarantees neither capture the finer phase transitions known for specific planted structures nor determine the associated recovery curves.

More precise structure-specific results have been obtained for planted perfect matchings and spanning trees, which are also the focus of this work.
For the complete bipartite model with $P_n=\operatorname{Exp}(\lambda)$ and $Q_n=\operatorname{Exp}(1/n)$, \cite{moharrami2021planted} proved a phase transition in the performance of the MLE at $\lambda=4$ in the sense that the MLE achieves almost exact recovery for $\lambda\ge4$, while its expected fractional overlap converges to a constant strictly less than $1$ for $\lambda<4$. 
Subsequently, \cite{DingWuXuYang2023} showed that $\lambda=4$ is indeed the information-theoretic threshold for almost exact recovery and that the asymptotic error for any estimator scales as $\exp(-\Theta(\varepsilon^{-1/2}))$ when $\lambda=4-\varepsilon$ and $\varepsilon$ is small. 
The latter resolved a cavity method-based prediction of \cite{SemerjianSicuroZdeborova2020} about the \emph{infinite-order phase transition} for the recovery achieved by the MLE. 
Interestingly, \cite{DingWuXuYang2023} also noted a different behavior if $P_n=\operatorname{Ber}(1)$ and $Q_n=\operatorname{Ber}(c/n)$, which is equivalent to planting a perfect matching inside a bipartite Erd\H{o}s--R\'enyi random graph. They show that, for $c = 1+\varepsilon$, the asymptotic error of the MLE lies between $\Omega(\varepsilon^8)$ and $O(\varepsilon)$, ruling out an infinite-order transition in this setting (see \cite[Remark 2]{DingWuXuYang2023}).
Recently, \cite{GaudioSandonXuYang2025} analyzed a degree-based pruning algorithm for the Bernoulli model with a planted $k$-factor and, in particular, obtained a lower bound on perfect matching recovery for any $c>0$.
For spanning trees, the recent work~\cite{MoharramiMooreXu2025} analyzes the MLE in the exponential model, which, in this case, reduces to the minimum spanning tree (MST) estimator.
For the Bernoulli model, the performance of the MLE remains an open question to the best of our knowledge.

\paragraph*{Our Approach and Contributions.}
In this paper, we consider the planted spanning tree and perfect matching problems with $P_n=\operatorname{Ber}(1)$ and $Q_n=\operatorname{Ber}(c/n)$, and characterize the fractional recovery achieved by an adapted version of the MLE for all $c>0$. Unlike the likelihood function for the exponential model, the likelihood function for the Bernoulli model is flat: for any family $\mathcal{H}_n$ whose elements each have exactly $m_n$ edges, the likelihood of a candidate $H\in \mathcal{H}_n$ is
\begin{align}
\label{eq:postdist_1}
    \mathbb P(G\mid H^\star=H)
=\mathbf 1_{\{H\subseteq G\}}\,
\Big(\frac{c}{n}\Big)^{|E(G)|-m_n}\Big(1-\frac{c}{n}\Big)^{\binom n2-|E(G)|} \quad \propto \mathbf 1_{\{H\subseteq G\}}.
\end{align}
For this reason, the interpretation of the MLE is not clear, as every candidate $H\in \mathcal{H}_n$ contained in $G$ has the same positive likelihood.
Our idea is to introduce additional independent randomness into the observed graph $G$. Let $\{\eta_e: e\in E(G)\}$ be i.i.d.\ random variables drawn from a continuous distribution of our choice, independently of $G$ and $H^\star$, and define the \emph{noisy maximum likelihood estimator} (NMLE) by
\begin{equation} \label{eq:defn-noinsy-mle}
      \hat H^{\mathrm{NMLE}}
  =\underset{H\in\mathcal H_n: E(H)\subseteq E(G)}{\arg\min}
    \sum_{e\in E(H)}\eta_e.
\end{equation}
The minimizer is almost surely unique. The auxiliary weights thus specify how to break ties among likelihood maximizers. For the two problems under consideration, this estimator yields either a minimum spanning tree or a minimum-weight perfect matching, both of which are efficiently computable. Our results characterize the limiting expected fractional overlap of $\hat H^{\mathrm{NMLE}}$ for both the planted spanning tree problem (\cref{thm:main-STrecov}) and the planted perfect matching problem (\cref{thm:main-PMrecov}). 

\begin{figure}[t]
    \centering
    \includegraphics[width=\linewidth]{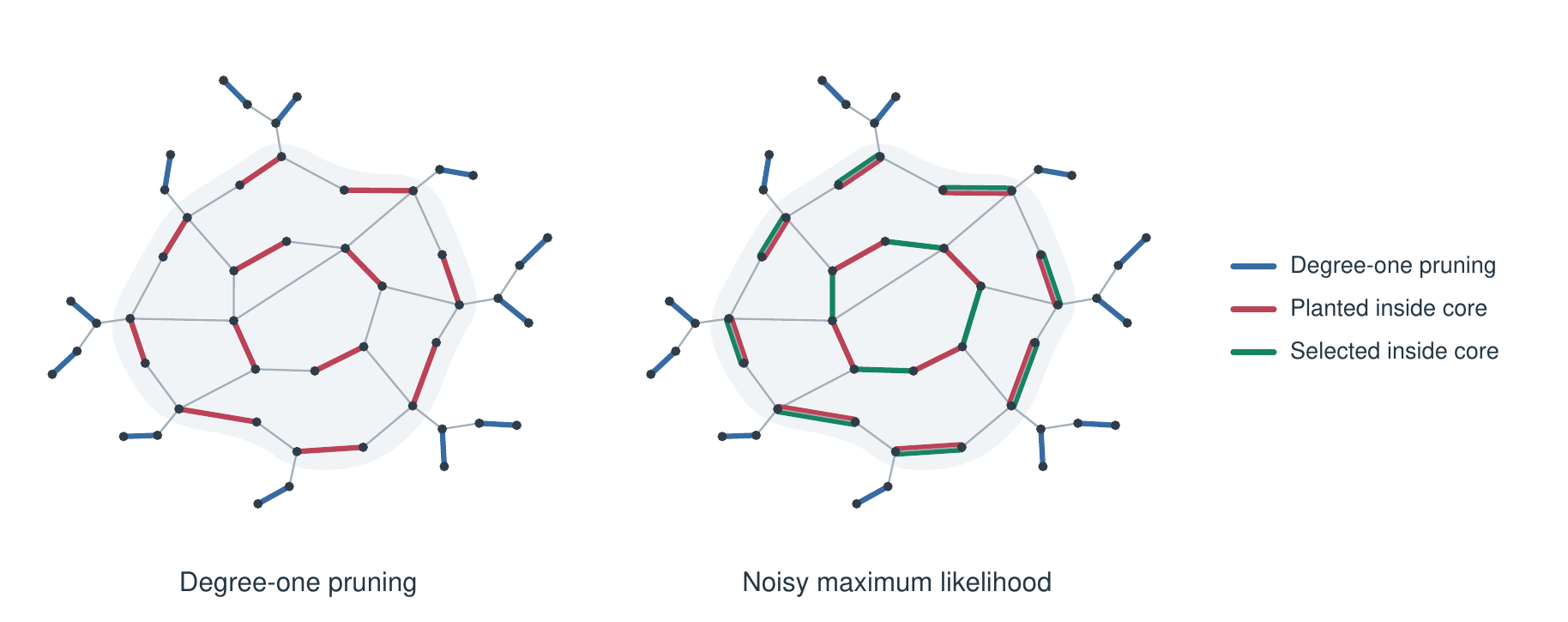}
    \caption{Degree-one pruning identifies the blue edges. Inside the shaded Karp--Sipser core, red marks planted edges and green marks NMLE selections.}
    \label{fig:prune-vs-nmle}
\end{figure}

For the planted perfect matching, \cref{thm:main-PMrecov} gives a strict improvement over the recovery guarantee of~\cite{GaudioSandonXuYang2025} for every $c>1$. To see why, recall that the estimator in~\cite{GaudioSandonXuYang2025} iteratively selects a degree-one vertex, adds its unique incident edge to the estimator, and deletes both endpoints. This is the first phase of the well-known Karp--Sipser greedy algorithm~\cite{KarpSipser1981}, which leaves the edges inside the \emph{Karp--Sipser core} untouched. NMLE contains every edge selected by degree-one pruning because, at each step, the leaf's unique incident edge is forced in every perfect matching of the graph. It achieves additional recovery by correctly selecting some of the planted edges inside the core. See the illustration in \cref{fig:prune-vs-nmle}. Near the threshold, with $c=1+\varepsilon$, the fraction of planted edges not identified by the degree-one pruning is $4\varepsilon^2+ o(\varepsilon^2)$, while the NMLE recovery formula suggests an error of about $\mu\varepsilon^2 + o(\varepsilon^2)$, with a value of $\mu \approx 1.2511$ computed through numerical experiments.  
This sharpens the upper bound on the minimum error achievable by any estimator.
For the planted spanning tree, \cref{thm:main-STrecov} shows that there is no transition to almost exact recovery at any positive value of $c$ for the NMLE, and the recovery error is $\frac{c}{2}+o(c)$ as $c\to0$. The absence of a positive threshold is consistent with~\cite{MoharramiMooreXu2025}. 

A key advantage of NMLE is that it can be analyzed using the \emph{local weak convergence} framework. This approach builds on Aldous's~\cite{Aldous2001} famous solution of the unplanted random assignment problem, which resolved a conjecture of M{\'e}zard and Parisi~\cite{MezardParisi1985}. The framework has since been used to analyze planted subgraph problems~\cite{moharrami2021planted,MoharramiMooreXu2025}. A further advantage of NMLE is that its definition does not depend on the choice of the background random graph in which the matching is planted. In a sparse Erd\H{o}s--R\'enyi background graph, isolated vertices acquire degree one when the planted perfect matching is added, allowing the degree-one estimator to identify their planted edges~\cite{GaudioSandonXuYang2025}. With a $3$-regular background graph, for instance, there are no degree-one vertices from which pruning can start. NMLE still produces a candidate perfect matching in this setting, and our analysis provides a framework for studying a wider class of background random graph models.

For the planted perfect matching, a key difficulty lies in proving existence and uniqueness of a solution to the associated recursive distributional equations (RDEs). This was also a challenge in the  exponential model~\cite{moharrami2021planted}, where the authors reduced the RDEs to a system of ordinary differential equations (ODEs) with a single free initial parameter and identified the unique value satisfying the boundary conditions at infinity. In the sparse Bernoulli model, this approach does not apply. Instead, we first use the Schauder-Tychonoff theorem~\cite{schauder1930fixpunktsatz} to establish existence for a truncated version of the RDEs, then remove the truncation using tightness and weak convergence. We prove uniqueness separately using the optimal matching on the limiting tree and exponential tail bounds for the messages.

\paragraph*{Organization.} We state our results in \cref{subsec:mainresults} and outline our proof ideas in \cref{subsec:proofoverview}. We discuss our results for planted spanning trees in \cref{sec:planted_ST_Bern_0thlocal} and for planted perfect matchings in \cref{sec:planted_PM_Bern_0thlocal}.
 Finally, we summarize our results in \cref{sec:conclusion}.

\subsection{Main Results}
\label{subsec:mainresults}
We now state the results formally. Recall the model in \eqref{eq:model} with $P_n=\text{Ber}(1)$ and $Q_n=\text{Ber}(c/n)$, and the fractional overlap $r_{H_n^\star}$ defined in \eqref{eq:overlap}.
Consider the planted spanning tree problem, where~$\mathcal{H}_n$ is the set of labeled spanning trees on $\{1,\dots,n\}$. Let ${H}_{n,\opt}^{ST}$ denote the NMLE defined in \eqref{eq:defn-noinsy-mle} for this family.

\begin{figure}[H]
    \centering
    \includegraphics[width=.6\textwidth]{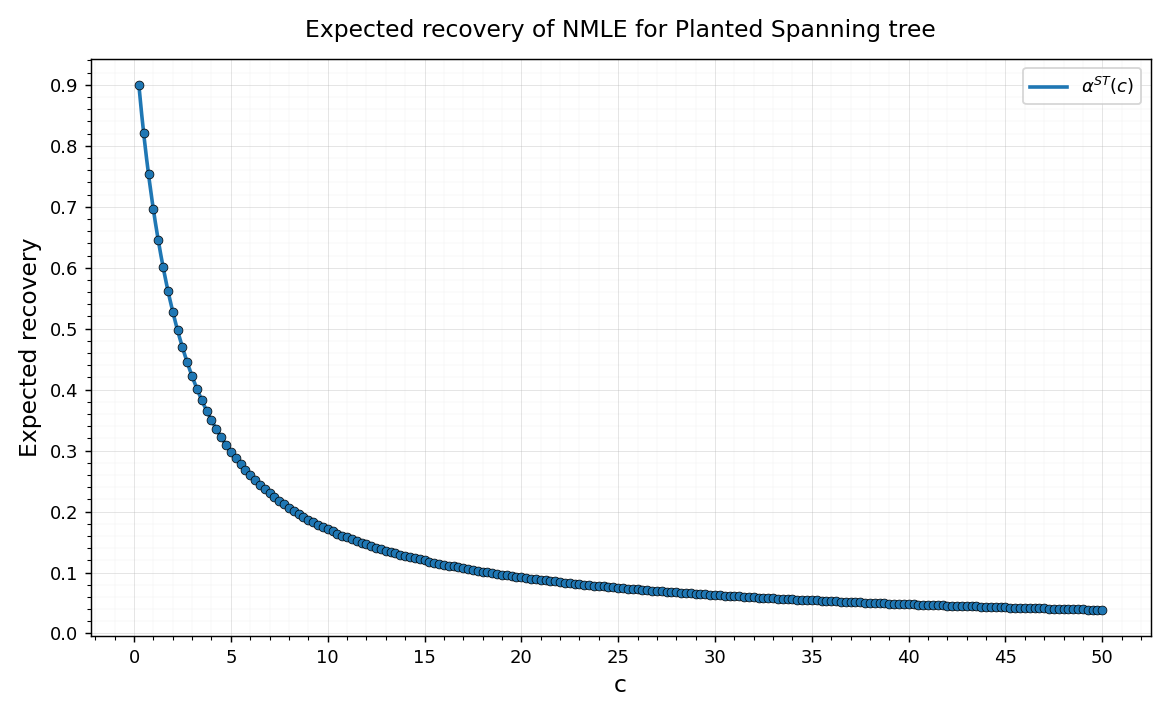}
    \caption{Expected fractional recovery of the NMLE for the planted spanning tree.}
    \label{fig:ST_NMLE_recov_intro}
\end{figure}

\begin{theorem}
\label{thm:main-STrecov}
For the planted spanning tree problem and for each fixed $c>0$,
\begin{align*}
    \lim_{n\to\infty}\E[r_{H_n^\star}({H}_{n,\opt}^{ST})] = \alpha^{ST}(c) := \int_0^1 [1-(1-p_B(w))(1-p_U(w))]\,dw,
\end{align*}
where the pair $(p_U(w),p_B(w))$ is the coordinatewise smallest solution $(y(w),z(w))\in[0,1]^2$ of
\begin{align}
    y(w)&=(1-w+wy(w))e^{-w(1-z(w))}e^{-cw(1-y(w))}, \label{eqn:extinction_3}\\
    z(w)&=e^{-w(1-z(w))}e^{-cw(1-y(w))}, \label{eqn:extinction_4}
\end{align}
for each $w\in[0,1]$. See \cref{fig:ST_NMLE_recov_intro} for the plot of $\alpha^{ST}(c)$ w.r.t. $c$.
\end{theorem}
For spanning trees, the distribution of the NMLE does not depend on the choice of the continuous distribution for the i.i.d.~auxiliary weights $\{\eta_e: e\in E(G)\}$. Indeed, Kruskal's algorithm constructs the MST using only the ordering of the edge weights. Conditional on $G$, this ordering is a uniformly random permutation of $E(G)$ for any such distribution, so we may take the weights to be uniform on $[0,1]$ without loss of generality.

\begin{remark}
This is the first such result for planted spanning tree recovery in the Bernoulli weight setting. Moharrami, Moore, and Xu~\cite{MoharramiMooreXu2025} analyzed the asymptotic expected fractional recovery of the MLE in the case where $Q_n'(0)=\Theta(\frac{1}{n})$, and their result does not directly apply here. This is simply because, in the Bernoulli setting, $Q_n(\cdot)$ is a discrete distribution and hence does not obey the density assumption above. The local weak limit for the unplanted edge weights in their setting is a Poisson process of intensity $1$, whereas in this setting the local weak limit for the unplanted part is a $\poi(c)$ random variable with each edge interpreted as having the same weight.
\end{remark}
Before stating the result for the planted perfect matching, we define the recursive distributional equations (RDEs) that characterize asymptotic recovery. 
Fix $c>1$.
Let $\rho=\rho(c)$ be the smallest solution in $(0,1)$ to the fixed-point equation $\rho=e^{-c(1-\rho)}$.
Let $\mathcal{P}(\R)$ denote the set of Borel probability measures on $\R$, and let $(X^*,Y^*)$ be real-valued random variables whose marginal laws form the unique pair in $\mathcal{P}(\R)\times\mathcal{P}(\R)$ solving the following RDEs in $(X,Y)$:
\begin{align}
    X&\overset{d}{=}\min\Big\{\eta_{1,1}-Y_{1,1},\ \ \min_{1\leq j\leq N}\{\eta_{1,j+1}-X_{1,j}\}\Big\},\label{eqn_fp3-1}\\
    Y&\overset{d}{=}\min_{1\leq j\leq N'}\{\eta_{2,j}-X_{2,j}\}, \label{eqn_fp4-1}
\end{align}
where the $X_{i,j}$'s are independent copies of $X$, $Y_{1,1}$ is an independent copy of $Y$, and the $\eta_{i,j}$'s are i.i.d.~with the $\Exp(1)$ distribution. The variable $N$ has the $\text{Poi}(c(1-\rho))$ distribution, and $N'$ has the same distribution conditioned to be at least one; $N$ and $N'$ are independent. All inputs on the right-hand sides are mutually independent.

It is by no means obvious whether the RDEs \eqref{eqn_fp3-1} and \eqref{eqn_fp4-1} have a solution and, if so, whether it is unique.
We establish existence and uniqueness in the following proposition.
\begin{proposition}
\label[proposition]{prop:intro-exist-unique}
    There exists a unique solution $(\hat{X},\hat{Y})$ to the RDEs \eqref{eqn_fp3-1} and \eqref{eqn_fp4-1}.
\end{proposition}
Prior work \cite{moharrami2021planted} also established existence and uniqueness for a different system of RDEs in the exponential model. However, their approach does not carry over to the sparse Bernoulli model. Our proof of \cref{prop:intro-exist-unique} introduces new ideas, including an application of the Schauder--Tychonoff fixed-point theorem, and may find applications in the analysis of more general RDEs.
We outline the proof in \cref{subsec:existenceuniquenessPM} and provide the complete proof in \cref{appendix_RDEPMexistence}.

To provide intuition for the above RDEs, we fix a root $\phi$ in the graph and observe its limiting local distribution, denoted by $T_{\infty}^{PM}$, as $n\rightarrow \infty$. The root $\phi$ has $\poi(c)$ unplanted children and one planted child. The unplanted nodes have the same descendant distribution as $\phi$. The planted child has the same descendant distribution except that it has no planted child of its own. Further, all the edge weights are drawn independently from the law of $\eta\sim \Exp(1)$.  On $T_{\infty}^{PM}$, for any node $v$, we define $Z_v$ to be the weight of the minimum-weight perfect matching on the nodes of its subtree in $T_{\infty}^{PM}$. We pretend that $Z_v\neq +\infty$ as described in \cite{moharrami2021planted} and \cite{aldous2004objective}, following the advice to ``continue in the brave tradition of physical scientists''. Writing $Z_v$ recursively in terms of its children $v_1,...,v_k$ and assuming independence between $Z_{v_i}$ and $Z_{v_j}$ for $i\neq j$, we get that 
\begin{align}
    Z_v-\bar{Z_v}=\min\{\min_{i\leq k} \{\eta_i- (Z_{v_i}-\bar{Z_{v_i}})\},+\infty\},
\end{align}
where $\bar{Z_v}$ is defined to be the weight of the minimum-weight perfect matching in the subtree of $v$ excluding $v$, and we define $\min\{\emptyset,\infty\}=\infty$. Further, $+\infty$ is the value assigned to the L.H.S. variable when $v$ has no children. This automatically forces the parent of $v$ (which exists as $v$ has to be a planted child) to pick $v$ as its partner in the minimum perfect matching. As it turns out, $Z_v-\bar{Z_v}$ can be chosen to be a consistent random variable on the extended real line $\mathbb{R}\cup\{-\infty,+\infty\}$ depending on whether $v$ has a planted child or not;  $Z_v-\bar{Z_v}:=X_v$ if $v$ has a planted child and $Z_v-\bar{Z_v}:=Y_v$ if $v$ does not have a planted child. That is, the law of $Z_v-\bar{Z_v}$ is only a function of whether $v$ has a planted child or not. Finally,  \eqref{eqn_fp3-1} and \eqref{eqn_fp4-1} are the corresponding equations for the conditionally finite laws of $X_v$ and $Y_v$; the other part of the RDE corresponds to the probability mass of $X_v$ and $Y_v$ in the set $\{-\infty,+\infty\}$, which captures the contribution to the recovery of the degree-$1$ estimator (as described in~\cite{GaudioSandonXuYang2025}).

We now state our main result for the planted perfect matching problem. Let $\mathcal{H}_n$ be the set of labeled perfect matchings on $\{1,\dots,n\}$, with $n$ even. Let ${H}_{n,\opt}^{PM}$ denote the NMLE defined in \eqref{eq:defn-noinsy-mle} for this family.
\begin{theorem}
\label{thm:main-PMrecov}
For the planted perfect matching problem and for each fixed $c>1$,
\begin{multline}
    \label{eq:perfect-matching-rec}
    \lim_{n\rightarrow\infty} \E[r_{H_n^\star}({H}_{n,\opt}^{PM})] = \alpha^{PM}(c) \\
    := 1-(1-\rho(c))^2 + (1-\rho(c))^2 \cdot \int_{0}^{\infty}\int_{-\infty}^{\infty} \bar{F}_{Y^*}(x-t) e^{-x} f_{Y^*}(t)\,dt\,dx,
\end{multline} 
where $Y^*$ is the second component of the unique solution in law to \eqref{eqn_fp3-1}, \eqref{eqn_fp4-1}, $f_{Y^*}$ is its density, and $\bar{F}_{Y^*}(s)=\mathbb P(Y^*>s)$ is its survival function.
\end{theorem}

\begin{figure}[H]
    \centering
    \includegraphics[width=.6\textwidth]{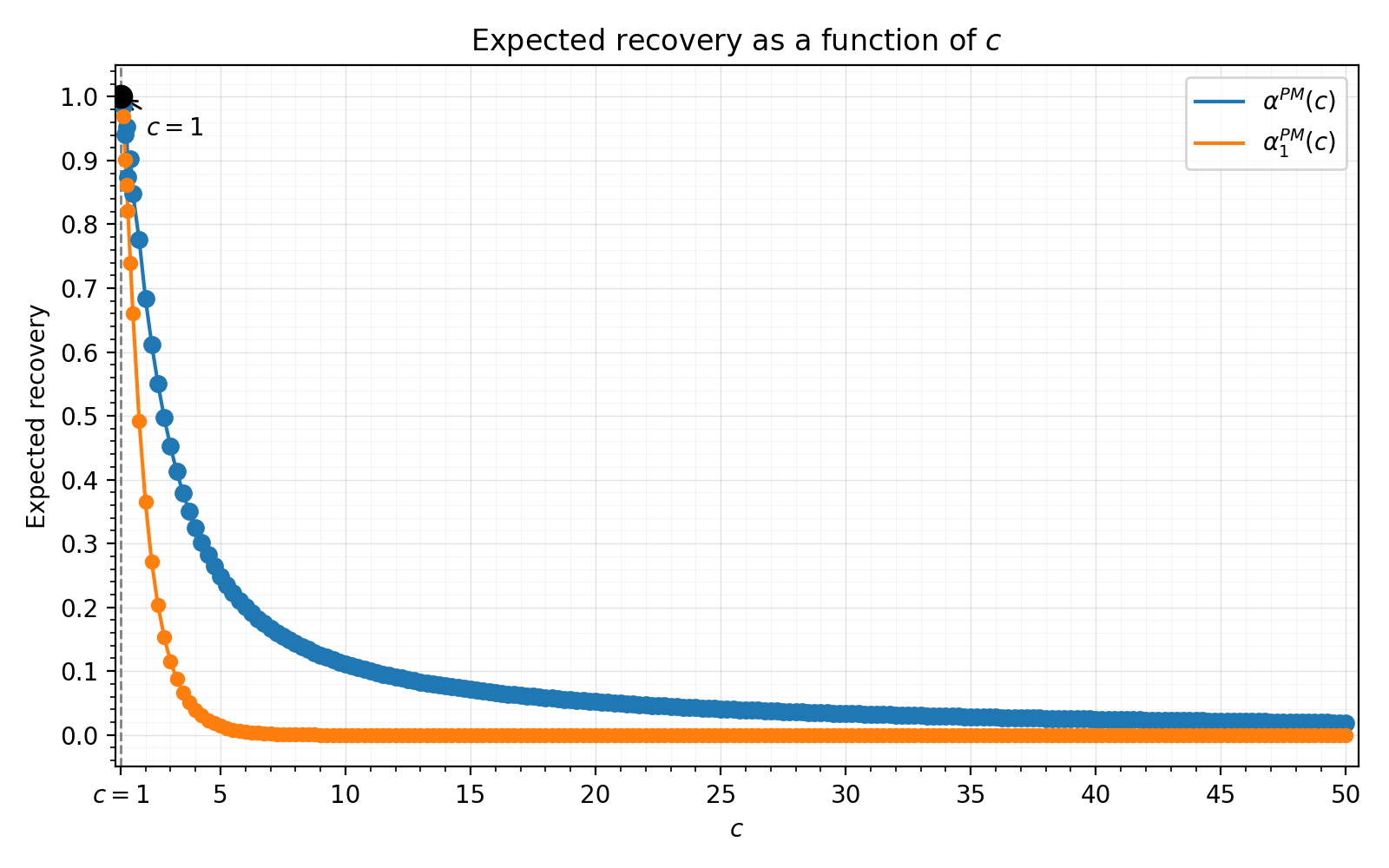}
    \caption{Expected fractional recovery of the NMLE for the planted perfect matching. $\alpha_1^{PM}(c)$ denotes the recovery of the degree-$1$ estimator analyzed in \cite{GaudioSandonXuYang2025}.}
    \label{fig:PM_NMLE_recov_intro}
\end{figure}

The expected fractional recovery of the degree-$1$ estimator analyzed in \cite{GaudioSandonXuYang2025} is $\alpha_1^{PM}(c) = 1-(1-\rho(c))^2$. The last term in \eqref{eq:perfect-matching-rec} is strictly positive, so the NMLE recovers an additional fraction of the planted edges compared with the degree-$1$ estimator. See \cref{fig:PM_NMLE_recov_intro}.

\begin{remark}
The related planted geometric matching problem has been extensively studied in recent years~\cite{kunisky2022strong, wang2022random, wee2026geometric, fan2026bayesian}. However, in this setting the nodes of the graph are embedded in some metric space (typically, $\R^d$ for some $d$), which introduces correlations in the edge weights (given by some function of distances between the points). Hence, their results do not translate to the problems studied in this work.

\end{remark}

\subsection{Proof Overview}
\label{subsec:proofoverview}

We lay out the steps needed to prove our final results for the expected fractional recovery of the NMLE. 
For the analysis, we use the framework of local weak convergence~\cite{aldous2004objective, van2024random}.
The reader can refer to \cref{appendix_section:localweakconvergence} for more details. 
The idea of local weak convergence is to observe local neighborhoods around a (uniformly) random root $v$ of the graph $G_n=(V_n,E_n)$ and show that the distribution of these local neighborhoods converges to some limit in a weak sense. More specifically, consider the weighted graph $G_n$ with a root $v$ chosen uniformly at random and denote it by $(G_n,w_n,v)$ with a weight function $w_n:E_n\rightarrow \R$. Further, for planted subgraphs denoted by $H_n^\star$, we consider the tuple $(G_n,w_n,v,H_n^\star)$ where planted edges, i.e., edges of $H_n^\star$, have their own planted label. We consider the shortest-path metric $d(\cdot)$ here, where for any two rooted graphs $(G_n,w_n,v,H_n^\star)_1$ and $(G_n,w_n,v,H_n^\star)_2$, their distance is given as $1/(R+1)$ where their $R$-neighborhoods (defined under this metric) can be effectively coupled under a root-preserving isomorphism (upto an error tolerance of $1/R$ between the weights of coupled edges). For any $r>0$, denote an $r$-ball around the root by $G_{n,r}$. We then say that a sequence $(G_n,w_n,v,H_n^\star)$ converges locally weakly to $(G_\infty,w_\infty,\phi,H_\infty^\star)$ if for any finite $r>0$ such that almost surely no vertex of $(G_\infty,w_\infty,\phi,H_\infty^\star)$ lies at distance exactly $r$ from the root,
\begin{align*}
    (G_{n,r},w_n,v,H_{n,r}^\star) \overset{\text{loc}}{\rightarrow} (G_{\infty,r},w_\infty,\phi,H_{\infty,r}^\star)
\end{align*}
on the space of locally finite rooted graphs under the metric defined above, where the isomorphism maps the planted edges to other planted edges only. 

Now, turning to our setup, the proof goes in the following manner.
For some sparse graph family $\mathcal{H}_n$, do the following: 
\begin{enumerate}
    \item First establish sufficient conditions for the local limit. Establish this using the sparsity of $G(n,\frac{c}{n})$ and the randomness of the sparse graph, where it should have vanishing cycles locally and be locally finite (guaranteed by sparsity). This can be extended to weights defined as per the NMLE. 
    \item Show using a message-passing construction that for the graph $G_n$ rooted at $v$, 
    \begin{align*}
        (G_n,w_n,v,H_n^\star,H_{n,\opt}) \overset{\text{loc}}{\rightarrow} (T_{\infty},w_{\infty},\phi,H_\infty^\star,H_{\infty,\opt})
    \end{align*}
    where $H_{\infty,\opt}$ is the local limit of the NMLE for $n\rightarrow\infty$ and $ \overset{\text{loc}}{\rightarrow}$ refers to local weak convergence.
    \item Finally, it suffices to calculate the expected recovery of the planted edges adjacent to the root by the limit estimator $H_{\infty,\opt}$ in the infinite rooted tree to approximate the performance of the NMLE for large $n$. 
\end{enumerate}

\section{Planted Spanning Trees in the Bernoulli Model}
\label{sec:planted_ST_Bern_0thlocal}
 In this section, we quantify the expected asymptotic fractional recovery of the NMLE for a planted spanning tree. Here $\mathcal{H}_n$ is the set of labeled spanning trees on $n$ vertices, and $P_n=\operatorname{Ber}(1)$ and $Q_n=\operatorname{Ber}(c/n)$ as per the setting defined in \eqref{eq:model}.

\subsection{NMLE for Bernoulli Planted Spanning Trees}

As shown in \eqref{eq:postdist_1}, we have that under the planted model
\begin{align}
 \p[H_n=H_n^{\star}|G_n]\propto  \mathds{1}[E(H_n)\subseteq E(G_n)].
\end{align}
 This implies that all the spanning trees of the observed graph $G_n$ have the same weight in the posterior distribution. We design the following randomized algorithm to pick a unique member from the posterior distribution:
we sample noise independently for every edge from a distribution $\eta$. Specifically, we choose weights $w_n(e)\sim \eta$ independently for each edge $e$ in our graph $G_n$; for edges $e$ not present in $G_n$, we take $w_n(e)=\infty$. Denote this new, weighted observed graph by $(G_n,w_n)$. 
Note that since the planted graph is a subgraph of the observed graph, it is sufficient to ignore the non-edges and draw random weights only for the edges.

Our algorithm is formally described as follows. Suppose the observed graph is $G_n$. Pick a continuous noise distribution $\eta$; for example, $\eta\sim \Exp(1)$.
\begin{enumerate}
    \item For each edge $e$ in the graph $G_n$, sample $w_n(e)\sim \eta$ independently. 
    \item Compute the minimum weight spanning tree in $(G_n,w_n)$.
\end{enumerate}
We note that the minimum weight spanning tree is unique almost surely for any continuous distribution $\eta$.  
Note that this estimator can be computed in near-linear time using any textbook minimum spanning tree algorithm, such as Kruskal's algorithm. Further, we claim that as long as $\eta$ is continuous (to ensure almost-sure uniqueness of our estimator), the recovery is independent of the choice of $\eta$. This follows because Kruskal's algorithm depends only on the ordering of the weights. Conditional on the observed graph, the ordering is a uniformly random permutation of its edges for any such $\eta$.

To demonstrate the analysis of the estimator, we work with rooted finite graphs. Consider a uniformly random root $v$ of $G_n$ and consider the rooted graph $(G_n,w_n,v)$. To analyze the behavior and recovery of our estimator in the large-$n$ limit, we proceed as follows: 
\begin{enumerate}
    \item First, we establish the local weak limit (see \cref{appendix_section:localweakconvergence} for the definition) of the planted weighted graph $(G_n,w_n,v, H_n^*)$ and show that it converges to a \emph{Poisson Planted Infinite Tree (PPIT)} with exponential $1$ weights
    $(T_{\infty}^{ST},w_{\infty},\phi,H_{\infty}^*)$ (with root $\phi$ and planted subgraph $H_{\infty}^*$ of $T_{\infty}^{ST}$), where the convergence is on the space of probability distributions on locally finite rooted graphs;
    \item Further, for the minimum weight spanning tree $H_{n,\opt}^{ST}$ of $(G_n,w_n,H_n^\star)$, we show that there is joint local weak convergence of $(G_n,w_n,v,H_n^{\star},H_{n,\opt}^{ST})$ to $(T_{\infty}^{ST},w_{\infty}, \phi, H_{\infty}^\star, H_{\infty,\opt}^{ST})$, where $H_{\infty,\opt}^{ST}$ denotes the minimum weight spanning forest on the rooted tree $T_{\infty}^{ST} $ as defined in \cite{aldous2004objective,MoharramiMooreXu2025}, where we have that  $E(H_{\infty,\opt}^{ST})\subseteq E(T_{\infty}^{ST} )$;
    \item Finally, for a planted edge $e=\{\phi,v\}$ adjacent to the root, we calculate the probability that $e\in H_{\infty,\opt}^{ST}$ using recursive extinction probabilities on $T_{\infty}^{ST}$. Consider the set of planted edges adjacent to the root $\phi$ and denote it by $E_{ST}(\phi)$.  Using local weak convergence, we will show that 
    \begin{align}
        \E_{G_n}[|E_{ST}(v)\cap E(H_{n,\opt}^{ST})|]\rightarrow \E_{T_{\infty}^{ST}}[|E_{ST}(\phi)\cap E(H_{\infty,\opt}^{ST})|].
    \end{align}
    Note that the expectation on the left is over the joint distribution of $(G_n,w_n,v,H_n^{\star},H_{n,\opt}^{ST})$, and the expectation on the right is over the joint distribution of $(T_{\infty}^{ST},w_{\infty}, \phi, H_{\infty}^\star, H_{\infty,\opt}^{ST})$. 
     In other words, computing the R.H.S. in the equation above is sufficient to get a good approximation of the expected fractional recovery of the NMLE for large enough $n$.\end{enumerate}

\begin{remark}
We remark here that the local distribution of the infinite tree in \cite{MoharramiMooreXu2025} is fundamentally different from that in our setting for the following reason: Even if we truncate the weights of the edges adjacent to the root in their setting to some $k$ and fix the number of planted edges among these to be $k'\leq k$, the distribution over the ordering of these weights is different from that in our setting. This is just because the weights are i.i.d. for the NMLE, whereas in their setting, the unplanted edges have weights that are given by arrival times of a $\poi(1)$ process, while the planted edges independently follow some fixed distribution.
\end{remark}

\subsection{Local Weak Convergence to the Poisson Infinite Tree}

We first describe the distribution of edges (and their weights) for the PPIT $(T_{\infty}^{ST},w_\infty,\phi,H_{\infty}^\star)$
\cite{MoharramiMooreXu2025}. Note that $H_{\infty}^{\star}$ refers to the planted subgraph of $T_{\infty}^{ST}$, i.e., the set of edges in the infinite Poisson tree that are planted. 
There are two types of vertices, unplanted and planted, determining their descendant distributions. The root has $k\sim \poi(c)$ unplanted children $(1,...,k)$.
Further, it has $l\sim \poi(1)$ planted children $(\tilde{1},...,\tilde{l})$ and a designated planted child $\tilde{0}$. We notate vertices by appending the label of the vertex to the notation of the parent, encoding a path from the root to the vertex. All of the edges  have weights drawn from some continuous distribution $\eta$ (here, $\eta\overset{d}{=} \Exp(1)$) independently at random. Now, the descendant distributions of these child nodes depend on their type: The $\tilde{0}$ child and the unplanted children have the same descendant distribution as the root; the other children have the same descendant distribution as the root but do not spawn a designated $\tilde{0}$ child. 

We have the following theorem about local weak convergence (see \Cref{appendix-sub:plantedst}):
\begin{theorem}
\label{thm:localweaklimitST}
The rooted graphs $(G_n,w_n,v, H_n^\star)$ converge locally weakly to $(T_{\infty}^{ST},w_{\infty},\phi,H_{\infty}^\star)$. That is,
\begin{align}
    (G_n,w_n,v, H_n^\star)\overset{\text{loc}}{\rightarrow} (T_{\infty}^{ST},w_{\infty},\phi,H_{\infty}^\star).
\end{align}
\end{theorem}

Before moving on, we need the following notation for a truncated graph. For a weighted graph $(G_n,w_n)$ and a parameter $w$, define the truncated graph $G_n^{(w)}=(V_n^{(w)},E_n^{(w)})$ where an edge $e\in E_n$ is included in $E_n^{(w)}$ if and only if $w(e)<w$.
Now, to prove the local weak convergence of the minimum weight spanning tree on $G_n$ to the minimum weight spanning forest of $T_{\infty}^{ST}$, we make use of the following intuitive lemma about minimum weight spanning trees.

\begin{claim}
\label{claim:MST_finite_characterization}
For a weighted graph $(G_n,w_n)$, an edge $e=\{u,v\}\in E_n$ is included in the minimum weight spanning tree $H_{n,\opt}^{ST}$ if and only if in the truncated graph $G_n^{(w(e))}$, there exists no path between $u$ and $v$.   
\end{claim}

Using the above idea, we define the minimum weight spanning forest $H_{\infty,\opt}^{ST}$ as  in \cite{MoharramiMooreXu2025}.
For an infinite weighted tree $(T_{\infty},w_{\infty})$ with distinct edge weights almost surely, a minimum weight spanning forest on the same vertex set is a subgraph $H_{\infty,\opt}^{ST}$ where an edge $e=\{u,v\}\in H_{\infty,\opt}^{ST}$ if and only if at least one of $C(u;\infty,e)$ and $C(v;\infty, e)$ is finite,
where $C(u;\infty,e)$ denotes the connected component of $T_{\infty}^{ST}$ containing $u$ after edges with weight at least $w_{\infty}(e)$ are deleted (denote this truncated tree by $T_{\infty}^{ST,w(e)}$).

Since we have that all the edges have distinct weights almost surely (as $\eta$ is continuous), it is implied that the minimum weight spanning forest $H_{\infty,\opt}^{ST}$ is unique. Intuitively, the minimum weight spanning forest extends the characterization of edges in a minimum weight spanning tree with distinct weights on the edges to infinite graphs.

Using the MST convergence theorem in \cite{aldous2004objective} (whose proof we recreate in  \cref{appendix:subsec_planted_sp_tree}), we have the following for our setting:

\begin{theorem}
\label{thm:MSTconvergence_2}
We have the following local weak convergence of the NMLE:
\begin{align}
    (G_n,w_n,v, H_n^\star,H_{n,\opt}^{ST})\overset{\text{loc}}{\rightarrow} (T_{\infty},w_{\infty},\phi,H_{\infty}^\star,H_{\infty,\opt}^{ST}).
\end{align}
\end{theorem}

\subsection{Convergence of the Expected Recovery}
Now, we demonstrate how we analyze the expected recovery of the NMLE for large $n$ by instead analyzing and computing extinction probabilities for $(T_{\infty}^{ST},w_{\infty},\phi,H_{\infty}^{\star})$.
For the finite graph $(G_n,w_n,v, H_n^\star)$, we consider the fractional recovery of our estimator $H_{n,\opt}^{ST}$ denoted by $r(H_n^\star, H_{n,\opt}^{ST})$, which by \eqref{eq:overlap} is given by\begin{align}
r(H_n^\star, H_{n,\opt}^{ST})&=\left[\frac{|E(H_{n,\opt}^{ST}\cap H_n^\star)|}{n-1}\right].
\end{align}
Further, for a fixed vertex $u\in V_n$, we define
\begin{align*}
  r(u,H_n^\star, H_{n,\opt}^{ST})&=|E(H_{\opt,n}^{ST}\cap H_n^\star \cap E(u))|,  
\end{align*}
where $E(u)$ refers to the edges in $G_n$ adjacent to $u$. We then have that
\begin{align}
 r(H_n^\star, H_{n,\opt}^{ST})&=   \frac{|E(H_{\opt,n}^{ST}\cap H_n^\star)|}{n-1}\\
                       &=\frac{1}{n-1}\cdot  \frac{1}{2}\sum_{u\in V_n} |E(H_{\opt,n}^{ST}\cap H_n^\star \cap E(u))|\\
                       &=\frac{1}{n-1}\cdot \left( \frac{1}{2}\sum_{u\in V_n}r(u,H_n^\star, H_{n,\opt}^{ST})\right).
\end{align}
We define another function to account for fractional recovery in the PPIT as follows:
\begin{align}
r(\phi,H_\infty^\star, H_{\infty,\opt}^{ST})&= \sum_{e\in E(\phi)}\mathds{1}[ e\in E(H_{\infty,\opt}^{ST}\cap H_{\infty}^{\star}) ].
\end{align}
We now have the following claim:
\begin{claim}
\label{claim:uniform_integ_ST_1}
   For a random root $v\in V_n$, the sequence of random variables defined by $r(v,H_n^\star, H_{n,\opt}^{ST})$ is uniformly integrable. Hence, 
    \begin{align}
     \lim_{n\rightarrow \infty}\E [r(v,H_n^\star, H_{n,\opt}^{ST})]&=  \E[ r(\phi,H_\infty^\star, H_{\infty,\opt}^{ST})]:=2\alpha^{ST}(c).
    \end{align}
    This implies that 
    \begin{align}
 \lim_{n\rightarrow \infty}   \E[r(H_n^\star, H_{n,\opt}^{ST})]=\frac{1}{2}\E[ r(\phi,H_\infty^\star, H_{\infty,\opt}^{ST})].
\end{align}
\end{claim}

\begin{proof}
The uniform integrability follows from the fact that 
\begin{align}
   r(v,H_n^\star, H_{n,\opt}^{ST})&\leq \deg(v)
\end{align}
Further, $\deg(v)\overset{d}{=}1+\text{Bin}(n-2,1/n)$ via Pr\"ufer code and is hence, uniformly integrable. 
\begin{align*}
\E[r(H_n^\star, H_{n,\opt}^{ST})] &=\frac{1}{2(n-1)}\cdot \E\left[ \sum_{u\in V_n}r(u,H_n^\star, H_{n,\opt}^{ST})\right]\\
&= \frac{1}{2(n-1)}\sum_u \E[r(u,H_n^\star, H_{n,\opt}^{ST})]  \tag{by linearity of expectation}
\\
 &= \frac{n}{(n-1)}\cdot \E\left[\frac{1}{2} r(v,H_n^\star, H_{n,\opt}^{ST})\right]. 
\end{align*}
for a uniformly random root $v$. 
Since the random variable $r(v,H_n^\star, H_{n,\opt}^{ST})$ is a continuous function of the joint distribution of $(G_n,w_n,v,H_n^\star, H_{n,\opt}^{ST})$ and the latter converges locally weakly to $(T_\infty,w_\infty,\phi,H_\infty^\star, H_{\infty,\opt}^{ST})$, uniform integrability as claimed above implies that
\begin{align*}
\lim_{n\rightarrow \infty}   \E[r(H_n^\star, H_{n,\opt}^{ST})]&= \frac{1}{2}\E[ r(\phi,H_\infty^\star, H_{\infty,\opt}^{ST})].\qedhere
\end{align*}
\end{proof}

We now output an expression for  $\alpha^{ST}(c)$ by computing extinction probabilities on $T_{\infty}^{ST}$.
To that end, we define extinction probabilities $p_U(w)$ and $p_B(w)$ with parameter $w\in \mathbb{R}$. Then, $p_U(w)$ is defined as the extinction probability of $T_{\infty}^{ST, (w)}$ (or equivalently, extinction probability for the descendant subtree of $\tilde{0}$ or any unplanted child) and $p_B(w)$ is defined as the extinction probability of $T_{\infty}^{ST, (w)}$ for the subtree of the planted child $\tilde{1}$ of $\phi$. 
Now, using the branching structure of the local limit $(T_{\infty}^{ST},w_{\infty})$, we show how to compute $p_U(w)$ and $p_B(w)$ for any fixed $w$ using recursive equations. For the continuous distribution $\eta\in \mathcal{P}(\R)$, denote its CDF by $F(.)$.
We have the following lemma, whose proof can be found in \cref{appendix_lem:extinction_eqn}. 

\begin{lemma}
\label{lem:extinction_eqn}
For any $w\in\mathbb{R}_{}$ and $(x,z)\in \R^2$, define functions $y_1(w,x,z)$ and $y_2(w,x,z)$ as follows: 
\begin{equation}
\label{eqn:extinction_1}
    \begin{aligned}
    y_1(w,x,z)&=(1-F(w)+F(w)x)(e^{-F(w)(1-z)})(e^{-cF(w)(1-x)}); \\
    y_2(w,x,z)&=(e^{-F(w)(1-z)})(e^{-cF(w)(1-x)}).
\end{aligned}
\end{equation}
Then, for any $w\in \mathbb{R}$, the pair $(p_U(w),p_B(w))$ is the coordinatewise smallest fixed point (in other words, it is a fixed point and takes the smallest possible value in each coordinate) of the equation given by
\begin{align*}
    (x,z)&=(y_1(w,x,z),y_2(w,x,z)).
\end{align*}
\end{lemma}

To prove properties of the fixed point, we have the following claim, whose proof can be found in \cref{appendix_claim:fpst_1}:
\begin{claim}
For any $c>0$ and any $w$ such that $F(w)\in(0,1)$, the equations in \eqref{eqn:extinction_1}
have at most $1$ fixed point in $(0,1)^2$ for $(p_U(w),p_B(w))$. Further, we have the following:\begin{align*}
p_U(w)=\frac{p_B(w)(1-F(w))}{1-p_B(w)F(w)}.
\end{align*}
Moreover, $p_U(\cdot)=p_B(\cdot)=1$ is always a solution to the fixed-point equations, and for $w:F(w)\leq \frac{2+c-\sqrt{4c+c^2}}{2}$, $p_U(w)=p_B(w)=1$ is the only solution. Otherwise, $p_B(w)<1$ (and hence $p_U(w)<1$) is the extinction probability given by the coordinatewise (in $(x,z)$) minimal solution to the corresponding equations.\end{claim}
Using the functions $p_U(w),p_B(w)$,  we can compute the expected number of planted children of the root that are included in $H_{\infty,\opt}^{ST}$. For any planted edge $\{\phi,u\}\in T_{\infty}^{ST}$, we calculate the probability that at least one of the two subtrees, that of $\phi$ (not including $u$) and that of $u$, is finite. 
We now state the main theorem about computing the expected fractional recovery of the NMLE for a planted spanning tree in the large-$n$ limit. Its proof can be found in \cref{appendix_thm:frac_recovery_MSTN}.
\begin{theorem}
\label{thm:frac_recovery_MSTN}
The expected asymptotic fractional recovery of our estimator is given by
\begin{equation}
    \begin{aligned}
\alpha^{ST}(c):=\left(\int_{-\infty}^{\infty} [1-(1-p_B(w))(1-p_U(w))]dF(w)\right).
\end{aligned}
\end{equation}

\end{theorem}

We further show the concentration of the recovery of our estimator around the expectation.

Further, we can establish that the variance of the fractional recovery of the NMLE vanishes as $n$ grows. Intuitively, this follows by local weak convergence and the fact that extinction probabilities can be approximated arbitrarily well by considering large balls around the root. Thus, vertices at large enough depth fail to influence the recovery at the root (the proof can be found in \cref{appendix_thm:covar_ST}).  
\begin{theorem}
\label{thm:covar_ST}
For any $\varepsilon>0$,\begin{align*}
    \lim_{n\to\infty} \p\bigg(\bigg|r(G_n,w_n,H_n^\star, H_{n,\opt}^{ST})-\alpha^{ST}(c)\bigg|>\varepsilon\bigg) = 0.
\end{align*}
\end{theorem}

We remark again over here that the expected fractional recovery of the NMLE does not depend on the choice of continuous $\eta$, for any finite $n$ or in the limit $n\rightarrow \infty$ (the proof can be found in \cref{appendix_claim:NMLESTagnostic}). 
\begin{claim}
\label{claim:NMLESTagnostic}
The expected asymptotic fractional recovery of our estimator is independent of the choice of the continuous distribution $\eta$ for finite $n$ as well as on $T_{\infty}^{ST}$.

\end{claim}

\section{Planted Perfect Matchings in the Bernoulli Model}
\label{sec:planted_PM_Bern_0thlocal}

In this section, we quantify the expected asymptotic fractional recovery of the NMLE for a planted perfect matching. Here $\mathcal{H}_n$ is the set of labeled perfect matchings on $n$ vertices (for even $n$), and $P_n=\operatorname{Ber}(1)$ and $Q_n=\operatorname{Ber}(c/n)$ as per the setting defined in \eqref{eq:model}.

Before describing the analysis of the NMLE for planted perfect matchings, we provide details of a simple iterative algorithm analyzed in~\cite{GaudioSandonXuYang2025}.
It can be described as follows:
\begin{enumerate}
    \item As long as there exists a vertex $v$ of degree $1$ with edge $\{u,v\}$, add $\{u,v\}$ to the estimator $\hat{H}_n$ and delete both vertices $u,v$.
    \item Iterate until every vertex has degree at least $2$.
\end{enumerate}
 
Further, output an arbitrary perfect matching containing these edges. The aforementioned set of edges can always be extended to a perfect matching in the graph since it is a subset of the edges of the planted perfect matching.
Gaudio, Sandon, Xu, and Yang~\cite{GaudioSandonXuYang2025} characterized the performance of this estimator and showed that its overlap has the same asymptotic value in expectation and with high probability: let $\rho$ denote the smallest solution to the equation given by $\rho=e^{-c(1-\rho)}$. Then the overlap is given by $1-(1-\rho)^2$. This implies that for $c\leq 1$, their estimator achieves almost exact recovery. They indeed show that $c>1$ is the regime of partial recovery for this problem by establishing upper bounds on overlap (bounded away from $1$ as a function of $c$). Hereafter, we fix $c>1$.

\subsection{NMLE for Bernoulli Planted Perfect Matchings}
We will now describe the analysis of the NMLE for planted perfect matchings. We will make use of the local weak convergence framework established first by Aldous~\cite{aldous1992asymptotics} for the unplanted version of the problem and by Moharrami, Moore, and Xu~\cite{moharrami2021planted} in their work on the planted perfect matching problem in the exponential weight model. The previous approach of \cite{moharrami2021planted} was to analyze the MLE, which in their case leads to a unique perfect matching almost surely. In our case, however, this doesn't extend since every perfect matching in the observed graph has the same posterior probability. 
The NMLE resolves this issue by assigning weights sampled independently and identically from some continuous distribution to every observed edge in the graph. This induces a unique minimum weight perfect matching almost surely on the graph $G_n$. We fix the distribution $\eta\sim \Exp(1)$ to facilitate the analysis. Once we observe the graph $G_n$, we consider each edge $e\in E(G_n)$ and sample a weight $w_n(e)\sim \eta_e$, where $\eta_e$ has the law $\Exp(1)$. Denote this weighted graph now by $(G_n,w_n)$. Now, our estimator is an almost surely unique minimum weight perfect matching $H_{n,\opt}^{PM}(G_n,w_n)$.

While the NMLE is simple to state, analyzing its performance is a non-trivial task.
We first provide a high-level outline of the recovery analysis for the NMLE in the planted perfect matching problem.
\begin{enumerate}
\item First, for a uniformly random vertex $v$, we establish the local weak limit of the planted rooted weighted graph $(G_n,w_n,v, H_{n}^\star)$ with root $v$ and show that it converges to a Poisson Planted Infinite Tree (PPIT) with i.i.d.  $\Exp(1)$ weights $(T_{\infty}^{PM},w_{\infty},\phi, H_{\infty}^{\star})$ (with root $\phi$);
    \item Further, for the minimum weight perfect matching $H_{n,\opt}^{PM}$ of $(G_n,w_n)$, we want to show that there is joint local convergence of $(G_n,w_n,v,H_{n}^\star,H_{n,\opt}^{PM})$ to $(T_{\infty}^{PM},w_{\infty}, \phi, H_{\infty}^\star,H_{\infty,\opt}^{PM})$, where $H_{\infty,\opt}^{PM}$ denotes the minimum weight perfect matching on the rooted PPIT  $T_{\infty}^{PM}$ as defined in \cite{moharrami2021planted}. The construction of $H_{\infty,\opt}^{PM}$ is obtained as a consequence of a message-passing algorithm on $T_{\infty}^{PM}$ and can be found in \cref{appendix:optimal_invo_invar_matching};\item Finally, we conclude that it is sufficient to compute the expected fractional recovery on $T_{\infty}^{PM}$ by computing the probability that the planted edge adjacent to the root $\phi$ is included in $H_{\infty,\opt}^{PM}$.
\end{enumerate}

\begin{remark}
We mention here that the choice of $\eta$ should not affect the expected fractional recovery, as suggested by numerical experiments. However, we were not able to establish this rigorously, and it remains an interesting open problem.     
\end{remark}
We remark here that since every vertex in the graph is equivalent in the sense of the law of the graph rooted at $v$ (up to isomorphism), choosing a random root for the graph does not change any of the forthcoming claims. Hence, we fix a vertex $v$ as the root.

We will define our notation for vertices on $T_{\infty}^{PM}$ as follows: First, denote the root by $\phi$. Then for any vertex $v$, if it has a planted child, append a $0$ at the end to denote it. So the planted child of $v$ is given by $v0$. Order the unplanted children (if any) in an arbitrary order and denote them by $(v_1,v_2,\dots,v_k)$ for $k$ unplanted children. For any vertex $v$ in $T_{\infty}^{PM}$, denote the set of its descendants by $D_\infty^{PM}(v)$. 

We describe the distribution of $T_{\infty}^{PM}$: The root $\phi$ has $k$ unplanted children $(1,\dots,  k)$,  where $k\sim \poi(c)$, and one planted child denoted by $0$.
 Every unplanted child has the same descendant distribution as the root, but planted children do not spawn any planted children. We construct a coupling between the finite planted rooted graph $(G_{n,r},v,H_{n,r}^\star)$ and $(T_{\infty,r}^{PM},\phi,H_{\infty,r}^\star)$ in \cref{appendix_lem:PMLWC}, where the subscript $r$ denotes the radius of the neighborhood around the root. Since the edge weights are sampled independently from the same distribution $\eta$, in the above coupling between $G_{n,r}$ and $T_{\infty,r}^{PM}$, for an edge $e\in E(G_{n,r})$ mapped to $e'\in E(T_{\infty,r}^{PM})$, the two edge weights can be coupled exactly, and the above local weak convergence can be extended to a weighted metric on the space of locally finite rooted graphs (see \cref{appendix_section:localweakconvergence}).

Now, we define the local limit of the NMLE on $T_{\infty}^{PM}$ denoted by $H_{\infty,\opt}^{PM}$ as follows: define $N\sim \poi(c)$ and then define $N_1$ and $N_2$ to be two independent copies of $N$. Then, the following is a system of recursive distributional equations (RDEs) in $(X,Y)\in \mathcal{P}(\R\cup\{-\infty,\infty\})^2$:\begin{align}
    X&\overset{d}{=}\min\{\eta_{1,1}-Y_{1,1},\min_{j\leq N_1}\{\eta_{1,j+1}-X_{1,j}\},\infty\}\overset{d}{=}\min\{\eta_{1,1}-Y_{1,1},Y_{1,2}\} \label{eqn_fp1}\\
Y&\overset{d}{=}\min\{\min_{j\leq N_2}\{\eta_{2,j}-X_{2,j}\},\infty\}, \label{eqn_fp2}
\end{align}
where $X_{a,b}$, $Y_{a,b}$, and $\eta_{a,b}$ are all i.i.d.\ copies of $X$, $Y$, and $\eta=\Exp(1)$, respectively.
Also, if the draw $i\sim\poi(c)$ equals $0$, then we consider the contribution of the corresponding term $\eta_j-X_j$ to be $\emptyset$ in the minimum operation. We use the convention that $\min\{\emptyset, \infty \}=\infty$.

It is not clear a priori that the above system of equations has any well-defined solution. We will establish in the next subsection that there is a unique  solution $(X^*,Y^*)$ to the above system of recursive distributional equations in $\mathcal{P}(\mathbb{R})\times \mathcal{P}(\mathbb{R})$ that will be used in the construction of $H_{\infty,\opt}^{PM}$ on $T_{\infty}^{PM}$. 

\begin{figure}[t]
    \centering
    \includegraphics[width=0.8\linewidth]{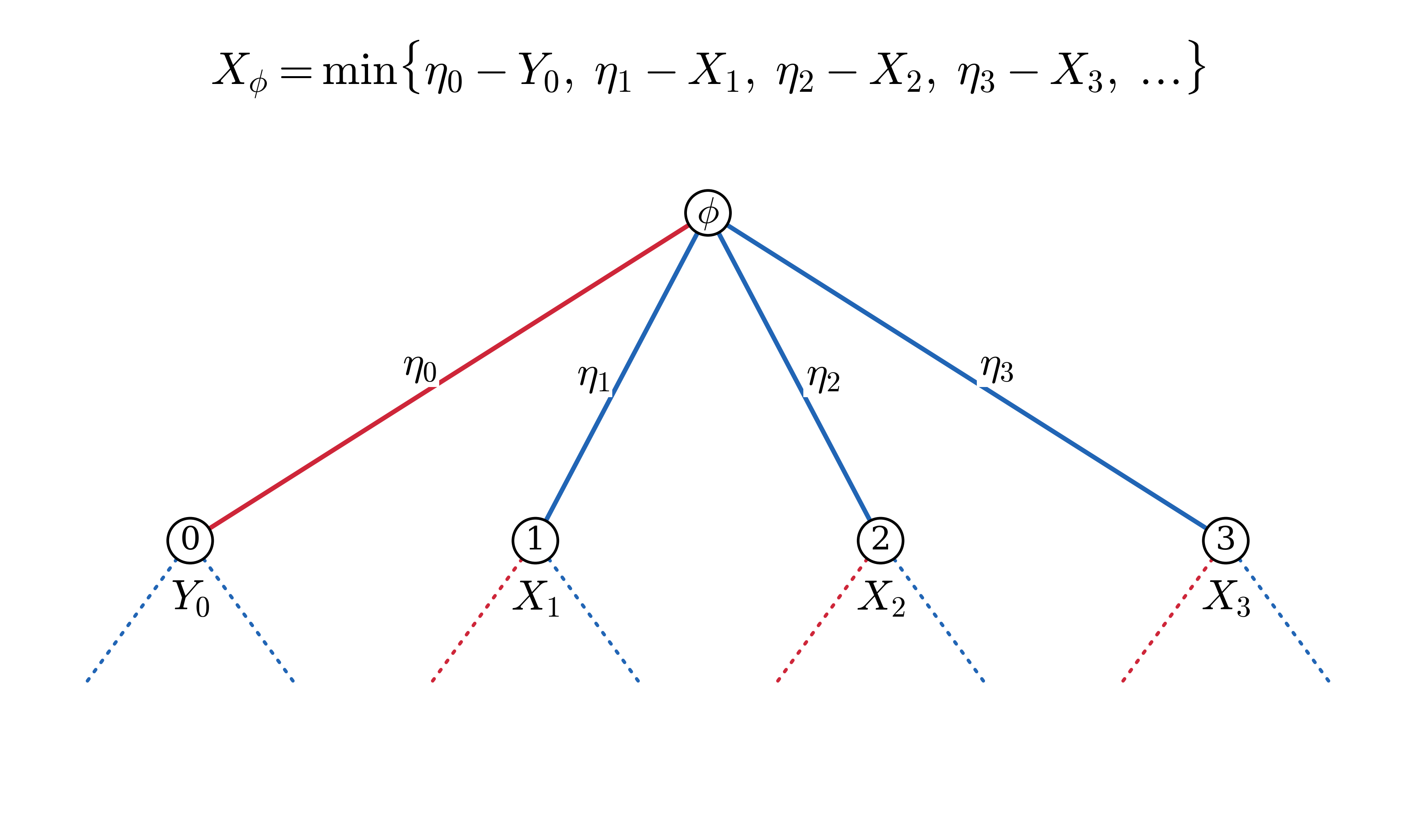}
    \caption{Message-passing construction for identifying the neighbor of $\phi$ in the local limit $H_{\infty,\opt}^{PM}$ of the NMLE}
    \label{fig:PMNMLE_construction}
\end{figure}

Assuming the existence of this solution $(X^*,Y^*)$ to \eqref{eqn_fp1}, \eqref{eqn_fp2} (see \cref{subsec:existenceuniquenessPM}), we will describe by means of a message-passing algorithm on $T_{\infty}^{PM}$ the neighbor of $\phi$ in $H_{\infty,\opt}^{PM}$ (the overall construction of $H_{\infty,\opt}^{PM}$ is more detailed and can be found in \cref{appendix:optimal_invo_invar_matching}): For any node $v\in T_{\infty}^{PM}$, we assign a random variable, denoted by $X_v$ if $v$'s planted neighbor is its child and by $Y_v$ otherwise (see \cref{fig:PMNMLE_construction}). Then, these variables defined on the extended real line satisfy the following equations:
\begin{align}
X_v&\overset{d}{=}\min \left\{\eta_{\{v,v0\}}-Y_{v0},\min_{j\leq |D_\infty^{PM}(v)|}\{\eta_{\{v,vj\}}-X_{vj},\infty\} \right\} \label{eqn:TinfPMcon_1}\\
Y_u&\overset{d}{=}\min_{j\leq |D_\infty^{PM}(u)|}\{\eta_{\{u,uj\}}-X_{uj},\infty\}  \label{eqn:TinfPMcon_2}
\end{align}
Furthermore, $X_v\overset{d}= X^*$ for any $v\in T_{\infty}^*$ for which $X_v$ was defined, and $Y_w\overset{d}= Y^*$ for any node $w$ whose planted neighbor is its parent.
Then, the neighbor $v$ of $\phi$ such that $\{\phi,v\}\in E(H_{\infty,\opt}^{PM})$, denoted by $H_{\infty,\opt}^{PM}(\phi)$, is given by
\begin{align}
H_{\infty,\opt}^{PM}(\phi)= \argmin_{0\leq j\leq |D_{\infty}^{PM}(\phi)|}\{\eta_{\{\phi,\phi j\}}-Z_{\phi j}\},
\end{align}
where $Z_{\phi0}=Z_0=Y_{0}$ and $Z_{\phi j}=Z_j=X_{j}$ for $j\geq 1$. 

We are now ready to state the main theorem about local weak convergence of the NMLE for the planted perfect matching problem. 

\begin{theorem}
\label{thm:NMLE_PM_localweakconvergence}
The local weak limit of the NMLE in the planted perfect matching model is $H_{\infty,\opt}^{PM}$. More specifically, we have the joint local weak convergence:
\begin{equation}
\begin{aligned}
    (G_n,w_n,v,H_{n}^\star,H_{n,\opt}^{PM}) \overset{\text{loc}}{\rightarrow} (T_{\infty}^{PM},w_{\infty}, \phi, H_{\infty}^\star,H_{\infty,\opt}^{PM}).
    \end{aligned}
\end{equation}
\end{theorem}

\subsection{Recovery of the NMLE for Planted Perfect Matchings}
In this subsection, we state the main result about NMLE recovery for a planted perfect matching. We first need the following theorem on the existence and uniqueness of a solution to \eqref{eqn_fp1}, \eqref{eqn_fp2}. The proof can be found in \cref{appendix_thm:uniquenessRDE}.
\begin{theorem}
\label{thm:uniquenessRDE}
There is a unique solution $({X}^*,Y^{*})$ to \eqref{eqn_fp1}, \eqref{eqn_fp2} associated with the construction of $H_{\infty,\opt}^{PM}$. It satisfies 
\begin{align}
    X^*&\overset{d}=\rho\delta_{-\infty}+(1-\rho)\hat{X}\\
    Y^*&\overset{d}=\rho\delta_{+\infty}+(1-\rho)\hat{Y},
\end{align}
where $\hat{X}$ and $\hat{Y}$ are almost surely finite and $\rho\in (0,1)$ is the smallest solution to $\rho=e^{-c(1-\rho)}$.
\end{theorem}

Now that we have established the distribution of $(H_{\infty,\opt}^{PM})$ jointly with $(T_{\infty}^{PM},w_{\infty},\phi, H_{\infty}^\star)$, we are ready to state the asymptotic expected fractional recovery of the NMLE for a planted perfect matching.

\begin{theorem}
\label{thm:expected_recov_NMLE_PM}
Denote by $\alpha^{PM}(c)$ the asymptotic expected fractional recovery of the NMLE for a planted perfect matching. Then
\begin{align}
    \alpha^{PM}(c):=\lim_{n\rightarrow \infty}\frac{1}{n/2}\E[|E(H_{n,\opt}^{PM}\cap H_n^\star)|]
      = \p[\{\phi,0\}\in H_{\infty,\opt}^{PM}].
\end{align}
Further, we can express $\alpha^{PM}(c)$ via the unique solution $(X^*,Y^*)$ of the RDE given by \eqref{eqn_fp1}, \eqref{eqn_fp2} (according to \cref{thm:uniquenessRDE}). Specifically, we have that
  \begin{align}
    \alpha^{PM}(c)
              &=\underbrace{1-(1-\rho)^2}_{\alpha_1^{PM}(c)}+\underbrace{(1-\rho)^2 \cdot \int_{0}^{\infty}\int_{-\infty}^{\infty}  \bar{F}_{\hat{Y}}(x-t) e^{-x} f_{\hat{Y}}(t) dtdx}_{\alpha_2^{PM}(c)},
\end{align}  
where $f_{\hat{Y}}(t)$ denotes the density of $\hat{Y}$ at $t$ and $F_{\hat{Y}}(x-t)$ denotes the complementary CDF of $\hat{Y}$ at $(x-t)$.
\end{theorem}
\begin{proof}
Note that
\begin{align*}
\E[r(G_n,w_n,H_n^\star, H_{n,\opt}^{PM})] &=\frac{1}{n}\cdot \E\left[ \sum_{u\in V_n}r(G_n,w_n,u,H_n^\star, H_{n,\opt}^{PM})\right]=\frac{1}{n/2}\E[|E(H_{n,\opt}^{PM}\cap H_n^\star)|]\\
&= \frac{1}{n}\sum_u \E[r(G_n,w_n,u,H_n^\star, H_{n,\opt}^{PM})]  \tag{by linearity of expectation}\\
 &= \E\left[ r(G_n,w_n,v,H_n^\star, H_{n,\opt}^{PM})\right], \tag{by involution invariance of $H_{n,\opt}^{PM}$} 
\end{align*}
for some fixed vertex $v\in V_n$. Observe now that since $r(.)$ is bounded between $0$ and $1$,
the sequence $r(G_n,w_n,v,H_n^\star, H_{n,\opt}^{PM})$ in $n$ is uniformly integrable. By \cref{thm:NMLE_PM_localweakconvergence}, we have that 
\begin{align*}
    \lim_{n\rightarrow \infty} \E\left[ r(G_n,w_n,v,H_n^\star, H_{n,\opt}^{PM})\right] &= \E\left[ r(T_{\infty}^{PM},w_\infty,\phi,H_\infty^\star, H_{\infty,\opt}^{PM})\right]
\end{align*}
The R.H.S.\ is exactly $\alpha^{PM}(c)$. 
Let $Y_1^*,Y_2^*$ be two independent copies of $Y^*$, and $\hat{Y_1},\hat{Y_2}$ be two independent copies of $\hat{Y}=(Y^*|Y^*\notin (-\infty,\infty))$.
From our characterization of the construction of $H_{\infty,\opt}^{PM}$ using \cref{lemma:splitRDEinf} and \cref{thm:uniquenessRDE}, we deduce that 
\begin{align*}
    \lim_{n\rightarrow \infty} \E\left[ r(G_n,w_n,v,H_n^\star, H_{n,\opt}^{PM})\right] &= \p[\{\phi,0\}\in H_{\infty,\opt}^{PM}]\\
        &=\p[\eta<Y_1^*+Y_2^*]\\
        &= \p[Y_1^*=\infty\cup Y_2^*=\infty] +\p[Y_1^*\neq \infty \cap Y_2^*\neq \infty]\cdot \p[\eta<\hat{Y_1}+\hat{Y_2}]\\
        &=\underbrace{1-(1-\rho)^2}_{\alpha_1^{PM}(c)}+\underbrace{(1-\rho)^2 \cdot \int_{0}^{\infty}\int_{-\infty}^{\infty}  \bar{F}_{\hat{Y}}(x-t) e^{-x} f_{\hat{Y}}(t) dtdx}_{\alpha_2^{PM}(c)}.
        \qedhere
\end{align*}
\end{proof}

\begin{remark}
The improvement in our algorithm's recovery over that of the previous best estimator~\cite{GaudioSandonXuYang2025}
 is given exactly by
\begin{align*}
   \alpha^{PM}(c)-\underbrace{[1-(1-\rho)^2]}_{\text{Recovery of deg-$1$ estimator }}=\alpha_2^{PM}(c)=(1-\rho)^2 \cdot \int_{0}^{\infty}\int_{-\infty}^{\infty}  F_{\hat{Y}}(x-t) e^{-x} f_{\hat{Y}}(t) dtdx>0.
\end{align*}
Note that this is strictly greater than $0$ for every $c>1$ since $\rho<1$ and $\hat{Y}$ is a finite random variable that has positive probability of being strictly more than $0$. 
\end{remark}

\subsection{Existence and Uniqueness of a Solution to the Perfect Matching RDE}
\label{subsec:existenceuniquenessPM}

In this subsection, we identify the unique solution to \eqref{eqn_fp1} and \eqref{eqn_fp2} that will be relevant to the construction of $H_{\infty,\opt}^{PM}$. This is one of the main technical contributions of the paper. We outline our high-level approach now. Assume that $c>1$ throughout this section; otherwise the algorithm of \cite{GaudioSandonXuYang2025}
achieves almost-exact recovery for $c\leq 1$.

\begin{remark}
The techniques for establishing existence and uniqueness of solutions to RDEs found in the literature, for instance in the survey by Aldous and Bandyopadhyay~\cite{aldous2005survey}, do not readily extend to our setting.
\end{remark}

We first ascertain the respective probabilities that $X^*$ and $Y^*$ belong to the set $\{-\infty,\infty\}$ for the fixed point pair $(X^*,Y^*)$ that is associated with $H_{\infty,\opt}^{PM}$ on $T_{\infty}^{PM}$ as described in \eqref{eqn:TinfPMcon_1} and \eqref{eqn:TinfPMcon_2}. As the proof of \cref{lemma:splitRDEinf} establishes, these probabilities are not uniquely determined by the equations alone because \eqref{eqn_fp1} and \eqref{eqn_fp2} have multiple such fixed points. 

Since $H_{\infty,\opt}^{PM}$ is the local weak limit of the NMLE, we can characterize $H_{\infty,\opt}^{PM}$ by the minimum weight involution invariant perfect matching on $T_{\infty}^{PM}$ (see \cref{appendix:optimal_invo_invar_matching} for details). More specifically, the fixed point pair $(X^*,Y^*)$ is identified such that 
$\E[w_{\infty}(\{\phi,H_{\infty,\opt}^{PM}(\phi)\})]$ is minimized, where $H_{\infty,\opt}^{PM}(\phi)$ is the neighbor of $\phi$ in $H_{\infty,\opt}^{PM}$ and the expectation is over the law of $(T_{\infty}^{PM},w_{\infty}, \phi, H_{\infty}^\star,H_{\infty,\opt}^{PM})$ (see the proof of \cref{lemma:splitRDEinf}). In other words, $\E[w_{\infty}(\{\phi,H_{\infty,\opt}^{PM}(\phi)\})]$ is the expected weight of the edge in $H_{\infty,\opt}^{PM}$ matched with the root. Essentially, we rule out trivial solutions for which either $\p[X^*\in \{-\infty,+\infty\}]=1$ or $\p[Y^*\in \{-\infty,+\infty\}]=1$.

\subsubsection{Splitting the RDE into Its Finite and Infinite Parts}

Given a solution $(X^*,Y^*)$ to our RDE, we now determine its probabilities on the set $\{-\infty,\infty\}^2$ under the constraint that this solution is the pair of laws used in the construction of $H_{\infty,\opt}^{PM}$.  
Hence, we have the following claim, whose proof can be found in \cref{appendix_lemma:splitRDEinf}.  

\begin{lemma}
\label{lemma:splitRDEinf}
Define $\p[Y^*=\infty]=\rho$ for a non-trivial solution $(X^*,Y^*)$ to \eqref{eqn_fp1} and \eqref{eqn_fp2}.
Then, $\rho$ is the smallest solution to the equation given by 
\begin{align*}
\rho=e^{-c(1-\rho)}
\end{align*}
and $\rho\in(0,1)$. Further,
\begin{enumerate}
    \item $\p[X^*=-\infty]=\p[Y^*=+\infty]=\rho$;
    \item $\p[X^*=\infty]=0$;
    \item $\p[Y^*=-\infty]=0.$
\end{enumerate}
\end{lemma}

Now that we have the respective probabilities of $X^*\in\{-\infty,\infty\}$ and $Y^*\in\{-\infty,\infty\}$, we characterize the behavior of the conditional random variables given by 
$\hat{X}=(X^*|X^*\notin(-\infty,\infty))$ and $\hat{Y}=(Y^*|Y^*\notin(-\infty,\infty))$. Then, we have the following claim, whose proof can be found in \cref{appendix_claim_conditionalRDE}: 

\begin{claim}
\label{claim_conditionalRDE}
 Consider the following system of equations for the random variables $(X,Y)$:
\begin{align}
    X&\overset{d}{=}\min\left\{ \eta_{1,1}-Y_{1,1},\min_{j\leq N_1}\{\eta_{1,j+1}-X_{1,j}\} \right\} \nonumber\\
    &\overset{d}{=}\begin{aligned}
        \begin{cases}
        \eta_{1,1}-Y_{1,1} \;&\text{with probability $\rho$}\\
       \min\{\eta_{1,1}-Y_{1,1}, Y_{1,2}\}  \; &\text{with probability $1-\rho$}
    \end{cases} 
    \end{aligned}\label{eqn_fp3_early}\\
Y&\overset{d}{=}\min_{j\leq N_2}\{\eta_{2,j}-X_{2,j}\}, \label{eqn_fp4_early}
\end{align}
where $N\sim \poi(c(1-\rho))$, $N_1$ is an independent copy of $N$, $N_2\sim (N|N\geq 1)$, and $\rho$ is defined  in \cref{lemma:splitRDEinf}.
As before, the variables $\eta_{a,b}$ are all independent copies of $\eta$ (and likewise for $X$ and $Y$). Then there is a unique solution $(X^*,Y^*)$  to \eqref{eqn_fp1} and \eqref{eqn_fp2} if and only if there is a unique solution $(\hat{X},\hat{Y})$ to the above system of equations.
\end{claim}

\subsubsection{Setting Up the Random Variable Map}

We now outline our approach for establishing the existence of a unique solution $(\hat{X},\hat{Y})$ to \eqref{eqn_fp3_early} and \eqref{eqn_fp4_early}. Instead of attacking the problem directly, we reframe the problem as the question of establishing the existence of a unique fixed point of a random variable map on $\mathcal{P}(\R)\times \mathcal{P}(\R)$. Our approach here deviates from the approach of Moharrami, Moore, and Xu~\cite{moharrami2021planted} in that they directly reformulate the problem as an ODE and show that it has a unique solution.

To that end, define maps $T_1(\cdot),T_2(\cdot)$ on the space $\mathcal{P}(\R)$, i.e., for each $i\in[2]$, $T_i:\mathcal{P}(\R)\rightarrow \mathcal{P}(\R)$. Define $N_1\sim \poi(c(1-\rho))$, $N_2\sim (N_1|N_1\geq 1)$. 
\begin{align}
   T_1(X) &\overset{d}{=}\min_{j\leq N_2}\{\eta_{2,j}-X_{j}\}; \label{eqn_fp6}\\
   T_2(X)&\overset{d}{=}\min_{j\leq N_1}\{\{\eta_{2,j}-X_{j}\} , \infty\},  \label{eqn_fp7}
\end{align}
where for indices $a,b$,  $\eta_{a,b}$ are i.i.d.\ $\Exp(1)$ random variables and $X_a,Y_b$ are i.i.d.\ copies of $X,Y$, respectively.

Now, using $T_1(\cdot),T_2(\cdot)$, we define a random variable map $S_1:\mathcal{P}(\R)\times \mathcal{P}(\R)\rightarrow \mathcal{P}(\R)\times \mathcal{P}(\R)$. The advantage of defining it on the space $\mathcal{P}(\R)\times \mathcal{P}(\R)$ (as opposed to only for $X$ or only for $Y$) is that we will be able to establish that $S_1(\cdot,\cdot)$ has a nice monotonicity property with respect to the stochastic order over both coordinates.
Specifically, for any pair of laws $(X,Y)$, define $S_1:\mathcal{P}(\mathbb{\R})\times \mathcal{P}(\R)\rightarrow \mathcal{P}(\mathbb{\R})\times \mathcal{P}(\R)$ such that 
\begin{equation}
\label{eq:T4map}
  \begin{aligned}
    S_1(X,Y)&=(\min\{\eta-Y, T_2(X)\},T_1(\bar{X})).  
\end{aligned}  
\end{equation}
where $\bar{X}$ is an independent copy of $X$. Furthermore, define $S_2:\mathcal{P}(\mathbb{\R})\times \mathcal{P}(\R)\rightarrow \mathcal{P}(\mathbb{\R})\times \mathcal{P}(\R)$ such that $S_2(\cdot,\cdot)=S_1\circ S_1(\cdot,\cdot)$.
First, observe that it is sufficient to establish that $S_1(\cdot,\cdot)$ has a unique fixed point. 

\begin{claim}
\label{claim:randomvariterate_sufficiency_main}
$S_1(\hat{X},\hat{Y})=(\hat{X},\hat{Y})$ iff $(X=\hat{X},Y=\hat{Y})$ satisfies the RDE in \eqref{eqn_fp3_early} and \eqref{eqn_fp4_early}.
\end{claim}
\begin{proof}
    The proof follows from the definition of the RDE in \eqref{eqn_fp3_early} and \eqref{eqn_fp4_early} and the definition of $S_1(\cdot,\cdot)$.
\end{proof}

We define our notion of stochastic ordering over pairs of laws as follows: for two pairs of random variables $(X,Y)$ and $(X',Y')$, we define $(X,Y) \le_{\text{st}} (X',Y')$ if $X\le_{\text{st}} X'$ and $Y\le_{\text{st}} Y'$.
Observe that for the map $S_1(\cdot,\cdot)$, using a quantile coupling of each of the independent draws of these variables and coupling the exponential random variable draws, we see that the operation $t-X$ (or $t-Y$) for some real number $t$ reverses stochastic order. Further, the minimum operator preserves that order. The monotonicity claim for $S_1(\cdot,\cdot)$, whose proof can be found in \cref{appendix_claim:monotonicity_1}, is as follows.
\begin{claim}
\label{claim:monotonicity_1}
If $(X,Y)\le_{\text{st}} (X',Y')$, then 
\begin{align}
 S_1(X,Y) \ge_{\text{st}} S_1(X',Y')
 \qquad\text{and}\qquad
    S_2(X,Y) \le_{\text{st}} S_2(X',Y').
\end{align}
\end{claim}

\subsubsection{Truncated Random Variable Map and Existence and Uniqueness of a Solution}
We now approximate our map by truncating it to values in $[-L,L]$ for $L>0$. We denote the truncated map by $S_{1,L}(\cdot,\cdot)$. We conclude the existence of a fixed point $(\hat{X}_L,\hat{Y}_L)$ (not necessarily unique) for $S_{1,L}$ via two different approaches: 
\begin{enumerate}
    \item For the first approach, we use the Schauder-Tychonoff theorem~\cite{schauder1930fixpunktsatz} since the set $[-L,L]$ is compact and our map is continuous w.r.t.\ the weak topology.
    \item For the second approach, we use the monotonicity of the map $S_{1,L}(\cdot,\cdot)$ and formulate the fixed point problem as an ordinary differential equation (ODE) in the CDFs of $X$ and $Y$ to establish a unique fixed point $(\hat{X}_L,\hat{Y}_L)$ for $S_{1,L}$. 
\end{enumerate}
We detail both of these approaches since the first approach is a more standard technique and the second one is novel and, we believe, may provide some insight into solutions of RDEs and could potentially be used in proving uniqueness of the fixed point for \eqref{eqn_fp3-1} and \eqref{eqn_fp4-1}. However, we do not really need uniqueness of the fixed point of $S_{1,L}$ for our forthcoming arguments. 

Ultimately, we argue that the sequence of fixed points $(\hat{X}_L,\hat{Y}_L)$ is tight w.r.t.\ $L$ and, by Prokhorov's theorem \cite[Theorem~5.1]{billingsley1999convergence}, we get that there is a subsequential limit of this sequence, i.e., there is some subsequence $\{L_n\}\rightarrow \infty$ such that 
\begin{align}
    (\hat{X}_{L_n},\hat{Y}_{L_n})\rightarrow (\hat{X},\hat{Y})
\end{align}
where $(\hat{X},\hat{Y})\in \mathcal{P}(\R)^2$. Further, using a weak continuity argument, we can conclude that $(\hat{X},\hat{Y})$ is a fixed point of $S_1(\cdot,\cdot)$. Finally, using properties of the distribution of $H_{\infty,\opt}^{PM}$, we can conclude that $(\hat{X},\hat{Y})$ is a unique fixed point of $S_1(\cdot,\cdot)$. We provide some details now (all the proofs can be found in \cref{appendix_RDEPMexistence}).

Toward that end, we define our random variables in the truncated region $[-L,L]$ for any $L>0$ and consider the corresponding truncated map. Specifically, we define the truncation operator as follows:
\begin{align}
    \text{trunc}_L(z):=\max\{-L,\min\{z,L\}\}
\end{align}
%define the following for $(X,Y)\in \mathcal{P}([-L,L])\times \mathcal{P}([-L,L])$: 

%First, 
%\begin{align}
%   T_{1,L}(X)&\overset{d}{=}\begin{cases}
%        T_1(X), \;&\text{if $T_1(X)\in[-L,L]$};\\
%       -L,\;&\text{if $T_1(X)<-L$};\\
%       L,\;&\text{if $T_1(X)>L$}.
%    \end{cases} \label{eqn_fp8_main}
%\end{align}
%And $T_{2,L}(X)$ is defined similarly. 
Next, we define $S_{1,L}(\cdot,\cdot)$ such that
\begin{align}
    S_{1,L}(X,Y)&\overset{d}{=}(\text{trunc}_L(\min\{\eta-Y, T_{2}(X)\},T_{1}(\bar{X}))),
\end{align}
where $\bar{X}$ is an independent copy of $X$. 
We define $S_{2,L}(\cdot,\cdot)=S_{1,L}\circ S_{1,L}(\cdot,\cdot)$.  

Then, using the Schauder-Tychonoff fixed point theorem~\cite{schauder1930fixpunktsatz}, we have the following lemma, whose proof can be found in \cref{appendix_lem:schauder_fp_1}.
\begin{lemma}
\label{lem:schauder_fp_1}
For each $L>0$, there exists a fixed point $(\hat{X}_L,\hat{Y}_L)$ for the map $S_{1,L}(\cdot,\cdot)$.
\end{lemma}

We also outline an alternate proof which helps us establish that $S_{1,L}(\cdot,\cdot)$ has a unique fixed point for each $L>0$. First, we have the following claim about monotonicity for $S_{1,L}(\cdot,\cdot)$ and $S_{2,L}(\cdot,\cdot)$.  
\begin{claim}
\label{claim:monotonicity_2_main}
If $(X,Y)\le_{\text{st}} (X',Y')$, then 
\begin{align*}
    S_{1,L}(X,Y) \ge_{\text{st}} S_{1,L}(X',Y')
    \qquad\text{and}\qquad
    S_{2,L}(X,Y) \le_{\text{st}} S_{2,L}(X',Y').
\end{align*}
\end{claim}
Using the monotonicity of $S_{2,L}(\cdot,\cdot)$, we are able to establish that  any initialization $(X^{(0)},Y^{(0)})\in \mathcal{P}[-L,L]^2$ eventually converges to some fixed point of $S_{2,L}$. However, it may be the case that this leads to $2$-cycles for $S_{1,L}(\cdot,\cdot)$, i.e., there exist two pairs of laws $(X_1,Y_1)$ and $(X_2,Y_2)$ where $(X_1,Y_1)\overset{d}{\neq}(X_2,Y_2)$ such that 
\begin{align}
    S_{2,L}(X_1,Y_1)=(X_1,Y_1)
    \qquad\text{and}\qquad
    S_{2,L}(X_2,Y_2)=(X_2,Y_2).
\end{align}
However, using the ODE formulation of the fixed point of $S_{1,L}(\cdot,\cdot)$, we are able to rule out any $2$-cycles and, using the antimonotonicity of $S_{1,L}(\cdot,\cdot)$, claim that it has a unique fixed point for each $L>0$. 

\begin{lemma}
\label{lem:onestepifftwostep_main}
For any finite $L>0$, there exists a  fixed point $(\hat{X}_L,\hat{Y}_L)$ such that 
\begin{align}
    S_{2,L}(\hat{X}_L,\hat{Y}_L)=(\hat{X}_L,\hat{Y}_L)
\end{align}
and further, we have that 
\begin{align}
    S_{1,L}(\hat{X}_L,\hat{Y}_L)=(\hat{X}_L,\hat{Y}_L).
\end{align}
\end{lemma}
\begin{proof}
We invoke the monotonicity lemma from \cite{aldous2005survey} since our map $S_2(\cdot,\cdot)$ preserves stochastic ordering in both coordinates. Further, observe that since the space is bounded, it has a unique minimal element and a unique maximal element, given by $(\delta_{-L},\delta_{-L})$ and $(\delta_L,\delta_L)$, respectively. 
\end{proof}

Once we have the existence of unique fixed points $(\hat{X}_L,\hat{Y}_L)$ for the truncated map $S_{1,L}$ (and $S_{2,L}$), the next step is to show that a limit exists as $L\rightarrow \infty$, namely,
\begin{equation}
\label{eq:limitoftruncatedfp_1}
    \begin{aligned}
    \lim_{L\rightarrow \infty}(\hat{X}_L,\hat{Y}_L) =(\hat{X},\hat{Y})
\end{aligned}
\end{equation}
and further $(\hat{X},\hat{Y})$ is a fixed point of the untruncated maps $S_1(\cdot,\cdot)$ and $S_2(\cdot,\cdot)$. However, establishing the existence of the limit in \eqref{eq:limitoftruncatedfp_1} turns out to be particularly hard.
We first establish the weaker property of tightness of the sequence $(\hat{X}_L,\hat{Y}_L)$. Then by Prokhorov's theorem~\cite[Theorem~5.1]{billingsley1999convergence}, we get subsequential convergence for some subsequence of $(\hat{X}_L,\hat{Y}_L)$  as follows:
\begin{align}
    \lim_{n\rightarrow \infty}(\hat{X}_{L_n},\hat{Y}_{L_n}) =(\hat{X},\hat{Y}).
\end{align}
From now on, we restrict $L$ to integer values.
We have the following lemma:
\begin{lemma}
\label{lem:tightness_trun_fp_1}
The sequence  $(\hat{X}_L,\hat{Y}_L)$  is tight in $L$. That is, given $\varepsilon>0$, there exists a sufficiently large $R:=R(c,\varepsilon )$ (independent of $L$) such that we have the following for all sufficiently large $L\geq L_0$:
\begin{align}
    \p[|\hat{X}_L|>R]+\p[ |\hat{Y}_L|>R]\leq \varepsilon.
\end{align}\end{lemma}
We now outline the steps to show that the sequence of fixed points $(\hat{X}_L,\hat{Y}_L)$  is tight in $L$ (the complete proof can be found in \cref{appendix_lem:tightness_trun_fp_1}). We will convert the RDE into a system of ordinary differential equations (ODEs) in four functions $a_X(x),b_X(x), a_Y(x),b_Y(x)$ for $x>0$:
\begin{align}
    a_X(x)&=\p[\eta-\hat{X_L}>x],
    & a_Y(x) &=\p[\eta-\hat{Y_L}>x],\\
    b_X(x)&=\p[\eta-\hat{X_L}<-x],
    & b_Y(x) &=\p[\eta-\hat{Y_L}<-x].
\end{align}
Further, we characterize the equilibria for any ODE trajectory given by $(a_X(x),b_X(x),a_Y(x),b_Y(x))$ along with a conservation inequality based on our ODE functions. 
Finally, we show that the trajectory in $x$ can stay close to any equilibrium of the ODE only for a finite distance independent of $L$, which will imply tightness.

\subsubsection{ODE in the CDF Variables}
We first express our RDE as an ODE in the aforementioned variables.
We will define a couple of quantities that will be used in expressing the ODE system: 
\begin{align}
    G_1(s):=\frac{e^{c(1-\rho)s}-1}{e^{c(1-\rho)}-1}
    \qquad\text{and}\qquad
    G_2(s):= 1-G_1(1-s)
\end{align}

Now, we write the ODE system in $a_X(x)$, $b_X(x)$, $a_Y(x)$, and $b_Y(x)$. The proof of the following lemma can be found in \cref{appendix_lem:ODEdef_1}. 
\begin{lemma}
\label{lem:ODEdef_1}
For $x\geq 0$, consider the following system of ODEs in $a_X(x)$, $b_X(x)$, $a_Y(x)$, and $b_Y(x)$:
\begin{align}
    &\begin{aligned}
        a_X' &= b_Y + (1-\rho)G_2(b_X)(1-b_Y) - a_X, \\
        a_Y' &= G_2(b_X) - a_Y, \\
        b_X' &= b_X - a_Y\bigl(\rho + (1-\rho)G_1(a_X)\bigr), \\
        b_Y' &= b_Y - G_1(a_X),
    \end{aligned}
    \label{eq:ODE_truncated_1_main}
    \\[0.5ex]
    &\begin{aligned}
        0 &\leq a_X + b_X \leq 1, \\
        0 &\leq a_Y + b_Y \leq 1.
    \end{aligned}
    \label{eq:ODE_truncated_2_main}
\end{align}
Then, $(a_{\hat{X}_L}(x),b_{\hat{X}_L}(x),a_{\hat{Y}_L}(x),b_{\hat{Y}_L}(x))$ satisfies the above ODE, where $(\hat{X}_L,\hat{Y}_L)$ is any fixed point of $S_{1,L}(\cdot,\cdot)$.
\end{lemma}
Note that the above ODE is not dependent on $L$.
Once we have tightness of the sequence $(\hat{X}_L,\hat{Y}_L)$, we consider a subsequence that has a weak limit, which we denote by $(\hat{X},\hat{Y})$. The next lemma (whose proof can be found in \cref{appendix_lem:tightness_fp_2}) establishes that $(\hat{X},\hat{Y})$ is indeed a fixed point of $S_1(\cdot,\cdot)$; this follows from the continuity of the sequence of our random variable maps $S_{1,L}$.
\begin{lemma}
\label{lem:tightness_fp_2}
Suppose that we have a sequence $(\hat{X}_L,\hat{Y}_L)$ that converges to the pair of random variables $(\hat{X},\hat{Y})$ as $L\rightarrow \infty$ such that for each $L>0$, $(\hat{X}_L,\hat{Y}_L)$ is a fixed point for $S_{1,L}(\cdot,\cdot)$. Then, $(\hat{X},\hat{Y})$ is a fixed point of $S_1(\cdot,\cdot)$.
\end{lemma}

Now that we have established the existence of a fixed point $(\hat{X},\hat{Y})$ for $S_1(\cdot,\cdot)$, we show that it is indeed unique. This needs two ingredients: (i) we show that any fixed point $\tilfp$ of $S_1(\cdot,\cdot)$ has exponential tails or has a moment-generating function (MGF) in some interval around $0$; (ii) we show that certain properties of the law of $H_{\infty,\opt}^{PM}$ are independent of the choice of fixed point of $S_1(\cdot,\cdot)$. The proof of the following lemma, given in \cref{appendix_lem:exp_tails_fixed_point_main}, uses the ODE formulation described above.

\begin{lemma}
\label{lem:exp_tails_fixed_point_main}
For any fixed point $\tilfp$ of the map $S_1(\cdot,\cdot)$ and any $0<\beta<\sqrt{1-c\rho}$, the following bound holds for all $t\in (-\beta,\beta)$: 
\begin{align}
    \sup_{t\in (-\beta,\beta)} \E[e^{t\tilde{X}}]+\E[e^{t\tilde{Y}}]\leq C_{\tilfp}<\infty.
\end{align}
Here the finite constant $C_{\tilfp}$ depends on the pair of laws $\tilfp$.
\end{lemma}

For the second bit, we have the following result, which arises from the minimality of $H_{\infty,\opt}^{PM}$ and is proved in \cref{corollary:minPMmeasurable}.
\begin{theorem}
\label{thm:involutioninvariant_fixed}
$H_{\infty,\opt}^{PM}$, which is the minimum involution invariant random matching on $T_{\infty}^{PM}$, is a measurable function of the edge lengths $w_{\infty}$.
\end{theorem}
We analyze the expected recovery at the root $\phi$ in $H_{\infty,\opt}^{PM}$ when the root has exactly $3$ children: $2$ unplanted children and $1$ planted child. By the above theorem, this quantity is independent of the choice of the fixed point $(\hat{X},\hat{Y})$ (or equivalently, its extended solution to \eqref{eqn_fp1}, \eqref{eqn_fp2} by virtue of \cref{lemma:splitRDEinf}). The boundedness of the MGFs of any such fixed point finally helps us conclude that   $(\hat{X},\hat{Y})$ is unique, and this proves \cref{thm:uniquenessRDE}.

\section{Conclusion}
\label{sec:conclusion}

%\todo{Finish up incorporating all the comments in the review, look at the major errors, maybe incorporate lwc proof, make the arxiv part ready after incorporating everything, cut down on things in the appendix for the journal, cover letter, remove the second plot and tables and insert that in the intro.}

We studied the planted subgraph problem in the standard Bernoulli model for planted matchings and planted spanning trees and presented a framework for a new estimator, which we call the Noisy Maximum Likelihood Estimator (NMLE) since the MLE in the worst case can recover only the degree-$1$ vertices in the observed graph. The NMLE does better by introducing random weights and computing a minimum-weight subgraph in the respective family. We analyze it using the theory of local weak convergence. In particular, for the planted matching problem, we show how to establish the existence and uniqueness of fixed points that solve recursive distributional equations arising from defining the minimum-weight planted matching on the infinite tree. It would be interesting to extend this methodology to other planted problems involving sparse graphs. 

\addcontentsline{toc}{section}{Acknowledgments}
\section*{AI Disclosure}

GPT-5.6 Sol was used in helping with the computations in \cref{appendix_RDEPMexistence} toward establishing the existence of a solution for the Recursive Distributional Equations \eqref{eqn_fp3-1} and \eqref{eqn_fp4-1}.
Google Deep Review was used to generate a preliminary review of the manuscript, which assisted the authors in polishing the content of the paper.

%Several open problems remain. In particular, can we extend our analysis to $k$-factors for $k\geq 2$. We believe this should be possible by analyzing the  NMLE on the corresponding infinite tree and showing the existence of solutions to those distributional equations. Can we analyze the case when $k=\omega(1)$, in which case the critical sparsity $c$ is expected to behave like $1/k$ (as established in \cite{GaudioSandonXuYang2025} for fixed $k$). Further, can we establish for other sparse objects like the planted nearest neighbor graph, or even have a result for the general case of planted sparse graphs where there exists a local weak limit. It would be interesting to understand when the NMLE converges to a corresponding (infinite) object on the resultant infinite tree. Also, can we show that there exists no fixed $c$ for planted spanning tree for which almost exact recovery is possible?

\begingroup
\setlength{\emergencystretch}{2em}
\printbibliography
\endgroup

\appendix

\section{Numerical Data and Plots}

\subsection{Planted Spanning Tree}
We plot the expected recovery of the NMLE for planted spanning trees in the large-$n$ limit. We denote this recovery by $\alpha^{ST}(c)$.

\begin{figure}[htbp]
    \centering
    \includegraphics[width=\textwidth]{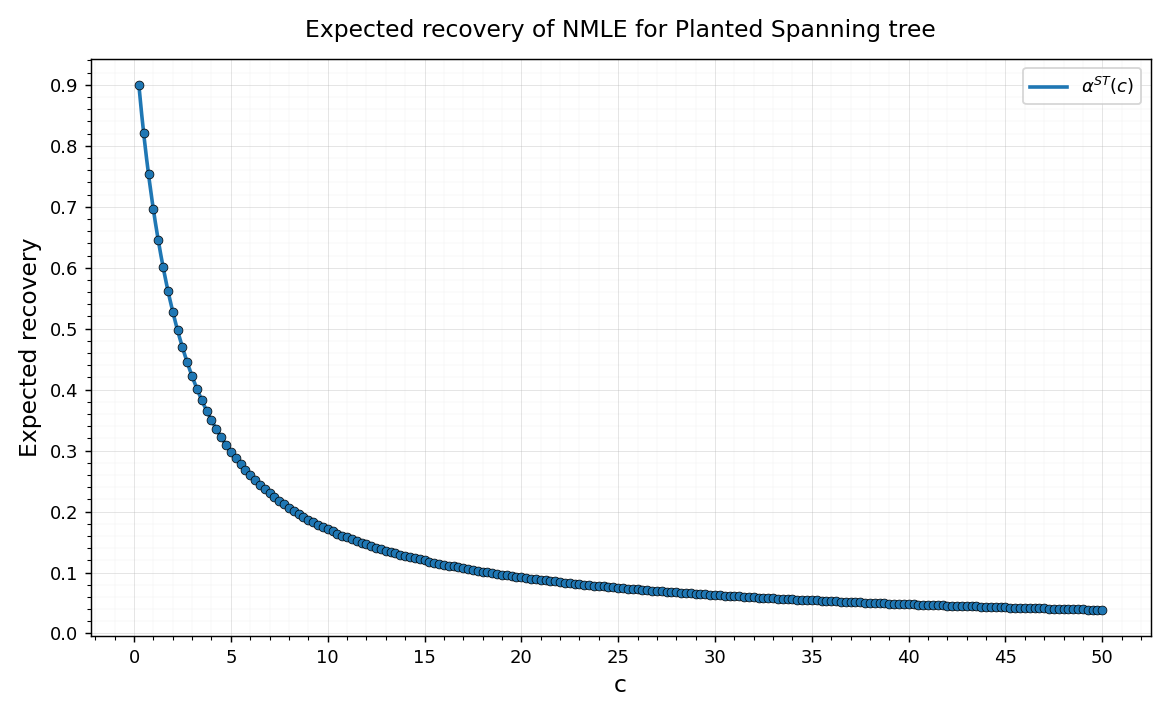}
    \caption{Expected recovery of the NMLE for planted spanning trees.}
    \label{fig:ST_NMLE_recov}
\end{figure}

\begin{table}[htbp]
    \centering
    \label{tab:NMLEST}
    \begin{filecontents*}{figures-and-data/expected_recovery_every_9_rowsforST.csv}
c,Expected recovery
0.25,0.8998
2.5,0.4695
4.75,0.3096
7.0,0.2299
9.25,0.1826
11.5,0.1515
13.75,0.1294
16.0,0.1130
18.25,0.1002
20.5,0.0900
22.75,0.0818
25.0,0.0749
27.25,0.0690
29.5,0.0641
31.75,0.0597
34.0,0.0560
36.25,0.0527
38.5,0.0497
40.75,0.0471
43.0,0.0447
45.25,0.0425
47.5,0.0406
49.75,0.0388
50.0,0.0386
\end{filecontents*}
\csvreader[
    head=false,
        filter test=\ifnumgreater{\thecsvinputline}{1},
        tabular=|c|c|,
        table head=\hline
           $c$ & $\alpha^{ST}(c)$ \\ \hline,
        late after line=\\,
        table foot=\hline
    ]{figures-and-data/expected_recovery_every_9_rowsforST.csv}{}{\csvcoli & \csvcolii}
    \caption{Expected fractional recovery as a function of $c$ for the NMLE in the planted spanning tree model}
\end{table}

\newpage

\subsection{Planted Perfect Matching}
We plot the expected recovery of the NMLE for planted perfect matchings in the large-$n$ limit. We denote this recovery by $\alpha^{PM}(c)$ and compare it with the expected recovery of the degree-$1$ estimator, denoted by $\alpha_1^{PM}(c)$, which is computed by the expression given in \cref{thm:expected_recov_NMLE_PM}. To compute $\alpha_2^{PM}(c)$, we iterate the random variable map $S_1(\cdot,\cdot)$ as given in \eqref{eq:T4map} from initial conditions $(X^{(0)},Y^{(0)})=(\delta_0,\delta_0)$ for $200$ iterations.

\begin{figure}[!htbp]
    \centering
    \includegraphics[width=\textwidth]{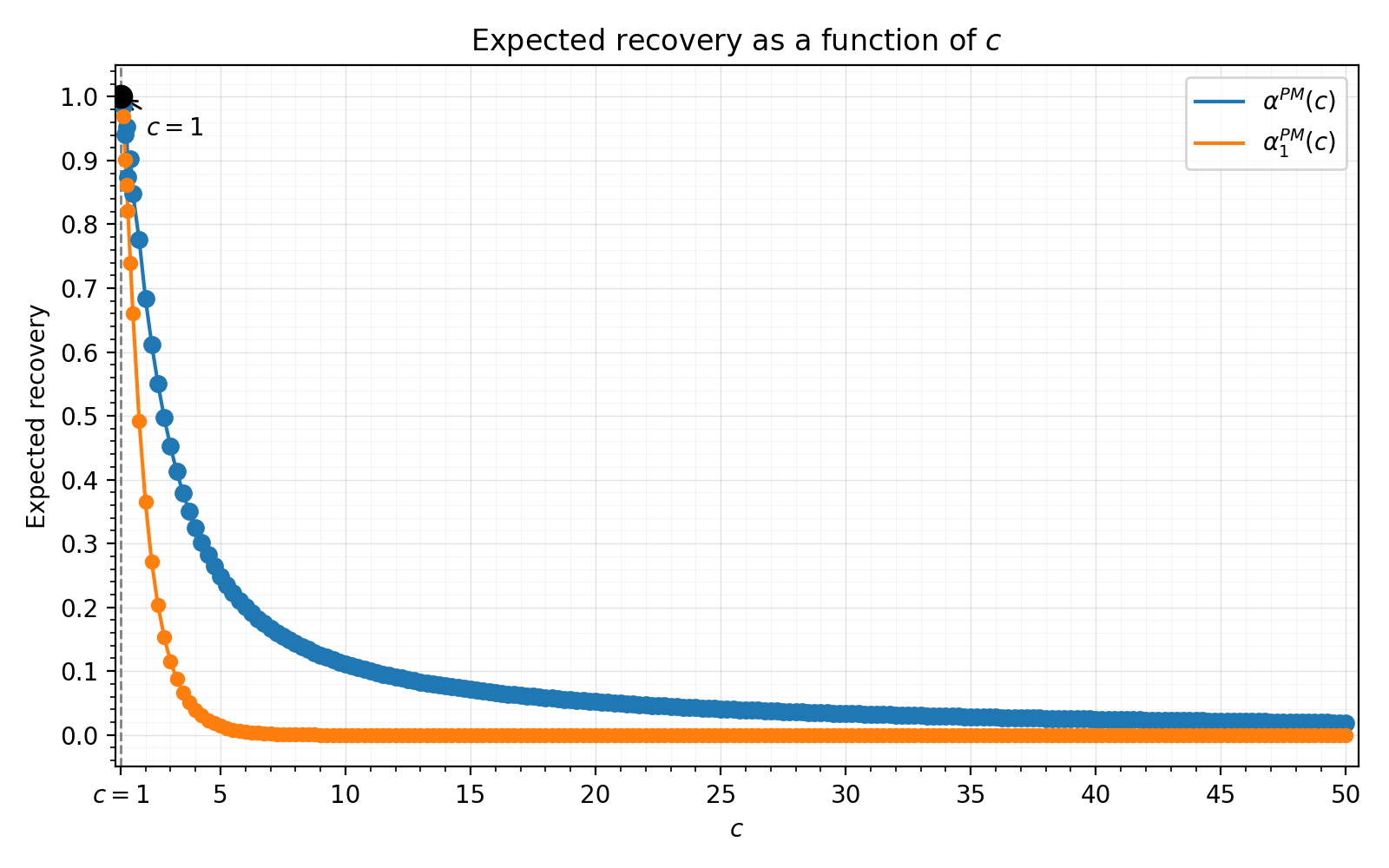}
    \caption{Expected recovery of the NMLE for planted perfect matchings. $\alpha_1^{PM}(c)$ denotes the recovery of the degree-$1$ estimator analyzed in \cite{GaudioSandonXuYang2025}.}
    \label{fig:PM_NMLE_recov}
\end{figure}

\newpage
\begin{table}[htbp]
    \centering
    \label{tab:NMLEPM}
    \begin{filecontents*}{figures-and-data/expected_recovery_rows_1_10_19.csv}
c,$\alpha(c)$,$\alpha_1(c)$
1.0000,1.0000,1.0000
2.2500,0.6121,0.2717
4.5000,0.2821,0.0233
6.7500,0.1744,0.0024
9.0000,0.1252,0.0002
11.2500,0.0974,0.0000
13.5000,0.0797,0.0000
15.7500,0.0674,0.0000
18.0000,0.0583,0.0000
20.2500,0.0513,0.0000
22.5000,0.0458,0.0000
24.7500,0.0413,0.0000
27.0000,0.0376,0.0000
29.2500,0.0345,0.0000
31.5000,0.0318,0.0000
33.7500,0.0295,0.0000
36.0000,0.0275,0.0000
38.2500,0.0258,0.0000
40.5000,0.0242,0.0000
42.7500,0.0229,0.0000
45.0000,0.0216,0.0000
47.2500,0.0205,0.0000
49.5000,0.0192,0.0000
50.0000,0.0188,0.0000
\end{filecontents*}
\csvreader[
    head=false,
        filter test=\ifnumgreater{\thecsvinputline}{1},
        tabular=|c|c|c|,
        table head=\hline
           $c$ & $\alpha^{PM}(c)$ & $\alpha_1^{PM}(c)$ \\ \hline,
        late after line=\\,
        table foot=\hline
    ]{figures-and-data/expected_recovery_rows_1_10_19.csv}{}{\csvcoli & \csvcolii & \csvcoliii}
    \caption{Expected fractional recovery as a function of $c$ for the NMLE and the degree-$1$ estimator in the planted perfect matching model}
\end{table}

\section{Proofs for Planted Spanning Trees}
\label{appendix_plantedSTproofs}

\begin{lemma}
\label{appendix_lem:extinction_eqn}
For any $w\in\mathbb{R}$ and $(x,z)\in \R^2$, define functions $y_1(w,x,z)$ and $y_2(w,x,z)$ as follows: 
\begin{align}
    y_1(w,x,z)&=(1-F(w)+F(w)x)(e^{-F(w)(1-z)})(e^{-cF(w)(1-x)}) \label{appendix_eqn:extinction_1}\\
    y_2(w,x,z)&=(e^{-F(w)(1-z)})(e^{-cF(w)(1-x)})         \label{appendix_eqn:extinction_2}
\end{align}

Then, for any $w\in \mathbb{R}_{\geq 0}$, $(p_U(w),p_B(w))$ is the coordinate-wise smallest fixed point of the equation given by 
\begin{align*}
    (x,z)&=(y_1(w,x,z),y_2(w,x,z))
\end{align*}
In other words, they satisfy
\begin{align}
    p_U(w)&=(1-F(w)+F(w)p_U(w))(e^{-F(w)(1-p_B(w))})(e^{-cF(w)(1 -p_U(w))})  \label{appendix_eqn:extinction_3} \\
    p_B(w)&=(e^{-F(w)(1-p_B(w))})(e^{-cF(w)(1-p_U(w))})        \label{appendix_eqn:extinction_4} 
\end{align}
\end{lemma}
\begin{proof}
Using the branching structure of $T_{\infty}^{ST,(w)}$, we analyze $p_U(w)$ by using the claim that the component containing $\phi$ is finite if and only if all the subtrees rooted at its children are finite. We use the claim similarly for the subtree of a planted child of $\phi$, say, $\tilde{1}$, to compute $p_B(w)$. Now, recall that in our descendant distribution we have two kinds of nodes: 1) nodes like $\phi$ and 2) nodes like the children of $\phi$ which are of the form $ \tilde{i}$ for $i\geq 1$. This characterization is based on a node's descendant distribution in $T_{\infty}^{ST}$. Then consider representing the descendants of any node $u$ in $T_{\infty}^{ST}$ by $T_{\infty}^{ST}(d(u))$, where $T_{\infty}^{ST}(d(u))$ is given by a random variable $(a_u,b_u)$, where $a_u$ represents children of type $1$ and $b_u$ represents nodes of type $2$ among the descendants of $u$. Then, we have that
\begin{align*}
   T_{\infty}^{ST}(d(\phi))& \stackrel{d}{=}  T_{\infty}^{ST}(d(\tilde{1}))+(1,0)
\end{align*}
Now, we show how to write an equation for $p_B(w)$ recursively. Condition on the numbers $k_1$ of planted children and $k_2$ of unplanted children, where $k_1\sim \poi(F(w))$ (since the probability of an edge surviving is $F(w)$) and $k_2\sim \poi(cF(w))$. By independence of the subtrees rooted at distinct children of the current node, we get
\begin{align}
    p_B(w)&=\left(\sum_{k_1\geq 0}e^{-F(w)}\frac{F(w)^{k_1}}{k_1!}p_B(w)^{k_1} \right)\cdot \left(\sum_{k_2\geq 0}e^{-cF(w)}\frac{(cF(w))^{k_2}}{k_2!}p_U(w)^{k_2} \right)\\
    p_B(w)&=(e^{-F(w)(1-p_B(w))})(e^{-cF(w)(1-p_U(w))})
\end{align}
Similarly, for the case of $p_U(w)$, the only additional term is the extinction probability of an additional unplanted child's subtree, which is simply given by $(1-F(w)+p_U(w)F(w))$.
\end{proof}

To prove properties of the fixed point, we have the following claim:
\begin{claim}
\label{appendix_claim:fpst_1}
For any $c>0$ and any $w$ such that $F(w)\in(0,1)$, the equations in \eqref{appendix_eqn:extinction_1} and \eqref{appendix_eqn:extinction_2} have at most $1$ fixed point in $(0,1)^2$ for $(p_U(w),p_B(w))$. Further, we have the following:\begin{align*}
p_U(w)=\frac{p_B(w)(1-F(w))}{1-p_B(w)F(w)}
\end{align*}
Further, $p_U(.)=p_B(.)=1$ is always a solution to the fixed point equations and for $w:F(w)\leq \frac{2+c-\sqrt{4c+c^2}}{2}$, $p_U(w)=p_B(w)=1$ is the only solution. Otherwise, $p_B(w)<1$ (and hence $p_U(w)<1$) is the extinction probability given by the coordinatewise (in $(x,z)$) minimal solution to the corresponding equations.\end{claim}
\begin{proof}
$p_U(w)=\frac{p_B(w)(1-F(w))}{1-p_B(w)F(w)}$ just follows from dividing equation \eqref{appendix_eqn:extinction_1} by equation  \eqref{appendix_eqn:extinction_2}. Now, we observe that equations \eqref{appendix_eqn:extinction_1} and \eqref{appendix_eqn:extinction_2} depend only on $F(w)$ and $x,z$. Hence, we may as well write $y_1(w,x,z)=y_3(F(w),x,z)$ and $y_2(w,x,z)=y_4(F(w),x,z)$ and can rewrite those equations in terms of $y_3$ and $y_4$. Hence, $p_U(w)$ can be written as $p_1(F(w))$ and $p_B(w)$ as $p_2(F(w))$.
Hence, $p_2(q)$ is a fixed point for 
\begin{align*}
    p_2(q)&=(e^{-q(1-p_2(q))})(e^{-cq(1-\frac{p_2(q)(1-q)}{1-p_2(q)q})})  
\end{align*}
To analyze the above, we consider the function $g(.):\mathbb{R}\rightarrow \mathbb{R}$ such that for any $l$ and $q=F(w)\in[0,1]$,
\begin{align*}
  g(l,q)&=  (e^{-q(1-l)})(e^{-cq(1-\frac{l(1-q)}{1-ql})})
\end{align*}
 Then, for any fixed $q\in[0,1]$, $g(l,q)$ is increasing in $l$ for $l\in [0,1]$. Further, $g(1,q)=1$ and $g(0,q)=e^{-q(c+1)}>0$ and we now establish that $\frac{\partial g(l,q)}{\partial l}$ is increasing in $l\in[0,1]$ for each $q\in[0,1]$. Hence, $g(.,q)$ is convex and therefore has exactly one other fixed point if and only if $\frac{\partial g(l,q)}{\partial l}|_{l=1}>1$. Hence, 
\begin{align*}
       \frac{\partial g(l,q)}{\partial l}=g(l,q)q(1+\frac{c(1-q)}{(1-ql)^2}).
\end{align*}
Therefore, $\frac{\partial g(l,q)}{\partial l}|_{l=1}>1$ if and only if $q(1+\frac{c}{1-q})>1$, which holds if and only if 
$q^2-(2+c)q+1<0$. Since $q=F(w)\in(0,1)$ and the larger root of this quadratic exceeds $1$, this is equivalent to $F(w)>\frac{2+c-\sqrt{4c+c^2}}{2}$. 
\end{proof}

Thus, for each fixed $w$ such that $\frac{2+c-\sqrt{4c+c^2}}{2}<F(w)<1$, both extinction probabilities lie strictly between $0$ and $1$.

\begin{theorem}
\label{appendix_thm:frac_recovery_MSTN}
The expected asymptotic fractional recovery of our estimator is given by
\begin{align*}
\left(\int_{-\infty}^{\infty} [1-(1-p_B(w))(1-p_U(w))]dF(w)\right)\end{align*}
\end{theorem}
\begin{proof}
We use the definition of $H_{\infty,\opt}^{ST}$ to evaluate whether a planted edge $\{\phi,\tilde{i}\}\in H_{\infty,\opt}^{ST}$ for $i\geq 0$. Hence, it is sufficient to compute the probability that at least one of $C_\phi$ and $C_{\tilde{i}}$ is finite in the truncated graph $T_{\infty}^{ST,(w)}$ where $w(\{\phi,\tilde{i}\})=w$.  We write out the expected recovery of the planted edges and, by linearity of expectation, it is sufficient to compute their individual expected recoveries in $T_{\infty}^{ST}$. Toward that end, we first evaluate the expected recovery of the edge $\{\phi,\tilde{0}\}$. Hence, we claim that this is simply given by 
\begin{align*}
  \E[\mathds{1}_{\{\phi,\tilde{0}\}\in H_{\infty,\opt}^{ST}(T_\infty^{ST})}] &=   \left(\int_{-\infty}^{\infty} [1-(1-p_B(w))(1-p_U(w))]dF(w)\right)
\end{align*}
This follows by observing that the extinction probability of $T_{\infty}^{ST,(w)}$ after deleting the component 
corresponding to the child $\tilde{0}$ is just $p_B(w)$. Furthermore, the subtree rooted at the child $\tilde{0}$ has extinction probability $p_U(w)$ in $T_{\infty}^{ST,(w)}$. 

Define the random set of neighbors of $\phi$ which are of the form $ \tilde{j}$ for $j\geq 1$ to be the set $N_1(\phi)$. 
Next, we condition on the number of planted neighbors of $\phi$ being $i\geq 1$ and compute the expected recovery in this case for the edge $\{\phi,\tilde{j}\}$ for $j\leq i$. But observe that by symmetry, for $j\leq j'$ such that $j,j'\leq i$ we have that 
\begin{align*}
    \E[\mathds{1}_{\{\phi,\tilde{j}\}\in H_{\infty,\opt}^{ST}(T_\infty^{ST})}|d'(\phi)=i] &=\E[\mathds{1}_{\{\phi,\tilde{j'}\}\in H_{\infty,\opt}^{ST}(T_\infty^{ST})}|d'(\phi)=i],
\end{align*}
where $d'(\phi)$ refers to the non-designated planted degree of $\phi$. 

Hence, it is sufficient to evaluate $\E[\mathds{1}_{\{\phi,\tilde{1}\}\in H_{\infty,\opt}^{ST}(T_\infty^{ST})}|d'(\phi)=i]$ for all $i\geq 1$ and use the tower property to compute the final expected overlap with the planted edges.  Hence, we compute the following:
\begin{multline*}
    \E[\mathds{1}_{\{\phi,\tilde{1}\}\in H_{\infty,\opt}^{ST}(T_\infty^{ST})}|d'(\phi)=i] =\int_{-\infty}^{\infty}(1-(1-p_B(w))\cdot \\ 
    ((1-F(w)+F(w)p_U(w))(1-F(w)+F(w)p_B(w))^{i-1}(e^{-cF(w)(1 -p_U(w))})))dF(w)
\end{multline*}

Now, writing out the expectation for these planted edges, we have that 
\begin{align*}
& \E[|E(H_{\infty,\opt}^{ST}(T_\infty^{ST})\cap N_1(\phi))|]\\ 
={}& \sum_{i\geq 1}\sum_{j\leq i}\E[\mathds{1}_{\{\phi,\tilde{j}\}\in H_{\infty,\opt}^{ST}(T_\infty^{ST})}|d'(\phi)=i]\cdot  \p[d'(\phi)=i] \\
={}& \sum_{i\geq 1}i\cdot \E[\mathds{1}_{\{\phi,\tilde{1}\}\in H_{\infty,\opt}^{ST}(T_\infty^{ST})}|d'(\phi)=i]\cdot  \p[d'(\phi)=i]\\
={}& \sum_{i\geq 1}\frac{e^{-1}i}{i!}\cdot \int_{-\infty}^{\infty}(1-(1-p_B(w))\cdot\\ 
   &((1-F(w)+F(w)p_U(w))(1-F(w)+F(w)p_B(w))^{i-1}(e^{-cF(w)(1 -p_U(w))})))dF(w)\\
   ={}& \left(\int_{-\infty}^{\infty} [1-(1-p_B(w))(1-p_U(w))]dF(w)\right)
\end{align*}
where the last equality follows from \eqref{eqn:extinction_4}. To see that, we have the following:
\begin{align*}
    &\sum_{i\geq 1}\frac{e^{-1}i}{i!} ((1-F(w)+F(w)p_B(w))^{i-1}) 
     ((1-F(w)+F(w)p_U(w))(e^{-cF(w)(1 -p_U(w))})) \\
    ={}& (1-F(w)+F(w)p_U(w)) \cdot e^{-F(w)(1-p_B(w))} \cdot (e^{-cF(w)(1 -p_U(w))})\\
    ={}& (1-p_U(w)).
\end{align*}
Further, observe that we can exchange the integral and the sum in the third equality by Fubini's theorem since the integrand is non-negative. 

Therefore, we have that the expected asymptotic fractional recovery of our estimator is given by
\begin{align*}
  & \frac{1}{2}\E[ H_{\infty,\opt}^{ST}(T_\infty^{ST}),H_\infty^*, \phi)] \\
  ={}& \frac{1}{2}\left(\E[\mathds{1}_{\{\phi,\tilde{0}\}\in H_{\infty,\opt}^{ST}(T_\infty^{ST})}]+\sum_{i\geq 1}\E[\mathds{1}_{\{\phi,\tilde{j}\}\in H_{\infty,\opt}^{ST}(T_\infty^{ST})}|d'(\phi)=i]\cdot \p[d'(\phi)=i] \right)\\  
  ={}& \left(\int_{-\infty}^{\infty} [1-(1-p_B(w))(1-p_U(w))]dF(w)\right)
\end{align*}
\end{proof}

We want to show concentration of the recovery of our estimator around the expectation.

%\todo{Finish this proof later}
\begin{theorem}
\label{appendix_thm:covar_ST}
For any $\varepsilon>0$, 
\begin{align*}
    \lim_{n\to\infty} \p\bigg(\bigg|r(G_n,w_n,H_n^\star, H_{n,\opt}^{ST})-\alpha^{ST}(c)\bigg|>\varepsilon\bigg) = 0.
\end{align*}
\end{theorem}
\begin{proof}
We establish now that 
\begin{align*}
\Var[r(G_n,w_n,H_n^\star, H_{n,\opt}^{ST})]\rightarrow 0,   
\end{align*}
where we use $r(\cdot)$ to incorporate the joint distribution of $(G_n,w_n,H_n^\star, H_{n,\opt}^{ST})$. 
In other words, we prove that
\begin{align}
\Var[r(G_n,w_n,H_n^\star, H_{n,\opt}^{ST})]&=\Var\left[\frac{1}{2(n-1)}\cdot  \sum_{u\in V_n}r(G_n,w_n,u,H_n^\star, H_{n,\opt}^{ST})\right]&\rightarrow 0  \label{appendix_eqn_var:ST} \\
&=\left(\frac{n}{2(n-1)}\right)^2 \text{Cov}[r(G_n,w_n,u,H_n^\star, H_{n,\opt}^{ST}),r(G_n,w_n,v,H_n^\star, H_{n,\opt}^{ST})] &\rightarrow 0\\
\iff \text{Cov}[r_n(u),r_n(v)] &\rightarrow 0 \label{appendix_eqn_cov:ST_1}
\end{align}
for a uniformly chosen pair $(u,v)\in V_n\times V_n$ and the shortened notation $r_n(u)$ which denotes local recovery of vertex $u$ for $H_{n,\opt}^{ST}$. Once we have the above, we conclude by Chebyshev's inequality that
\begin{align*}
    & \p\bigg(\bigg|r(G_n,w_n,H_n^\star, H_{n,\opt}^{ST})-\alpha^{ST}(c)\bigg|>\varepsilon\bigg) \\
    \leq{}& \p\bigg(\bigg|r(G_n,w_n,H_n^\star, H_{n,\opt}^{ST})-\E[r(G_n,w_n,H_n^\star, H_{n,\opt}^{ST})]\bigg|>\varepsilon/2\bigg)\\
    &+\p[|\E[r(G_n,w_n,H_n^\star, H_{n,\opt}^{ST})]-\alpha^{ST}(c)|>\varepsilon/2]\\
    \leq{}& \frac{4\Var[r(G_n,w_n,H_n^\star, H_{n,\opt}^{ST})]}{\varepsilon^2}
    +\p[|\E[r(G_n,w_n,H_n^\star, H_{n,\opt}^{ST})]-\alpha^{ST}(c)|>\varepsilon/2]
\end{align*}
Note that the first inequality is a consequence of the triangle inequality, and the second inequality is a consequence of Chebyshev's inequality. Now, note that the second term on the R.H.S. goes to $0$ since 
\begin{align*}
    \E[r(G_n,w_n,H_n^\star, H_{n,\opt}^{ST})]\rightarrow \alpha^{ST}(c)
\end{align*}
from \cref{claim:uniform_integ_ST_1}. Hence, once we have \eqref{appendix_eqn_cov:ST_1}, the theorem statement will follow. To show this, we will first define a finite depth approximation of the recovery function, i.e., we define the truncated recovery function $r_{n,t}(u)$ for a randomly chosen root $u$ and a depth parameter $t$ as follows: an edge $e= \{v_1,v_2\}\in H_{n,\opt,t}^{ST}$ iff in the resultant truncated graph $G_n^{(w_n(e))}$, there is some path containing $v_i$ for $i\in[2]$ that has length at least $t$ (in the unweighted sense). The new joint distribution is denoted by  $(G_{n,t},w_n,u,H_{n,t}^\star, H_{n,\opt,t}^{ST})$ for the corresponding depth $t$ approximation, where $H_{n,\opt,t}^{ST}$ is as defined above and $G_{n,t}$ and $H_{n,t}^{\star}$ are the depth-$t$ truncations of the original corresponding random variables $G_n$ and $H_n^\star$, respectively. We now claim that for any $\varepsilon>0$, there exists $n_0$ and $t_0$ such that for $n\geq n_0, t\geq t_0$ we have that 

\begin{align}
\label{appendix_eqn:cov_ST_1}
    \E[|r_{n,t}(\phi)-r_n(\phi)|]\leq \varepsilon
\end{align}
for a random root $\phi$. To see why this follows, define $r_{\infty}(\phi)$ and $r_{\infty,t}(\phi)$ to be the corresponding recovery random variables on $T_{\infty}^{ST}$. Then observe that 
\begin{align}
 r_{\infty,t} \rightarrow r_{\infty}   
\end{align}
almost surely. Fix $\varepsilon>0$ and choose a finite $t(\varepsilon)$ such that from bounded expectation of $r_{\infty,t},r_{\infty}$ (due to bounded expected planted degree) that
\begin{align}
    \E[|r_{\infty,t}(\phi)-r_{\infty}(\phi)|]\leq \varepsilon/3
\end{align}
From the MST convergence theorem, we also get that 
\begin{align}
    (r_n,r_{n,t})\overset{\text{loc}}{\rightarrow}(r_\infty,r_{\infty,t})
\end{align}
Again from uniform integrability of the planted degrees for the root we get that 
\begin{align}
    \E[|r_{n}(\phi)-r_{\infty}(\phi)|]\rightarrow 0,\;\;\; \E[|r_{n,t}(\phi)-r_{\infty,t}(\phi)|]\rightarrow 0
\end{align}
We can choose $n$ and $t$ large enough in the expressions above to get that 
\begin{align}
    \E[|r_n-r_{n,t}|]\leq \E[|r_n-r_{\infty}|]+\E[|r_\infty-r_{\infty,t}|]+\E[|r_{\infty,y}-r_{n,t}|]\leq \varepsilon
\end{align}
Hence, now we move on proving that the covariance term vanishes for uniformly and independently chosen $u$ and $v$:
\begin{align}
   \text{Cov}[r_n(u),r_n(v)]=\text{Cov}[r_{n,t}(u),r_{n,t}(v)]+\text{Cov}[r_n(u)-r_{n,t}(u),r_n(v)]+\text{Cov}[r_{n,t}(u),r_n(v)-r_{n,t}(v)] 
\end{align}
Observe that
\begin{align*}
  | \text{Cov}[r_n(u),r_n(v)]-\text{Cov}[r_{n,t}(u),r_{n,t}(v)] |\leq 8\E[|r_{n}(u)-r_{n,t}(u)|]\leq 8\varepsilon
\end{align*}
where we used the fact that $\text{Cov}[r_n(u),r_n(v)]=\Var(\bar{r_n})$ and $\bar{r_n}=\frac{1}{n}\sum_{w\in V_n}r_{n}(w)$. Further, we use the fact that $\bar{r_n}$ is bounded between $0$ and $2$. We now establish that $\text{Cov}[r_{n,t}(u),r_{n,t}(v)]\rightarrow 0$ with large enough $t$ and $n$ since the truncated recovery functions should be intuitively conditionally independent. We formalize it now. Define the event $E_{n,t}:=\{v\notin B_{2t}(u)\}$ which includes the event $\{B_t(u)\cap B_t(v)=\emptyset\}$. Moreover for any fixed $t$, we have that 
\begin{align*}
    \p[E_{n,t}^c]\rightarrow 0
\end{align*}
simply from the fact that $\E[|B_{2t}(u)|]\leq n^{o(1)}$ for fixed $t$. Now let $\mathcal{F}_n=\sigma(G_n,H_n^\star,u,v)$ which contains the unweighted graph, planted edge labels and roots, but not the edge weights. Define 
\begin{align*}
    m_{n,t}(u)=\E[r_{n,t}(u)|\mathcal{F}_n], \;\;\;\; m_{n,t}(v)=\E[r_{n,t}(v)|\mathcal{F}_n]
\end{align*}
On $E_{n,t}$, we have that $\text{Cov}[r_{n,t}(u),r_{n,t}(v)|\mathcal{F}_n]=0$ since the $t$-neighborhood balls are disjoint. Hence, the law of total covariance gives 
\begin{align}
    \text{Cov}[r_{n,t}(u),r_{n,t}(v)]=\E[\mathds{1}_{E_{n,t}^c}\text{Cov}[r_{n,t}(u),r_{n,t}(v)|\mathcal{F}_n]]+\text{Cov}[m_{n,t}(u),m_{n,t}(v)]
\end{align}
Note that $0\leq r_{n,t}(u)\leq D_u^*$ and $0\leq r_{n,t}(u)\leq D_v^*$, where $D_u^*$ (resp., $D_v^*$) represents the planted degree of $u$ (resp., $v$). Then the first term can be bounded using Cauchy-Schwarz inequality as follows:
\begin{align*}
    \E[|\mathds{1}_{E_{n,t}^c}\text{Cov}[r_{n,t}(u),r_{n,t}(v)|\mathcal{F}_n]|]&\leq (\E[(D_u^*)^2(D_v^*)^2])^{1/2}\cdot \p[E_{n,t}^c]^{1/2}\\
     &\leq (\E[(D_u^*)^4]\cdot \E[(D_v^*)^4])^{1/4} \cdot \p[E_{n,t}^c]^{1/2}\\
     &\leq C^*\cdot \p[E_{n,t}^c]^{1/2}
\end{align*}
where we use the fact that $D_u^*$ has a bounded fourth moment since it is distributed according to $1+\text{Bin}(n-2,1/n)$. Now, since $\p[E_{n,t}^c]\rightarrow 0$ as $n\rightarrow \infty$, the above term can be bounded. For the second term denoted by $\text{Cov}[m_{n,t}(u),m_{n,t}(v)]$, we have the following local weak convergence claim whose proof essentially follows similarly as \cref{appendix_lem:STLWC}:
\begin{align}
    (m_{n,t}(u),m_{n,t}(v))\overset{\text{loc}}{\rightarrow } (m_t^{(1)},m_t^{(2)})
\end{align}
where $m_t^{(1)},m_t^{(2)}$ are independent. Since $0\leq m_{n,t}(u)\leq D_u^*$ and similarly,  $0\leq m_{n,t}(v)\leq D_v^*$, we get that 
\begin{align}
    \text{Cov}[m_{n,t}(u),m_{n,t}(v)]\rightarrow 0
\end{align}
Hence, combining all of the above, we get that we can choose $n$ and $t$ large enough so that 
\begin{align*}
   \text{Cov}[r_{n,t}(u),r_{n,t}(v)]\leq \varepsilon  
\end{align*}
which finishes the proof since $\varepsilon$ was arbitrary. 
\end{proof}

\begin{claim}
\label{appendix_claim:NMLESTagnostic}
The expected asymptotic fractional recovery of our estimator is independent of the continuous distribution $\eta$ for finite $n$ as well as on $T_{\infty}^{ST}$.
\end{claim}
\begin{proof}
For the case of finite $n$, we make the following observation. Consider a realization of the graph $G_n$ where there is a planted spanning tree. Consider the distribution $\eta_1$ on permutations of the edges obtained by independently sampling a weight $w(e)\sim \eta$ for each edge $e\in E(G_n)$ and arranging the edges in non-decreasing order of their weights. We claim that this distribution $\eta_1$ is independent of the chosen distribution $\eta$ (since all the weights of the edges are dissimilar with probability $1$ for a continuous distribution $\eta$). 

Hence, we have that $\eta_1$ is just uniform over all the permutations $\tau_n$ of the indexed edges in the graph $G_n$. Kruskal's algorithm finds the minimum weight spanning tree by greedily picking edges in this ordering $\tau_n$ as long as they do not form cycles. The lemma follows.  

For the case of $T_{\infty}^{ST}$, we use the characterization in~\cite{steele2002minimal, MoharramiMooreXu2025}. Thus, we have the following lemma:

The expected asymptotic fractional overlap ($\frac{1}{2}\E[ r(H_\infty^{ST}(T_\infty^{ST}),H_\infty^\star, \phi)]$) is in fact independent of $F(.)$ as long as $F(.)$ is non-atomic.
We prove this by a change of variable in the expression for $r_{\text{NMLE}}$ with the noise distribution having a CDF having an arbitrary CDF $F(.)$. Hence, for any weight $w$, define $x(w)$ by $x=F(w)$, which lets us define the function $w(x)=\hat{F}^{-1}(x)$. But also observe that $p_U(w)$ is a quantity which depends solely on $F(w)$ and $c$ and hence, for fixed $c$, can be written as $p_U'(x)$ where $x=F(w)$ according to \Cref{lem:extinction_eqn}. Similarly, we have $p_B(w)=p_B'(x)$ for $x=F(w)$. Now, we write the expression for $r_{\text{NMLE}}$ in terms of $F(w)=x$ to get 
\begin{align*}
\left(\int_{0}^{1} [1-(1-p_B'(x))(1-p_U'(x))]dx\right)\end{align*}
The expression above is independent of $F(.)$, and hence we are done.
\end{proof}

\subsection{Minimum-Weight Spanning Forest and Joint Local Weak Convergence}
\label{appendix:subsec_planted_sp_tree}
In this section, we recall the proof of the joint convergence of the finite network and the minimum weight spanning tree to the Poisson weighted infinite tree and the minimum weight spanning forest, respectively.

For an infinite weighted graph $(G_{\infty},w_{\infty})$ with distinct edge weights, a minimum spanning forest on the same vertex set is a subgraph $H_{\infty,\opt}^{ST}$ where an edge $e=\{u,v\}\in H_{\infty}$ if and only if

\begin{enumerate}
    \item $C(u;\infty,e)$ and $C(v;\infty, e)$ are disjoint;
    \item At least one of $C(u;\infty,e)$ and $C(v;\infty, e)$ is finite.
\end{enumerate}
Here $C(u;\infty,e)$ denotes the subgraph of $G_{\infty}$ containing $u$ after edges with weight at least $w_{\infty}(e)$ are deleted. 

We have from the definition that the component containing $u$ in $G_{\infty}$ is a tree with infinitely many vertices. Intuitively, all the vertices in $G_{\infty}$ are connected through the virtual vertex at infinity. This can be established more formally. Since we have that all the edges have distinct weights almost surely, it is implied that the minimum spanning forest $H_{\infty,\opt}^{ST}$ is unique. 

Suppose that a sequence of random finite weighted graphs $(G_n,w_n)$ converges in a local weak sense to a random rooted weighted graph $(G_{\infty},w_{\infty},\phi)$. Then Aldous~\cite{aldous1991asymptotic} showed that the unique minimum weight spanning trees $H_{n,\opt}^{ST}$ converge locally weakly to the minimum weight spanning forest $H_{\infty,\opt}^{ST}$ of $(G_{\infty},w_{\infty},\phi)$ as long as all the edges in the infinite graph have distinct weights with probability $1$, as formalized in the theorem below. 
\begin{theorem}[MST convergence theorem~\cite{aldous2004objective}]
Let $(G_{\infty},w_{\infty},\phi)$ be a $\mathcal{G}_*$-valued random variable (where $\mathcal{G}_*$ is the space of locally finite rooted graphs) such that $G_{\infty}$ has distinct edge weights and is infinite with probability $1$. Suppose that a sequence of random weighted graphs $\{(w_n,G_n,\phi)\}_n$ converges locally weakly to $\{(w_{\infty},G_{\infty},\phi)\}$. Denote by $H_{n,\opt}^{ST}$ the almost surely unique minimum weight spanning tree of $G_n$ and let $H_{\infty,\opt}^{ST}$ denote the almost surely unique minimum spanning forest of $G_{\infty}$. Then the sequence $\{(G_{n},w_n,\phi,H_{n,\opt}^{ST})\}$ converges jointly weakly on $\mathcal{G}_*\times \mathcal{G}_*$ to $\{(G_{\infty},w_\infty,\phi,H_{\infty,\opt}^{ST})\}$.\end{theorem}
\label{appendix_thm:MSTconvergence}
\begin{proof}
  We detail the proof here for the convenience of the reader, but we simply follow the steps as given in \cite{aldous2004objective}. First, observe that the fact that $(G_n,w_n,\phi)\rightarrow (G_{\infty},w_{\infty},\phi)$ locally weakly tells us that the sequence of random variables in $\mathcal{G}_*$ is tight. This implies that on the space $\mathcal{G}_*\times \mathcal{G}_*$, the sequence   $(G_n,w_n,\phi,H_{n,\opt}^{ST})$ is also tight as $H_{n,\opt}^{ST}\subseteq E(G_n)$. Then, by Prokhorov's theorem, we can let $\mu $ denote a measure on $\mathcal{G}_*\times \mathcal{G}_*$ that is the weak limit of some subsequence $\mu_{n_j}:=(G_{n_j},w_{n_j},\phi,H_{n_j,\opt}^{ST})$. 

By the Skorokhod embedding theorem, we can assume that the $\mathcal{G}_{*}\times \mathcal{G}_{*}$-valued random variables $(G_{n_j},MST(G_{n_j}))$ are all defined on a common probability space and that there is a $\mathcal{G}_*$-valued random variable $S$ such that
  \begin{align}
      (G_{n_j},MST(G_{n_j}))\rightarrow (G_{\infty},S) \;\; \text{with probability $1$}
  \end{align}

From the definition of $\mu$ as the weak limit of the sequence $\{\mu_{n_j}\}$, we see that the proof boils down to showing
\begin{align}
    S(\omega) =H_{\infty,\opt}^{ST}(G_{\infty}(\omega))
\end{align}
We will prove this in two steps, one for each direction of set inclusion. 

We first establish that $H_{\infty,\opt}^{ST}(G_{\infty}(\omega))\subset S(\omega)$ for almost all $\omega$. We begin by considering an edge $e=\{u,v\}\in H_{\infty,\opt}^{ST}(G_{\infty}(\omega))$ that has length $s$. By the definition of a minimum weight spanning forest, we may assume without loss of generality that the component $C(G_{\infty},u;s)$ is finite, which refers to the component of $G_{\infty}$ with edges with weight at least $s$ deleted and conditioned on the edge $\{u,v\}$ having weight $s$. For convenience, we assume that $n_j$ is the full sequence. In the end, it will become clear that no generality was lost in the process. 

Now take a neighborhood $H$ of $u$ that is large enough to contain $C(G_{\infty}, u;s)$ and note that by the almost sure convergence of $G_n$ to $T$, there is a finite $N(\omega)$ such that for all $n\geq N(\omega)$ there is an isomorphism between $H$ and a neighborhood of the root of $G_n$. Also, since $C(G_{\infty},u;s)$ is finite, there is an $\varepsilon>0$ such that each edge of $C(G_{\infty},u; s)$ has length less than $s-\varepsilon$.

If $e^n=\{u^n,v^n\}$ denotes the edge associated with $e$ by the neighborhood isomorphism, then for large $n$ the length of $e^n$ is at least $s-\varepsilon/2$. Therefore, there can be no path in $G_n$ from $u^n$ to $v^n$ that has all its edges shorter than the length of $e^n$. Thus, we have that there exists a finite $N'(\omega)$ such that $e^n$ is in $MST(G_n)$ for all $n\geq N'(\omega)$. Since $MST(G_n)$ converges to $S$ in $\mathcal{G}_*$, we get that 
\begin{align}
    H_{\infty,\opt}^{ST}(G_{\infty}(\omega))\subset S(\omega) 
\end{align}
For the other direction, we just sketch the steps here. The idea is to show that the set difference 
\begin{align}
    D(\omega)=S(\omega)\setminus H_{\infty,\opt}^{ST}(G_{\infty}(\omega)) \label{eqn:MSTconvergence_D}
\end{align}
is empty with probability one. By a lemma of Aldous and Steele~\cite{aldous2004objective}, it is sufficient to show that the expected number of edges in $D$ adjacent to the root is $0$. They have the following lemma:
\begin{lemma}
Let $G$ be an involution invariant element of $\mathcal{G}_*$ with root $r$ and let $W$ be an involution invariant subset of the edges of $G$. If
\begin{align*}
    \E[\sum_{e:r\in e}\mathds{1}(e\in W)]=0
\end{align*}
then $W$ is empty with probability $1$.
\end{lemma}
Hence, we want to apply the above lemma with $W$ taken to be the difference set $D$ defined by \eqref{eqn:MSTconvergence_D}. Now, let $N_n$ denote the degree of the root of $G_n$ in $MST(G_n)$ and let $N$ denote the degree of the root in $H_{\infty,\opt}^{ST}(G_{\infty})$. Then the Skorokhod embedding and the inclusion relation \eqref{eqn:MSTconvergence_D} give us
\begin{align}
    N\leq \liminf_{n\rightarrow \infty}N_n
\end{align}
and the definitions of $D,N_n$ and $N$ also give us 
\begin{align}
    \sum_{e:r\in e}\mathds{1}(e\in D)\leq (\liminf_{n\rightarrow \infty} N_n)-N
\end{align}
Since an $n$-vertex tree has exactly $n-1$ edges, we always have that 
\begin{align}
    \E[N_n] =\frac{2(n-1)}{n}\nearrow 2
\end{align}
So by Fatou's lemma, we have that 
\begin{align}
    \E[N]\leq \E[\liminf_{n\rightarrow \infty} N_n]\leq \liminf_{n\rightarrow \infty} E[N_n]=2
\end{align}
For the final piece, the objective is to prove that $\E[N]\geq 2$, which follows from the involution invariance of $H_{\infty,\opt}^{ST}$. The idea is to establish that any connected component of $H_{\infty,\opt}^{ST}(T_{\infty}^{ST})$ is an infinite tree almost surely (see \cite{aldous2004objective} for more details).  
\end{proof}

\section{Existence and Uniqueness of a Solution to the RDE}
\label{appendix_RDEPMexistence}
Fix $c>1$. In this section, we finish all the remaining proofs from \cref{sec:planted_PM_Bern_0thlocal}.

\subsection{Splitting the RDE into Its Finite and Infinite Parts}

If we have $(X^*,Y^*)$ as a solution to the RDE, we establish the respective probabilities that $X^*$ and $Y^*$ belong to the set $\{-\infty,\infty\}$. To identify the unique solution for which the messages $({X}^*,{Y}^*)$ are obtained as a limit of $H_{n,\opt}^{PM}$ on the rooted graph $(G_n,v)$, we choose the solution that minimizes the expected weight of the limiting estimator $H_{\infty,\opt}^{PM}$ at the root  $\phi$ in $(T_{\infty}^{PM},\phi)$ given by $\E[w_{\infty}(\phi,H_{\infty,\opt}^{PM}(\phi))]$. Hence, we restrict $({X}^*,{Y}^*)$ to be the random variables (messages) used in defining $H_{\infty,\opt}^{PM}$ on $T_{\infty}^{PM}$ as in \cref{appendix:optimal_invo_invar_matching}. We now finish the proof of the choice of $\p[X^*\in\{-\infty,\infty\}]$ and $\p[Y^*\in\{-\infty,\infty\}]$.

\begin{lemma}
\label{appendix_lemma:splitRDEinf}
For a solution $(X^*,Y^*)$ to \eqref{eqn_fp1} and \eqref{eqn_fp2} that minimizes the expected cost of $H_{\infty,\opt}^{PM}$ at the root in $T_{\infty}^{PM}$ (given by $\E[w_{\infty}(\phi,H_{\infty,\opt}^{PM}(\phi))]$), define $\p[Y=\infty]=\rho$. Then, $\rho$ is the smallest solution to the equation given by 
\begin{align*}
\rho=e^{-c(1-\rho)}
\end{align*}
and $\rho\in(0,1)$. Further,
\begin{enumerate}
    \item $\p[X^*=-\infty]=\p[Y^*=+\infty]=\rho$;
    \item $\p[X^*=\infty]=0$;
    \item $\p[Y^*=-\infty]=0.$
\end{enumerate}
In other words, $(X^*,Y^*)$ is characterized as a non-trivial solution to \eqref{eqn_fp1} and \eqref{eqn_fp2}.
\end{lemma}
\begin{proof}
Firstly, by the fact that the function $e^{-c(1-\rho)}$ is an increasing convex function with slope $c$ at $1$, there is a  solution to the equation $\rho=e^{-c(1-\rho)}$ in $(0,1)$. 
Assume that in some solution $(X^*,Y^*)$ to our system of distributional equations, $\p[Y^*=\infty]=\rho_1$, $\p[Y^*=-\infty]=\rho_2$, $\p[X^*=\infty]=\rho_3$, $\p[X^*=-\infty]=\rho_4$. In that case we consider \eqref{eqn_fp1} first. Observe that since $\p[\eta\in \{-\infty,\infty\}]=0$, we get that 
\begin{align}
    \rho_3&= \rho_2\rho_1  
\end{align}
Also, 
\begin{align}
    \rho_4&= \rho_1+\rho_2-\rho_1\rho_2\\
    \iff 1-\rho_4&=(1-\rho_1)\cdot (1-\rho_2)
\end{align}

Further, consider \eqref{eqn_fp2} now. Then, we have that
\begin{align}
\rho_1&=\sum_{i\geq 0}e^{-c}\frac{(c\rho_4)^i}{i!}=e^{-c(1-\rho_4)}
\end{align}
Also,
\begin{align}
    \rho_2&=\sum_{i\geq 0}\frac{e^{-c}c^i}{i!} (1-(1-\rho_3)^i)=1-e^{-c\rho_3}
\end{align}
Now, to analyze the possible solutions to this set of equations, define $\rho$ such that it is the smallest solution to 
\begin{align}
   \rho&=\sum_{i\geq 0}e^{-c}\frac{(c\rho)^i}{i!}=e^{-c(1-\rho)} 
\end{align}
From this, we conclude that the entire set of solutions can be given by rewriting the above set of equations equivalently in just $\rho_1$ and $1-\rho_2=\rho_2'$.
\begin{align}
  \rho_1&= e^{-c(1-\rho_1)\rho_2'} \\
  \rho_2'&=e^{-c(1-\rho_2')\rho_1}
\end{align}
Consider $t$ to be defined as the smallest solution to 
\begin{align}
   q& =e^{-cq(1-q)}
\end{align}
Now, either $(\rho_1,\rho_2')=(t,t)$ or $(\rho_1,\rho_2')=(1,\rho)$ or $(\rho_1,\rho_2')=(\rho,1)$ or $(\rho_1,\rho_2')=(1,1)$. Hence, the possible solutions for $(\rho_1,\rho_2,\rho_3,\rho_4)$ are given as follows:
\begin{enumerate}
    \item $\p[Y^*=\infty]=1$, $\p[Y^*=-\infty]=0$, $\p[X^*=\infty]=0$, and $\p[X^*=-\infty]=1$;
    \item $\p[Y^*=\infty]=\rho$, $\p[Y^*=-\infty]=0$, $\p[X^*=\infty]=0$, and $\p[X^*=-\infty]=\rho$;
    \item $\p[Y^*=\infty]=t$, $\p[Y^*=-\infty]=1-t$, $\p[X^*=\infty]=t(1-t)$, and $\p[X^*=-\infty]=1-t+t^2$;
\end{enumerate}
There's another solution given by $\p[Y^*=\infty]=1$, $\p[Y^*=-\infty]=1-\rho$ and $\p[X^*=\infty]=1-\rho$, and $\p[X^*=-\infty]=1$, which gets ruled out because $\p[X^*\in\{-\infty,\infty\}]>1$. 

We choose the solution above that minimizes the expected weight at the root of the matching edge in $H_{\infty,\opt}^{PM}$ using the fact that it is the minimum weight involution invariant matching on $T_{\infty}^{PM}$ (refer to \cref{appendix:optimal_invo_invar_matching}). Note that the conditional random variables $(X^*|X^*\notin \{-\infty,\infty\})$ and $(Y^*|Y^*\notin \{-\infty,\infty\})$ are independent of the choice of $\rho_1,\rho_2,\rho_3,\rho_4$. Hence, to compare the above solutions for $\rho_1,\rho_2,\rho_3,\rho_4$, we can assume that we have a fixed solution for $(X^*|X^*\notin \{-\infty,\infty\})$ and $(Y^*|Y^*\notin \{-\infty,\infty\})$.

Now, the expected weight at the root for $H_{\infty,\opt}^{PM}$ on $T_{\infty}^{PM}$ is given as follows for $N_1\sim \poi(c)$ (for the proof, refer to \cref{appendix_claim_conditionalRDE}):
\begin{equation}
\label{appendix:eqn_min_involution_infty}
  \begin{aligned}
I=\argmin_{0\leq j\leq N_1} \{\eta_j-A_j^*\}    
\end{aligned}  
\end{equation}
where the $\eta$ variables are i.i.d.\ $\Exp(1)$, and the variables $A_j^* \overset{d}{=}Y^*$ for $j=0$ and $A_j^*\overset{d}{=}X^*$ for $j\geq 1$ are all independent. We now consider $W:=\E[\eta_I]$. We want to choose $\rho_1,\rho_2,\rho_3,\rho_4$ so that $W$ is minimized. Define $W_1,W_2,W_3$ depending on the three solutions we have as shown above. We will show that $W_2<W_3,W_1$. The reason is simply that for each of the first and third solutions, $Y^*\in\{-\infty,\infty\}$ and $X^*\in\{-\infty,\infty\}$ with probability $1$ and hence, $W_1=W_3=\E[\eta]=1$. However, since $\rho<1$ for the second solution, $X^*$ and $Y^*$ take finite values with positive probability and, since the $\eta_j$ are independent, this gives us that $W_2<1$, and hence the lemma follows.  
\end{proof}

Now that we have found the probabilities of $X^*\in\{-\infty,\infty\}$ and $Y^*\in\{-\infty,\infty\}$, we characterize the behavior of the conditional random variables given by 
$\hat{X}=(X^*|X^*\in(-\infty,\infty))$ and $\hat{Y}=(Y^*|Y^*\in(-\infty,\infty))$. Then, we have the following claim: 

\begin{claim}
\label{appendix_claim_conditionalRDE}
Consider the following system of equations for the random variables $(X,Y)$:
\begin{align}
    X&\overset{d}{=}\min\{\eta_{1,1}-Y_{1,1},\min_{j\leq N_1}\{\eta_{1,j+1}-X_{1,j}\}\}\overset{d}{=}\begin{aligned}
        \begin{cases}
        \eta_{1,1}-Y_{1,1} \;&\text{with probability $\rho$}\\
       \min\{\eta_{1,1}-Y_{1,1}, Y_{1,2}\}  \; &\text{with probability $1-\rho$}
    \end{cases} 
    \end{aligned}\label{eqn_appendix_fp3}\\
Y&\overset{d}{=}\min_{j\leq N_2}\{\eta_{2,j}-X_{2,j}\}, \label{eqn_appendix_fp4}
\end{align}
where $
\rho$ is defined as in \cref{lemma:splitRDEinf}, $N\sim \poi(c(1-\rho))$, $N_2\sim (N|N\geq 1)$ and $N_1$ is an independent copy of $N$.
As before, the variables $\eta_{a,b}$ are all independent copies of $\eta$ (and likewise for $X$ and $Y$). Then there is a unique   solution $(X^*,Y^*)$  to \eqref{eqn_fp1} and \eqref{eqn_fp2} if and only if there is a unique solution $(\hat{X},\hat{Y})$ to the above system of equations.
\end{claim}
\begin{proof}
The proof follows by writing an RDE for $(\hat{X},\hat{Y})$ based on \eqref{eqn_fp1} and \eqref{eqn_fp2} and showing that $(\hat{X},\hat{Y})$ satisfies \eqref{eqn_fp3_early} and \eqref{eqn_fp4_early}. Hence, we can rewrite $X^*$ and $Y^*$ as follows using \cref{lemma:splitRDEinf}: 
\begin{align}
    X^*&\overset{d}{=}\rho \delta_{-\infty}+\hat{X}(1-\rho)\\
    Y^*&\overset{d}=\rho\delta_{+\infty}+\hat{Y}(1-\rho)
\end{align}
Now using the fact that $(X^*,Y^*)$ satisfies \eqref{eqn_fp1} and \eqref{eqn_fp2}, we consider the events  $Y^*\neq -\infty$ and $X^*\neq +\infty$ separately. For the first event, consider the RHS of \eqref{eqn_fp2} and observe that 
   $ Y^*=+\infty$ if and only if all the draws $X_{2,j}^*$ are $-\infty$. Note that each drawn $X_{2,j}^*$ is $-\infty$ with probability $\rho$ and finite with probability $1-\rho$. This can be reformulated as $\poi(c(1-\rho))$ draws from the law of $X^*$ conditioned on being finite, which is the law of $\hat{X}$.  Hence, $Y^*\neq +\infty$ if and only if at least one of the children drawn as such is finite. Conditioning on this event yields \eqref{eqn_fp4_early}. To see why \eqref{eqn_fp3_early} follows, on the event that $Y_{1,2}^*=\infty$, which happens with probability $\rho$, $X^*=\eta-Y_{1,1}$. Conditioning on both $X^*$ and $Y^*_{1,1}$ being finite gives the first part of the equation, i.e., $\hat{X}$ with probability $\rho$ follows the law of $\eta-\hat{Y}$. For the other case, with probability $1-\rho$, conditioning on $X^*$ and $Y^*_{1,1}$ yields the equality since under this event $Y_{1,2}$ is conditioned to be finite and hence has the law of $\hat{Y}$. 
\end{proof}

\subsection{The Random Variable Map and Its Properties}

Recall the definition of $S_1:\mathcal{P}(\mathbb{\R})\times \mathcal{P}(\R)\rightarrow \mathcal{P}(\mathbb{\R})\times \mathcal{P}(\R)$ where for any pair $(X,Y)\in \mathcal{P}(\mathbb{\R})\times \mathcal{P}(\R)$  
\begin{align}
    S_1(X,Y)&=(\min\{\eta-Y, T_2(X)\},T_1(\bar{X})),  
\end{align}
where $\bar{X}$ is an independent copy of $X$. 
Define $S_2:\mathcal{P}(\mathbb{\R})\times \mathcal{P}(\R)\rightarrow \mathcal{P}(\mathbb{\R})\times \mathcal{P}(\R)$ such that $S_2(\cdot,\cdot)=S_1\circ S_1(\cdot,\cdot)$.
First, we show that it is sufficient to establish that $S_1(\cdot,\cdot)$ has a unique fixed point. 

\begin{claim}
\label{claim:randomvariterate_sufficiency}
$S_1(\hat{X},\hat{Y})=(\hat{X},\hat{Y})$ iff $(X=\hat{X},Y=\hat{Y})$ satisfies the RDE in \eqref{eqn_fp3_early} and \eqref{eqn_fp4_early}.
\end{claim}
\begin{proof}
    The proof follows from the definition of the RDE in \eqref{eqn_fp3_early} and \eqref{eqn_fp4_early} and the definition of $S_1(\cdot,\cdot)$.
\end{proof}
We now state the monotonicity claim.
\begin{claim}
\label{appendix_claim:monotonicity_1}
If $(X,Y)\le_{\text{st}} (X',Y')$, then 
\begin{align}
 S_1(X,Y) &\ge_{\text{st}} S_1(X',Y')\\
    S_2(X,Y) &\le_{\text{st}} S_2(X',Y'),
\end{align}
where $\le_{\text{st}}$ represents the usual stochastic order on both coordinates, i.e., 
\begin{align}
 (X,Y)   &\ge_{\text{st}} (X',Y') \iff X   \ge_{\text{st}} X', Y   \ge_{\text{st}} Y'.
\end{align}
\end{claim}
\begin{proof}
We define a coupling between the random variables and couple the randomness in the map $S_1(\cdot,\cdot)$ as follows. Define a joint probability space $\Omega_1\times \Omega_2\times \Omega_3$, where $\Omega_1=U_{1,0}\times U_{1,1}\times U_{1,2}\times \dots$ is an infinite sequence of i.i.d.\ uniform random variables. Similarly, $\Omega_2=U_{2,1}\times U_{2,2}\times \dots$ is an infinite sequence of i.i.d.\ uniform random variables. We use these sequences for the quantile coupling of $(X_i,Y_i)$ with $(X'_i,Y'_i)$ such that for $\omega\in \Omega_1\times \Omega_2\times \Omega_3$, $X_i(\omega)\leq X'_i(\omega)$ and $Y_i(\omega)\leq Y'_i(\omega)$. To complete the definition, we want to define the coupling for the randomness in $\Omega$. To that end, define two infinite sequences of i.i.d. Exp(1) random variables given as $(\eta_{i,j})$ for $i\in[2]$ and $j\in\N$. Further, define another independent exponential random variable $\eta_0$. Further, consider the random variable $z_1\sim (\text{Poi}(c(1-\rho))|\geq 1)$ and another random variable $z_2\sim \text{Poi}(c(1-\rho))$. Define $z_1,z_2$ to be independent of all the other $\eta$s in $\Omega_3$ and each other. Hence, an element $\omega_1\in \Omega_3$ is defined as $(z_1,z_2,\eta_0,(\eta_{i,j})_{i\in\N,j\in \N})$. Now, we are ready to define our coupling on the joint probability space for $(X,Y)$ and $(X',Y')$. Hence,
\begin{align}
    S_1(X,Y)(\omega)&:= (\min\{\eta_0-Y(\omega), T_2(X)(\omega)\},T_1(\bar{X})(\omega))
\end{align}
where $T_{2}(X)(\omega)=\min_{j\leq z_1}\{\{\eta_{2,j}-X_{1,j}(\omega)\} , \infty\}$ and $\bar{X}$ is an independent copy of $X$.

%Here,  $T_2(X)(\omega)=\min_{j\leq z_2}\{\{\eta_{2,j}-X_{2,j}(\omega)\} , \infty\}$. 
 Now, we define $Y(\omega)$ and $X_{i,j}(\omega)$ for $i\in[2], j\in\N$. Hence, 
\begin{align}
    Y(\omega)&:= \hat{F}_{Y}^{-1}(U_{1,0})\\
    X_{i,j}(\omega)&= \hat{F}_{X}^{-1}(U_{i,j})
\end{align}
where $\hat{F}_{Y}^{-1}$ is the generalized CDF inverse of $Y$ (similarly defined for $X$). 
\end{proof}

Now, we claim $S_1(X,Y)(\omega)\geq S_1(X',Y')(\omega)$ for almost all $\omega$. This follows since $X_{i,j}(\omega)\leq X'_{i,j}(\omega)$ for any $i,j$ and $Y(\omega)\leq Y'(\omega)$ and since the minimum operation preserves monotonicity (under pointwise monotonicity). Since under a common coupling $S_1(X,Y)\geq S_1(X',Y')$ with probability $1$, $S_1(X,Y)\ge_{\text{st}} S_1(X',Y')$. Since $S_2=S_1\circ S_1(\cdot,\cdot)$, the other claim follows by another application of $S_1(\cdot,\cdot)$. 

\subsection{Truncated Random Variable Map and Existence of a Solution}
%Now, we define our random variables in the truncated region $[-L,L]$ for any $L>0$ and consider the corresponding truncated map. Hence, define the following for $(X,Y)\in \mathcal{P}([-L,L])\times \mathcal{P}([-L,L])$: 

%First, 
%\begin{align}
 %  T_{2,L}(X)(\omega) &\overset{d}{=}\begin{cases}
 %       T_1(X)(\omega) \;&\text{if $T_1(X)(\omega)\in[-L,L]$}\\
 %      -L\;&\text{if $T_1(X)(\omega)<-L$}\\
 %      L\;&\text{if $T_1(X)(\omega)>L$}
 %   \end{cases} \label{eqn_fp8},
%\end{align}
%Similarly, $T_{2,u,L}(X)$ is defined. 
%Now, we define $S_{1,L}(\cdot,\cdot)$ such that
%\begin{align}
%    S_{1,L}(X,Y)&\overset{d}{=}(\min\{\eta-Y, T_{2,u,L}(X)\},T_{2,L}(\bar{X})), 
%\end{align}
%where $\bar{X}$ is an independent copy of $X$. We define $S_{2,L}$ similarly. 

\begin{lemma}
\label{appendix_lem:schauder_fp_1}
For each $L>0$, there exists a fixed point $(\hat{X}_L,\hat{Y}_L)$ for the map $S_{1,L}(\cdot,\cdot)$.
\end{lemma}
\begin{proof}
 We verify the conditions of the Schauder-Tychonoff fixed point theorem with the ambient space being $\mathcal{M}([-L,L])\times \mathcal{M}([-L,L])$. We choose the compact set $K_L=\mathcal{P}[-L,L]\times\mathcal{P}[-L,L] $ for any finite $L>0$. The theorem states the following: If $K_L$ is a nonempty compact convex subset of a locally convex topological vector space and $S_{1,L}$ is continuous, then $S_{1,L}$ has a fixed point. Hence,
 \begin{enumerate}
     \item Nonempty: The set is nonempty: take $\delta_{-L}\times \delta_{-L}$;
     \item Convexity: The set is convex since if $\mu,\nu\in \mathcal{P}[-L,L]\times\mathcal{P}[-L,L] $ then any convex combination of $\mu$ and $\nu$ lies in $\mathcal{P}[-L,L]\times\mathcal{P}[-L,L]$;
     \item Compactness: Since $[-L,L]$ is compact, the set $K_L$ is compact under weak convergence of probability measures by Prokhorov's theorem. 
     \item The locally convex vector space is given by $\sigma(\mathcal{M}([-L,L]), C([-L,L]))$ where $\mathcal{M}([-L,L])$ refers to the vector space of finite signed Borel measures on $[-L,L]$, $C([-L,L])$ is the set of finite continuous functions on $[-L,L]$ and the $\sigma(\cdot,\cdot)$ notation refers to the weak topology under our pairing. 
     \item Self-map: We have by the definition of the truncated map $S_{1,L}$ that for any $\mu\in K_L$, $S_{1,L}(\mu)\in K_L$. 
     \item Continuity: This is slightly more involved but follows from the fact that the number of draws of the random variable $X$ in $T_{1}(X)$ or $T_2(X)$ is almost surely finite. Further, $\eta$ is almost surely finite and independent of any draw of $X$ and the minimum operation is globally continuous almost surely. In other words, we can couple the draws of the Poisson random variable in the definition of $S_{1,L}(\cdot,\cdot)$ and all the almost surely finite $\eta$ random variables. Further, the minimum of coupled finite draws of $X$ along with $Y$ is continuous under weak convergence of the $X$ and $Y$ random variables.  
 \end{enumerate}\end{proof}
Now, we establish another proof of the existence of a solution for $S_{1,L}(\cdot,\cdot)$ using monotonicity properties. This also establishes uniqueness of the fixed point of the map $S_{1,L}(\cdot,\cdot)$. Hence, we have the following claim for $S_{2,L}$ as well. Its proof is essentially the same as that of \cref{claim:monotonicity_1}, so we omit it.
\begin{claim}
\label{claim:monotonicity_2}
If $(X,Y)\le_{\text{st}} (X',Y')$, then 
\begin{align*}
    S_{1,L}(X,Y) \ge_{\text{st}} S_{1,L}(X',Y')\\
    S_{2,L}(X,Y) \le_{\text{st}} S_{2,L}(X',Y'),
\end{align*}
\end{claim}

From the above claim, we claim the existence of a unique fixed point $(\hat{X}_L,\hat{Y}_L)$ for the above map $S_{2,L}$ using monotonicity. We will further infer that $S_{1,L}(\cdot,\cdot)$ has a unique fixed point.

\begin{lemma}
\label{lem:onestepifftwostep}
For any finite $L>0$, there exists a  fixed point $(\hat{X}_L,\hat{Y}_L)$ such that 
\begin{align}
    S_{2,L}(\hat{X}_L,\hat{Y}_L)=(\hat{X}_L,\hat{Y}_L)
\end{align}
and further, we also have that 
\begin{align}
    S_{1,L}(\hat{X}_L,\hat{Y}_L)=(\hat{X}_L,\hat{Y}_L)
\end{align}
and this fixed point for $S_{1,L}(\cdot,\cdot)$ is unique.
\end{lemma}
\begin{proof}
We invoke the monotonicity lemma from \cite{aldous2005survey} since our map $S_2(\cdot,\cdot)$ preserves stochastic ordering in both coordinates. Further, observe that since the space is bounded, it has a unique minimal element and a unique maximal element, given by $\delta_{-L}$ and $\delta_L$, respectively, which gives the existence of a fixed point $(\hat{X}_L,\hat{Y}_L)$ for $S_{2,L}$. The monotonicity lemma  gives us, for instance, that starting from $(\delta_{-L},\delta_{-L})$ we converge to the fixed point of $S_{2,L}$ after repeatedly applying it. That is, 
\begin{align}
    \lim_{n\rightarrow \infty}S_{2,L}^{n}(\delta_{-L},\delta_{-L})= (\hat{X}_{1,L},\hat{Y}_{1,L})
\end{align}
But to extend this argument to the $S_{1,L}$ map, we need to rule out two-cycles, i.e., two distinct pairs of laws $(\hat{X}_{1,L},\hat{Y}_{1,L})$ and $(\hat{X}_{2,L},\hat{Y}_{2,L})$ such that the following holds:
\begin{equation}
\label{appendix:eq_fp_truncated_1}
\begin{aligned}
    S_{1,L}(\hat{X}_{1,L},\hat{Y}_{1,L})&=(\hat{X}_{2,L},\hat{Y}_{2,L})\\
    S_{1,L}(\hat{X}_{2,L},\hat{Y}_{2,L})&=(\hat{X}_{1,L},\hat{Y}_{1,L})
\end{aligned}    
\end{equation}
and hence, both pairs $(\hat{X}_{1,L},\hat{Y}_{1,L})$ and $(\hat{X}_{2,L},\hat{Y}_{2,L})$ are fixed points of $S_{2,L}$ but not of $S_{1,L}$. Therefore, for the sake of contradiction, assume that such pairs as defined above exist and further, assume that $X_{1,L}\le_{\text{st}} X_{2,L}$ and similarly, $Y_{1,L}\le_{\text{st}} Y_{2,L}$. The usage of this assumption will become clear in a moment. Hence, for $x\in L$, define the following functions just as we do in \cref{lem:ODEdef_1} for $i\in[2]$:
\begin{align}
    a_{i,X}(x)&=\p[\eta-\hat{X}_{i,L}>x] \;\;\; \\
    b_{i,X}(x)&=\p[\eta-\hat{X}_{i,L}<-x]\\
    a_{i,Y}(x)&=\p[\eta-\hat{Y}_{i,L}>x] \;\;\;\\
    b_{i,Y}(x)&=\p[\eta-\hat{Y}_{i,L}<-x]
\end{align}
We have from our assumption about stochastic ordering that 
\begin{equation}
\label{appendix:eq_stochastic_ordering_1}
    \begin{aligned}
    a_{1,X}(x)\ge a_{2,X}(x) \;\;\; a_{1,Y}(x)\ge a_{2,Y}(x)\;\;\;b_{1,X}(x)\le b_{2,X}(x)\;\;\;b_{1,Y}(x)\le b_{2,Y}(x)
\end{aligned}
\end{equation}

Borrowing notation from \cref{appendix:subsubsection_tightness} and using the equations in \eqref{appendix:eq_fp_truncated_1}, we get the following:
\begin{equation}
\label{appendix:eq_fp_truncated_2}
\begin{aligned}
   \ell_{2,Y}(x) &=G_2(b_{1,X}(x))\\
   \ell_{2,X}(x) &=b_{1,Y}(x)+(1-\rho)G_2(b_{1,X}(x))(1-b_{1,Y}(x)) \\
    r_{1,Y}(x) &=G_1(a_{2,X}(x))\\
   r_{1,X}(x) &=a_{2,Y}(x)(\rho+(1-\rho)G_1(a_{2,X}))
\end{aligned}    
\end{equation}
where $\ell_{2,Y}=\p[\hat{Y}_{2,L}\leq -x]$, $\ell_{2,X}(x)=\p[\hat{X}_{2,L}\leq -x]$, $r_{1,Y}(x)=\p[\hat{Y}_{1,L}\geq x]$, $r_{1,X}(x)=\p[\hat{X}_{1,L}\geq x]$.
Rewriting the above (and omitting the input $x$ to each function) in terms of an ordinary differential equation, we get that 
\begin{equation}
   \begin{aligned}
    \label{appendix:eq_ODE_2cycle}
a_{2,X}'&=b_{1,Y}+ (1-\rho)G_2(b_{1,X})(1-b_{1,Y})-a_{2,X} \\
a_{2,Y}'&=G_2(b_{1,X})-a_{2,Y}\\
b_{1,X}'&=b_{1,X}-a_{2,Y}(\rho+(1-\rho)G_1(a_{2,X}))\\
b_{1,Y}'&=b_{1,Y}-G_1(a_{2,X})
\end{aligned} 
\end{equation}
But this is exactly the same $4$-dimensional ODE that can be written for the one-step map $S_{1,L}(\cdot,\cdot)$. Thus, we have that the tuple $W_1(x)=(a_{2,X}(x),a_{2,Y}(x),b_{1,X}(x),b_{1,Y}(x))$ satisfies the ODE given in \cref{appendix:subsubsection_tightness}. Similarly, the other tuple $W_2(x)=(a_{1,X}(x),a_{1,Y}(x),b_{2,X}(x),b_{2,Y}(x))$ can be shown to satisfy the same ODE. Recall the conserved quantity $\mathcal{E}(\cdot,\cdot,\cdot,\cdot)$ defined in \cref{appendix:claim_conservation_1}
\begin{align}
  \mathcal{E}(A,B,C,D)=AC+\frac{BD}{c}-\frac{DG_2(C)}{c}-(1-\rho)\int_{0}^{C}G_2(t)dt - \frac{BG_1(A)}{c}  
\end{align}
Define $\mathcal{E}(W_1(x))=\mathcal{E}_1(x)$ and  $\mathcal{E}(W_2(x))=\mathcal{E}_2(x)$. The key point that we prove now is that $\mathcal{E}_1(x)=\mathcal{E}_2(x)$ for $0\leq x\leq L$. Note that at $x=0$, we have that for $i\in[2]$, $b_{X,i}(0)=1-a_{i,X}(0)$ and $b_{i,Y}(0)=1-a_{Y,i}(0)$. Denote $a_{X,2}(0)=:a_2$ and $a_{X,1}(0)=:a_1$ for notational simplicity. Then, 
\begin{align}
    \mathcal{E}_1(0)-\mathcal{E}_2(0)&= (a_1-a_2)-\frac{G_1(a_1)-G_1(a_2)}{c}-(1-\rho)\int_{1-a_1}^{1-a_2}G_2(t)dt\\
    \implies \mathcal{E}_1(0)-\mathcal{E}_2(0)&= (a_1-a_2)-\frac{\int_{a_2}^{a_1} G_1'(s)ds}{c}+(1-\rho)\int_{a_2}^{a_1}1-G_1(t)dt\\
    \implies \mathcal{E}_1(0)-\mathcal{E}_2(0)&= (a_1-a_2)+\left({\int_{a_2}^{a_1} \rho+(1-\rho)G_1(s) ds}\right)-(1-\rho)\int_{a_2}^{a_1}1-G_1(t)dt\\
    \implies \mathcal{E}_1(0)-\mathcal{E}_2(0)&= (a_1-a_2)-(\rho+1-\rho)(a_1-a_2)\\
    \implies\mathcal{E}_1(0)-\mathcal{E}_2(0)&=0
\end{align}
The above follows by using the two equalities shown below:
\begin{equation}
    \begin{aligned}
        G_2(1-s)&=1-G_1(s)\\
        \frac{G_1'(s)}{c}&=\rho+(1-\rho)G_1(s)
    \end{aligned}
\end{equation}
Hence, we have that $\mathcal{E}_1(0)=\mathcal{E}_2(0)$. 
Since we have from \Cref{appendix:claim_conservation_1}  that $\mathcal{E}_1(x)$ and $\mathcal{E}_2(x)$ are conserved, we get that $\mathcal{E}_1(x)=\mathcal{E}_2(x)$ for $x\in[0,L]$. Now evaluating at $x=L$ and using the fact that $b_{i,X}(L)=b_{i,Y}(L)=0$ for $i\in[2]$, we get that
\begin{align}
    \mathcal{E}_1(L)&=-\frac{a_{2,Y}G_1(a_{2,X}(L))}{c}\\
    \mathcal{E}_2(L)&=-\frac{a_{1,Y}G_1(a_{1,X}(L))}{c}
\end{align}
These two quantities are equal because $\mathcal{E}_1=\mathcal{E}_2$, so we get 
\begin{align}
    \frac{a_{2,Y}(L)G_1(a_{2,X}(L))}{c}=\frac{a_{1,Y}(L)G_1(a_{1,X}(L))}{c}
\end{align}
From \eqref{appendix:eq_stochastic_ordering_1} and the fact that $G_1$ is strictly increasing, we get that $a_{2,Y}(L)=a_{1,Y}(L)$ and also $a_{2,X}(L)=a_{1,X}(L)$. Now, we have the following for $i\in[2]$:
\begin{align}
    a_{i,Y}(L)&=\p[\eta-\hat{Y}_{i}>L]=e^{-L}\E[e^{-\hat{Y}_{i}}]\\
    a_{i,X}(L)&=\p[\eta-\hat{X}_{i}>L]=e^{-L}\E[e^{-\hat{X}_{i}}]
\end{align}
This forces $e^{-\hat{X}_1}=e^{-\hat{X}_2}$ almost surely and also $e^{-\hat{Y}_1}=e^{-\hat{Y}_2}$ by stochastic ordering and the monotone coupling.  This part shows that $\hat{X}_1=\hat{X}_2$ and also $\hat{Y}_1=\hat{Y}_2$.

Now that we have ruled out two-cycles as defined before for the map $S_{1,L}(\cdot,\cdot)$, the monotonicity lemma implies that starting from the law $(\delta_{-L},\delta_{-L})$ we get a fixed point, say, $(\hat{X}_{1,L}, \hat{Y}_{1,L})$. In other words, 
\begin{align}
    \lim_{n\rightarrow \infty} S_{1,L}^n(\delta_{-L},\delta_{-L})=(\hat{X}_{1,L}, \hat{Y}_{1,L})
\end{align}
This follows because the argument above ruling out $2$-cycles gives
\begin{align}
    \lim_{n\rightarrow \infty} S_{1,L}^{2n}(\delta_{-L},\delta_{-L})=\lim_{n\rightarrow \infty} S_{1,L}^{2n+1}(\delta_{-L},\delta_{-L})
\end{align}
Similarly, starting from the law $(\delta_{L},\delta_{L})$, we get another fixed point as follows:
\begin{align}
    \lim_{n\rightarrow \infty} S_{1,L}^n(\delta_{L},\delta_{L})=(\hat{X}_{2,L}, \hat{Y}_{2,L})
\end{align}
But since odd and even iterations of $S_{1,L}(\cdot,\cdot)$ converge starting with both these pairs and since
\begin{align}
    (\delta_{L},\delta_{L})\ge_{\text{st}} (\delta_{-L},\delta_{-L})
\end{align}
we get from the order-reversing behavior of $S_{1,L}(\cdot,\cdot)$ that for any $n\in\mathbb{Z}_{\geq 0}$,
\begin{align}
    S_{1,L}^{2n+1}(\delta_{L},\delta_{L})\le_{\text{st}} S_{1,L}^{2n+1}(\delta_{-L},\delta_{-L})
\end{align}
and also we have that
\begin{align}
    S_{1,L}^{2n}(\delta_{L},\delta_{L})\ge_{\text{st}} S_{1,L}^{2n}(\delta_{-L},\delta_{-L})
\end{align}
Taking the limit as $n\rightarrow \infty$ in the above inequalities gives
\begin{align}
    (\hat{X}_{2,L}, \hat{Y}_{2,L})\ge_{\text{st}}(\hat{X}_{1,L}, \hat{Y}_{1,L})
\end{align}
and also 
\begin{align}
    (\hat{X}_{2,L}, \hat{Y}_{2,L})\le_{\text{st}}(\hat{X}_{1,L}, \hat{Y}_{1,L})
\end{align}
Thus, this implies that $ (\hat{X}_{2,L}, \hat{Y}_{2,L})=(\hat{X}_{1,L}, \hat{Y}_{1,L})$ in distribution. 
\end{proof}

Now, we want to claim the tightness of the fixed points $(\hat{X}_L,\hat{Y}_L)$ for which we establish an exponential tail invariant for both the left and the right tails for the two-step map $S_{2,L}(.)$. This establishes tightness of the fixed point for $S_{2,L}(.)$ and hence, correspondingly for $S_{1,L}(.)$ as a sequence in $L$ from \Cref{lem:onestepifftwostep}.

We will proceed (at a high level) as follows: First, we convert our fixed point equation into an ordinary differential equation (with boundary conditions that depend on $L$). Then, we characterize the equilibria for any ODE trajectory along with a conservation inequality based on our ODE functions. Finally, we show that the trajectory (of the complementary CDFs) can stay close to any equilibrium of the ODE only for a finite distance independent of $L$. Hence, we will first establish the ordinary differential equations in the following $4$ variables given by $a_X(x)=\p[\eta-X_L>x]$, $a_Y(x)=\p[\eta-Y_L>x]$, $b_X(x)=\p[\eta-X_L<-x]$, $b_Y(x)=\p[\eta-Y_L<-x]$.

\subsection{Tightness of the Sequence \texorpdfstring{$(\hat{X}_L,\hat{Y}_L)$}{(X̂\string_L, Ŷ\string_L)}}
\label{appendix:subsubsection_tightness}
Now, our goal is to show that the sequence $(\hat{X}_L,\hat{Y}_L)$ is tight. We prove this by converting the RDE \eqref{eqn_fp3_early}, \eqref{eqn_fp4_early} into an ODE in terms of the CDFs (and complements) of $\eta-\hat{X}_L$ and $\eta-\hat{Y}_L$. 

\begin{lemma}
\label{appendix_lem:tightness_trun_fp_1}
The sequence  $(\hat{X}_L,\hat{Y}_L)$  is tight in $L$. That is, given $\varepsilon>0$, there exists a sufficiently large $R:=R(c,\varepsilon )$ (independent of $L$) such that we have the following for all sufficiently large $L\geq L_0$:
\begin{align}
    \p[|\hat{X}_L|>R]+\p[ |\hat{Y}_L|>R]\leq \varepsilon.
\end{align}\end{lemma}

\subsubsection{ODE in the CDF Variables}
We will define some notation for expressing the ODE: 
\begin{align}
    G_1(s)&:=\frac{e^{c(1-\rho)s}-1}{e^{c(1-\rho)}-1}\\
    G_2(s)&:= 1-G_1(1-s)
\end{align}
 We have the following claims:
 \begin{claim}
 \label{claim:ODE_property_1}
   \begin{align}
    G_1'(s)&:=c(\rho+(1-\rho)G_1(s))\\
    G_2'(s)&:= c(1-(1-\rho)G_2(s))
\end{align}
 \end{claim}

Now, we write the ODE system in $a_X(x),b_X(x), a_Y(x),b_Y(x)$:
\begin{lemma}
\label{appendix_lem:ODEdef_1}
For $x\geq 0$, consider the following system of ODEs in  $a_X(x),b_X(x),a_Y(x),b_Y(x)$ (where we omit the input $x$ for notational simplicity):
\begin{equation}
   \begin{aligned}
    \label{eq:ODE_truncated_1}
a_X'&=b_Y+ (1-\rho)G_2(b_X)(1-b_Y)-a_X \\
a_Y'&=G_2(b_X)-a_Y\\
b_X'&=b_X-a_Y(\rho+(1-\rho)G_1(a_X))\\
b_Y'&=b_Y-G_1(a_X)
\end{aligned} 
\end{equation}
\begin{equation}
   \begin{aligned}
    \label{eq:ODE_truncated_2}
0&\leq a_X+b_X\leq 1\\
0&\leq a_Y+b_Y\leq 1
\end{aligned} 
\end{equation}
Then, $(a_{\hat{X}_L}(x),b_{\hat{X}_L}(x),a_{\hat{Y}_L}(x),b_{\hat{Y}_L}(x))$ satisfies the above ODE, where $(\hat{X}_L,\hat{Y}_L)$ was the unique fixed point of $S_{1,L}(\cdot,\cdot)$.
\end{lemma}
\begin{proof}
We distill the system of equations \eqref{eqn_fp3_early}, \eqref{eqn_fp4_early} into a system of ordinary differential equations. But first, recall the RDE:
\begin{align*}
    X&\overset{d}{=}\min \left\{\eta_{1,1}-Y_{1,1},\min_{N_1\sim (\text{Poi}(c(1-\rho))),j\leq N_1}\{\eta_{1,j+1}-X_{1,j}\} \right\}\\
    &\overset{d}{=}\begin{aligned}
        \begin{cases}
        \eta_{1,1}-Y_{1,1} \;&\text{with probability $\rho$}\\
       \min\{\eta_{1,1}-Y_{1,1}, Y_{1,2}\}  \; &\text{with probability $1-\rho$}\\
    \end{cases} 
    \end{aligned}\\
Y&\overset{d}{=}\min_{N_2\sim (\text{Poi}(c(1-\rho))|N_2\geq 1),j\leq N_2}\{\eta_{2,j}-X_{2,j}\}
\end{align*}
Define the following: $r_X(x)=\p[\hat{X}\geq x]$, $\ell_X(x)=\p[\hat{X}\leq -x]$, $r_Y(x)=\p[\hat{Y}\geq x]$, $\ell_Y(x)=\p[\hat{Y}\leq -x]$. We have the following equations just from the definitions above:
\begin{align*}
   a_X'(x)=\ell_X(x)-a_X(x) \\
   b_X'(x)=b_X(x)-r_X(x) \\
   a_X'(x)=\ell_Y(x)-a_Y(x) \\
   a_X'(x)=b_Y(x)-r_X(x) 
\end{align*}
We get from the RDE for $\hat{Y}$ by writing the CDF (and complementary CDF) that 
\begin{align*}
    \p[\hat{Y}\geq x|N_2=k]&=a_X(x)^k\\
    \implies \sum_{k\geq 1}\p[N_2=k]    \p[\hat{Y}\geq x|N_2=k]&=\frac{1}{1-\rho}\sum_{k\geq 1}e^{-c(1-\rho)}\frac{(c(1-\rho))^k}{k!}a_X(x)^k\\
    \implies r_Y(x)&=\frac{e^{c(1-\rho)a_X}-1}{e^{c(1-\rho)}-1}=G_1(a_X)
\end{align*}
For the RDE for $\hat{X}$, we get that 
\begin{align*}
    r_X(x)&=a_Y(x)\E[a_X(x)^{N_1}]=a_Y(x)e^{-c(1-\rho)(1-a_X)}
\end{align*}
Since $e^{-c(1-\rho)(1-a_X)}=\rho+(1-\rho)G_1(a_X)$, we get that 
\begin{align*}
    r_X(x)=a_Y(x)[\rho+(1-\rho)G_1(a_X)]
\end{align*}
For the left tails, we have $a_X(-x)=1-b_X(x)$. Then,
\begin{align*}
\p[\hat{Y}\geq -x]&=G_1(1-b_X(x))\\
\implies \ell_Y(x)&=G_2(b_X)
\end{align*}
Similarly, for the left tail of $\hat{X}$, we have
\begin{align*}
 \p[\hat{X}\geq -x]&=(1-b_Y(x))e^{-c(1-\rho)b_X}\\
 \implies \ell_X(x)&=1-(1-b_Y(x))e^{-c(1-\rho)b_X}
\end{align*}
Now, since $1-e^{-c(1-\rho)b_X(x)}=(1-\rho)G_2(b_X)$, we get that 
\begin{align*}
 \ell_X(x)=b_Y(x)+(1-\rho)G_2(b_X(x))(1-b_Y(x))   
\end{align*}
This finishes the proof. 
\end{proof}

\subsubsection{Characterization of the Equilibria for the ODE}
\label{subsubsection:characterizationofeqm}

We define an equilibrium of the ODE just by setting the derivatives of all the $4$ functions we have to be $0$ simultaneously, which would ensure that the ODE remains stationary there. Hence, define an equilibrium of the ODE to be a point $(a_X(x_0),a_Y(x_0),b_X(x_0),b_Y(x_0))$ for some $x_0\in\R$ so that $a_X'(x_0)=a_Y'(x_0)=b_X'(x_0)=b_Y'(x_0)=0$.
Hence, concretely we get that the R.H.S. of \eqref{eq:ODE_truncated_1} is set to $0$ to solve for $a_X(x_0),a_Y(x_0),b_X(x_0),b_Y(x_0)$. Based on that, we have the following claim:

\begin{claim}
\label{claim:ODE_characterization_eqm}
The equilibria of the ODE \eqref{eq:ODE_truncated_1}, \eqref{eq:ODE_truncated_2} are as follows (where the four coordinates represent $(a_X(x_0),a_Y(x_0),b_X(x_0),b_Y(x_0))$):
\begin{enumerate}
    \item $S_{ODE}=(0,0,0,0)$ - the stable equilibrium
    \item $U_{ODE}=(1,0,0,1)$ - one of the unreachable equilibria. 
    \item $I_{ODE}=\left(1-\frac{s_c(1-s_c)}{1-\rho}, \frac{1-s_c}{1-\rho}, \frac{s_c(1-s_c)}{1-\rho}, \frac{s_c-\rho}{1-\rho}\right)$, where $s_c$ is defined as the unique solution to
    \begin{align*}
        s_c=\rho^{\frac{s_c(1-s_c)}{1-\rho}}
    \end{align*}
\end{enumerate}
\end{claim}
\begin{proof}
 The equilibria are found by setting $a_X',b_X',a_Y',b_Y'=0$. Hence, define $h_1:=h_1(a_X)=\rho+(1-\rho)G_1(a_X)=e^{-c(1-\rho)(1-a_X)}$ and $h_2:=h_2(b_X)=1-(1-\rho)G_2(b_X)=e^{-c(1-\rho)b_X}$ from the equations above. Then, rewriting equalities based on the equilibrium conditions for the above ODE, we have that 
 \begin{equation}
\label{appendix_eqn:ODEeqm_1}
\begin{aligned}
a_Y=\frac{1-h_2}{1-\rho}, \;\; b_Y=\frac{h_1-\rho}{1-\rho}, \;\; b_X=\frac{h_1(1-h_2)}{1-\rho}, \;\; 1-a_X=\frac{h_2(1-h_1)}{1-\rho}
\end{aligned}
\end{equation}
From these equations and using the definition of $h_1,h_2$, we get that 
\begin{align}
    h_1=e^{-ch_2(1-h_1)}, \;\;\; h_2=e^{-ch_1(1-h_2)}
\end{align}
Now, there are two cases here: in the first case, $b_X=0$, in which case we get that $a_Y=G_2(0)=0$ and the equilibrium equations reduce to 
\begin{align}
    b_Y=G_1(a_X), \;\; a_X=b_Y
\end{align}
This means $a_X=G_1(a_X)$ and since $G_1$ is strictly convex with $G_1(0)=0, G_1(1)=1, G_1'(0)=c>1$, we get that either $a_X=1$ or $a_X=0$. Hence, we get the two equilibria $S_{ODE}=(0,0,0,0)$ and $U_{ODE}=(1,0,0,1)$. 

Now, if $b_X>0$, then $h_2<1$ and since $a_X\neq 1$, we have $h_1<1$ as well. For this case, we get the following equality in terms of $h_1,h_2$:
\begin{align}
    \frac{-h_1\log h_1}{1-h_1}=\frac{-h_2\log h_2}{1-h_2}
\end{align}
Since $\frac{-x\log x}{1-x} $ is an increasing function in $(0,1)$, we have that $h_1=h_2$. Hence, we get that 
\begin{align}
    -\frac{\log h_1}{1-h_1}=ch_1
\end{align}
The function on the left-hand side is strictly decreasing in $h_1$ on $(0,1)$ with value $+\infty$ at $0$ and $1$ at $1$. This is because the derivative of $-\frac{\log h_1}{1-h_1}$ is given by $\frac{-1+x-x\ln x}{x(1-x)^2}<0$ whereas the R.H.S. is strictly increasing and evaluates to $0$ at $0$ and $c>1$ at $1$. Hence, we have exactly one solution for the above equation in $(0,1)$. Substituting $h_1=h_2=s_c$ in \cref{appendix_eqn:ODEeqm_1} gives the third equilibrium $I_{ODE}$. 
\end{proof}

We will establish that the third equilibrium is irrelevant to our analysis of the trajectory of the ODE. 

Our objective is to ultimately analyze the trajectory of the ODE for the solution where $a_X(x)$ is given by $\p[\eta-\hat{X}_L>x]$ (and correspondingly $a_Y(x),b_X(x),b_Y(x)$). In that process, as the trajectory of the ODE evolves from, say, $x=0$, we need to analyze how close the trajectory gets to any of the other equilibria (apart from $S_{ODE}$, which corresponds to $x_0=+\infty$) and if it does get close, we want to show that it only covers a finite amount of distance (independent of $L$) before it escapes the other ``bad'' equilibria. Once this is established, our proof follows by defining a compact set for the functions $a_X,a_Y,b_X,b_Y$ where we show that their rate of approach toward the ``good equilibrium'' (defined as $S_{ODE}$) is always a constant bounded away from $0$ and independent of $L$ as long as this compact set is defined by bounds on those functions independent of $L$. For the compact set, we define it to have constraints such that any of the functions $a_X,a_Y,b_X,b_Y$ is $\varepsilon$ away from $0$ and from the other ``bad'' equilibria.

Before characterizing the equilibria, we define a quantity $\mathcal{E}$ as a function of $a_X,a_Y,b_X,b_Y$ which remains conserved throughout the trajectory of the ODE. It is defined as follows:
\begin{equation}
 \label{eq:energycons_1}   
 \begin{aligned}
    \mathcal{E}(a_X,a_Y,b_X,b_Y)&=a_Xb_X+\frac{a_Yb_Y}{c}-\frac{b_YG_2(b_X)}{c}-\frac{a_YG_1(a_X)}{c}-(1-\rho)\cdot \int_{0}^{b_X}G_2(t)dt\\
\end{aligned}
\end{equation}

We choose this function so that we ensure the following:
\begin{claim}
\label{appendix:claim_conservation_1}
\begin{align}
    \frac{d}{dx}\mathcal{E}(a_X(x),a_Y(x),b_X(x),b_Y(x))&=0
\end{align}    
\end{claim}
The intuition for the above choice is to look for an $\mathcal{E}$ such that 
\begin{align*}
    \frac{\partial \mathcal{E}}{\partial a_X}=\frac{da_Y}{dx}, \;\;\; \frac{\partial \mathcal{E}}{\partial b_X}=-\frac{da_X}{dx}\\
   c \frac{\partial \mathcal{E}}{\partial a_Y}=\frac{db_Y}{dx}, \;\;\; -c\frac{\partial \mathcal{E}}{\partial b_Y}=\frac{db_X}{dx}
\end{align*}
Once we have this, we get
\begin{align*}
    \frac{d \mathcal{E}}{dx}&=\frac{\partial \mathcal{E}}{\partial a_X}\cdot \frac{da_X}{dx}+\frac{\partial \mathcal{E}}{\partial a_Y}\cdot \frac{da_Y}{dx}+\frac{\partial \mathcal{E}}{\partial b_X}\cdot \frac{db_X}{dx}+\frac{\partial \mathcal{E}}{\partial b_Y}\cdot \frac{db_Y}{dx}\\
    &=0
\end{align*}

Note that since $\hat{X}_L,\hat{Y}_L\leq L$ almost surely and $\eta>0$ almost surely, we have that $b_{\hat{X}_L}(L)=b_{\hat{Y}_L}(L)=0$. Hence,
\begin{align}
\label{eq:energycons_2}
  \mathcal{E}(a_{\hat{X}_L}(L),b_{\hat{X}_L}(L),a_{\hat{Y}_L}(L),b_{\hat{Y}_L}(L))&=-\frac{a_{\hat{Y}_L}(L)G_1(a_{\hat{X}_L}(L))}{c}\leq 0
\end{align}

\begin{claim}
Hence, for any $0\leq x\leq L$, we have that 
\begin{align}
\label{eq:energycons_3}
  \mathcal{E}(a_{\hat{X}_L}(x),b_{\hat{X}_L}(x),a_{\hat{Y}_L}(x),b_{\hat{Y}_L}(x))&\leq 0
\end{align}
\end{claim}

\begin{remark}
It can be established that $\mathcal{E}$ for the third equilibrium $I_{ODE}$ is $>0$.    
\end{remark}

Hence, we can focus only on $S_{ODE}$ and $U_{ODE}$ for the rest of the argument. Also, recall that $S_{ODE}$ is the desired equilibrium for our trajectory and we need to show that our ODE trajectory does not spend too much time close to $U_{ODE}$. We establish this next.

\subsubsection{Finite Escape Time from a Neighborhood of the Undesired Equilibrium \texorpdfstring{$U_{ODE}$}{U\string_ODE}}
\label{subsubsection:finiteescapetime}

Define $u_L(x)=1-a_{\hat{X}_L}(x)$, $v_L(x)=a_{\hat{Y}_L}(x)$, $p=b_{\hat{X}_L}(x)$.

Then $U_{ODE}$ corresponds to $(u_L,v_L,p_L)=(0,0,0)$. Then from \eqref{eq:ODE_truncated_1}, we have that 
\begin{equation}
    \begin{aligned}
\label{eqn:unstableeqm_1}
    v'=G_2(p)-v
\end{aligned}
\end{equation}
and 
\begin{equation}
\label{eqn:unstableeqm_2}
  \begin{aligned}
p'=p-vD_0(u), \;\;D_0(u):=\rho+(1-\rho)G_1(1-u) =1-(1-\rho)G_2(u)   
\end{aligned}  
\end{equation}

Differentiating \eqref{eqn:unstableeqm_1} and using 
\eqref{eqn:unstableeqm_2}, we get that
\begin{equation}
\label{eqn:unstableeqm_3}
  \begin{aligned}
v''&=G_2'(p)p'-v' \\
     &= pG_2'(p)-G_2(p)+v[1-D_0(u)G_2'(p)]\\
\end{aligned}  
\end{equation}

Because $G_2(.)$ is concave and $G_2(0)=0$, 
\begin{equation}
\label{eqn:unstableeqm_4}
  \begin{aligned}
pG_2'(p)\leq G_2(p)
\end{aligned}  
\end{equation}
Moreover, 
\begin{align*}
D_0(0)G_2'(p)=1\cdot c=c>1    
\end{align*}
Hence, by continuity, there exist constants $\delta_U>0$, $\kappa>0$ depending only on $c$ such that
\begin{equation}
\label{eqn:unstableeqm_5}
  \begin{aligned}
u\leq \delta_U, \;p\leq \delta_U \implies D_0(u)G_2'(p)\geq 1+\kappa
\end{aligned}  
\end{equation}
where $\delta_U$ represents closeness to the ``bad'' equilibrium $U_{ODE}$.
Then from \eqref{eqn:unstableeqm_3}, \eqref{eqn:unstableeqm_4}, \eqref{eqn:unstableeqm_5}, we get that 
\begin{equation}
\label{eqn:unstableeqm_6}
  \begin{aligned}
v''\leq -\kappa v
\end{aligned}  
\end{equation}
whenever $u\leq \delta_U$ and $p\leq \delta_U$. For $x\leq L$, $v=a_Y(x)>0$ and from monotonicity of $v=a_Y(x)$, we have that $v'\leq 0$. Then, define 
\begin{align*}
r(x)&:= -\frac{v'(x)}{v(x)}\geq 0   
\end{align*}
Then from \Cref{eqn:unstableeqm_6}, we have that 
\begin{equation}
\label{eqn:unstableeqm_7}
  \begin{aligned}
r'&=-\frac{v''}{v}+\left(\frac{v'}{v}\right)^2\geq \kappa+r^2\\
\implies \frac{d}{dx}\arctan\left(\frac{r}{\sqrt{\kappa}}\right)&\geq \sqrt{\kappa}
\end{aligned}  
\end{equation}
Now, since the arctangent takes values at most $\pi/2$ for non-negative numbers, any interval on which $1-a_X\leq \delta_U$ and $b_X\leq \delta_U$ has length at most 
\begin{equation}
\label{eqn:unstableeqm_8}
  \begin{aligned}
T_E:=\frac{\pi}{2\sqrt{\kappa}}
\end{aligned}  
\end{equation}
Further, since $1-a_X$ is non-decreasing and $a_Y$ is non-increasing, the set of $x$ values satisfying these two inequalities is itself an interval. The total amount of distance that the trajectory traverses in this constrained set is at most $T_E$, uniformly bounded in $L$. 
\subsubsection{Uniform Drift of the ODE Trajectory Away from Both \texorpdfstring{$S_{ODE}$}{S\string_ODE} and \texorpdfstring{$U_{ODE}$}{U\string_ODE}}
\label{subsubsection:uniformdrift}
Now that we have the escape condition for the ``bad'' equilibrium $U_{ODE}$, we show the following: if the ODE trajectory is uniformly away from $U_{ODE}$ and at least one of the functions $a_X,a_Y,b_X,b_Y$ is $\varepsilon$ away from the true equilibrium $S_{ODE}$, the trajectory spends an amount of time in this set that is uniformly bounded in $L$. That is, for any $\varepsilon$, a large enough $R_{\varepsilon}$ can be chosen so that for large enough $L\geq L_0$,
\begin{align*}
    a_X(R_{\varepsilon}), a_Y(R_{\varepsilon}), b_X(R_{\varepsilon}), b_Y(R_{\varepsilon})\leq \varepsilon,
\end{align*}
which then establishes tightness of the sequence $(\eta_1-\hat{X}_L,\eta_2-\hat{Y}_L)$ uniformly in $L$. From there, the immediate implication is that the sequence $(\hat{X}_L,\hat{Y}_L)$ is also tight.  For any $\delta_0>0$, define the admissible set:
\begin{equation}
\mathcal{A} = \left\{
\begin{aligned}
    & a_X,b_X,a_Y,b_Y \in[0,1]^4: \\
    & a_X+b_X\leq 1, a_Y+b_Y\leq 1, \\
    & \mathcal{E}(a_X,a_Y,b_X,b_Y)\leq 0, \\
    & a_X',a_Y',b_X',b_Y'\leq 0
\end{aligned}
\right\}
\end{equation}
Then, every point of every fixed point trajectory $a_{\hat{X}_L},a_{\hat{Y}_L},b_{\hat{X}_L},b_{\hat{Y}_L}$ belongs to $\mathcal{A}$. Now define 
\begin{equation}
\begin{aligned}
 K_{\delta_0}=\{z\in \mathcal{A}: \max_i z_i\geq \delta_0, \;(1-a_X\geq \delta_U \lor b_X\geq \delta_U)\}  
\end{aligned}
\end{equation}
Thus, $K_{\delta_0}$ consists of admissible states that are outside the $\delta_0$ neighborhood of $S_{ODE}$ and outside the escape region defined for $U_{ODE}$ in \cref{subsubsection:finiteescapetime}. The set $K_{\delta_0}$ is compact and by \cref{subsubsection:characterizationofeqm} contains no equilibrium of the ODE. Consider 
\begin{align*}
    \sigma(z):=-a_X'+b_X'+a_Y'+b_Y'\geq0 
\end{align*}
Since the slopes are non-positive on $\mathcal{A}$, we have that $\sigma(z)\geq 0$. But since $K_{\delta_0}$ contains no equilibrium, we have that $\sigma(z)>0$ and hence,
\begin{align}
  m_{\delta_0}=  \min_{z\in \mathcal{A}\cap K_{\delta_0}} \sigma(z)>0
\end{align}
and importantly, this number does not depend on $L$ (but may depend on $\delta_0,\delta_U,c$). Hence, the total $x$-distance that the ODE trajectory can traverse in $K_{\delta_0}$ is at most $\frac{4}{m_{\delta_0}}$ since $a_X+b_X+a_Y+b_Y\leq 4$. 

We now have all the ingredients that are needed to establish tightness for $(\hat{X}_L,\hat{Y}_L)$ uniformly in $L$.  Hence, given $\varepsilon$ for the tail probability bound, define $N_{\varepsilon}=\{z:\max\{a_X,b_X,a_Y,b_Y\}\leq \varepsilon/4 \}$. Further, for the bad equilibrium choose $1-a_X\leq \delta_E=\varepsilon $ and $b_X\leq \delta_E=\varepsilon$. Hence, from \cref{subsubsection:finiteescapetime} we get an escape time $T_E(c,\varepsilon)$ (a function of $\varepsilon, c$). Therefore, by the argument in \cref{subsubsection:uniformdrift}, we choose $R_{\varepsilon}=T_E+\frac{4}{m_{\varepsilon/4}}$ so that for $L\geq R_{\varepsilon}$
\begin{equation}
\label{eq:tightness_final_eqn}
    \begin{aligned}
        \p[|\hat{X}_L|>R_{\varepsilon}]+\p[|\hat{Y}_L|>R_{\varepsilon}]\leq \varepsilon
    \end{aligned}
\end{equation}

\subsection{Existence of a Fixed Point for the Map \texorpdfstring{$S_1(\cdot,\cdot)$}{S₁(·, ·)}}
\label{subsection:continuityforfp}
Given the above lemma for tightness of the sequence $(\hat{X}_L,\hat{Y}_L)$, we get from Prokhorov's theorem that for every sequence $(\hat{X_{L_n}},\hat{Y}_{L_n})$ there exists a further subsequence $(\hat{X_{L_{n_j}}},\hat{Y}_{L_{n_j}})$ that converges to a pair of random variables $(\hat{X},\hat{Y})$. We want to show that this pair of random variables in $\mathcal{P}(\R)\times \mathcal{P}(\R)$ does not depend on the subsequence, which will prove convergence of the original sequence $(\hat{X}_L,\hat{Y}_L)$ to some $(\hat{X},\hat{Y})$. Further, we want the following lemma:

\begin{lemma}
\label{appendix_lem:tightness_fp_2}
Suppose that we have a sequence $(\hat{X}_L,\hat{Y}_L)$ that converges weakly to the pair of random variables $(\hat{X},\hat{Y})$ such that for each $L>0$, $(\hat{X}_L,\hat{Y}_L)$ is a fixed point for $S_{1,L}(\cdot,\cdot)$. Then, $(\hat{X},\hat{Y})$ is a fixed point of $S_1(\cdot,\cdot)$.
\end{lemma}
\begin{proof}
The proof follows by observing that the operator $S_{1,L}(\cdot,\cdot)$ converges uniformly on compact sets to $S_1(\cdot,\cdot)$ along with the given fact that there is weak convergence of the sequence $(\hat{X}_L,\hat{Y}_L)$ to $(\hat{X},\hat{Y})$. We want to establish the following two claims:
\begin{align}
\lim_{L\rightarrow \infty} S_1(\hat{X}_L,\hat{Y}_L)&=S_1(\hat{X},\hat{Y})\\
\lim_{L\rightarrow \infty} S_{1,L}(\hat{X}_L,\hat{Y}_L)&=S_1(\hat{X}_L,\hat{Y}_L)
\end{align}
The second equality above follows from the tightness of the sequence $(\hat{X}_L,\hat{Y}_L)$ (see \cref{appendix_lem:tightness_trun_fp_1})  and the fact that $(\hat{X}_L,\hat{Y}_L)$ is a fixed point of $S_{1,L}(\cdot,\cdot)$.

We will now show the first equality, which establishes weak continuity of the map $S_1(\cdot,\cdot)$. For that, we will establish a coupling between $S_1(\hat{X}_L,\hat{Y}_L)$ and $S_1(\hat{X},\hat{Y})$. Define a common probability space $(\Omega,\mathcal{F},\p)$ where $N^{(j)}\sim \poi(c(1-\rho))$ for $j\in[2]$ and $N^{(j)}$ are independent. Further, $N_1=N^{(1)}$ and $N_2=(N^{(2)}|N^{(2)}\geq 1)$. Assume that this probability space has access to an infinite sequence of independent random variables $(\hat{X}_{L,i,r})$ for $i\in\N$ and $r\in[2]$ and also to $(\hat{Y}_{L,i}),(\hat{X}_{i}),(\hat{Y}_{i})$. Using weak convergence and a standard quantile coupling, we can couple these sequences in this probability space such that for any finite $i$ we have that for all $\varepsilon,\delta>0$ there exists an $L\geq L_0(\varepsilon,\delta)$ such that
\begin{align}
    \p[|\hat{X}_{L,i}-\hat{X}_i|>\varepsilon]&<\delta\\
     \p[|\hat{Y}_{L,i}-\hat{Y}_i|>\varepsilon]&<\delta
\end{align}
Further, we assume access to an infinite sequence of $\eta_{1,i},\eta_{2,i}\sim \Exp(1)$ independent random variables. Now, observe that for any finite $i$ under our coupling, we have that 
\begin{align}
    (S_1(\hat{X}_L,\hat{Y}_L)|N_1=i,N_2=j)&=(\min\{\eta_{1,1}-\hat{Y}_{L,1}, \eta_{1,k_1+1}-\hat{X}_{L,k_1,1}\}_{k_1\leq i} ,\min\{\eta_{2,k_2}-\hat{X}_{L,k_2,2}\}_{k_2\leq j})
\end{align}
Now, since $i,j$ are almost surely finite, the $\eta_{a,b}$s are almost surely finite and the minimum operator is a $1$-Lipschitz function with respect to the supremum norm on its inputs, the claim follows.

\end{proof}

\subsection{Exponential Tails for the Fixed Points}

In this subsection, we establish exponential tails on any fixed point $(\hat{X},\hat{Y})$ of the random variable map. This helps us obtain uniqueness of the solutions $(\hat{X},\hat{Y})$ for \eqref{eqn_fp3_early} and \eqref{eqn_fp4_early}. 

\begin{lemma}
\label{appendix_lem:exp_tails_1}
For any $L>0$ and the corresponding fixed point $(\hat{X}_L,\hat{Y}_L)$, the following holds for any $x\geq 0$:
\begin{align*}
   \sup_L \p[|(\eta-\hat{X}_L)|\geq x]+\p[|\eta-\hat{Y}_L|\geq x]\leq C_{\beta}e^{-\beta x}
\end{align*}
for some  constant $C_{\beta}$ and $0<\beta<\sqrt{1-c\rho}$ and $\eta\sim \Exp(1)$. Further, for any fixed point $(\tilde{X},\tilde{Y})$ (not necessarily any subsequential limit $\hatfp$) of the original map,
\begin{align*}
    \p[|(\eta-\tilde{X})|\geq x]+\p[|\eta-\tilde{Y}|\geq x]\leq C_{\tilfp}e^{-\beta x},
\end{align*}
where the constant $C_{\tilfp}$ can possibly depend on $\tilfp$.
\end{lemma}
\begin{proof}
We have from the tightness lemma (\Cref{lem:tightness_trun_fp_1}) that for every $\delta>0$, there is a finite number $R_{\delta}$ independent of $L$ such that 
\begin{equation}
\label{eq:exp_tails_1}
\begin{aligned}
    \p[|\eta-\hat{X}_L|\geq R_{\delta}]+\p[|\eta-\hat{Y}_L|\geq R_{\delta}]\leq \delta
\end{aligned}    
\end{equation}
Further, for any fixed point $\tilfp$ of $S_1(\cdot,\cdot)$, since $\tilde{X}$ and $\tilde{Y}$ are finite laws, such an $R_{\delta}$ exists, but $R_{\delta}$ could depend on the specific fixed point.
Our goal is to strengthen this result to get exponential tails for the sequence of fixed points $(\hat{X}_L,\hat{Y}_L)$. But first, we establish a numerical claim based on which we define our exponential tail bounds:
\begin{claim}
\label{claim:exp_tails_1}
For $c>1$ and $\rho$ being the smaller root of $\rho=e^{-c(1-\rho)}$, we have that $c\rho<1$.
\end{claim}
\begin{proof}
Observe that 
\begin{align*}
    c&=-\frac{\log \rho}{1-\rho}\\
    \implies c\rho&=-\frac{\rho\log \rho}{1-\rho}
\end{align*}
Then, observe that for $0<\rho<1$, 
\begin{align*}
   f_1(\rho)= 1-\rho+\rho\log \rho>0
\end{align*}
since $f_1(1)=0$ and $f'(\rho)=\log \rho <0$ for $\rho\in(0,1)$. The above inequality implies that 
\begin{align*}
    c\rho &= \frac{-\rho\log\rho }{1-\rho}<1 \qedhere
\end{align*}
\end{proof}
Hence, from now on we fix $0<\beta<\sqrt{1-c\rho}<1$. We further define a few more useful quantities: For $\delta>0$, 
\begin{equation}
\label{eq:exp_tails_2}
  \begin{aligned}
g_\delta:=\sup_{0< u\leq \delta}\frac{G_1(u)}{u}, \; \;\;p_\delta:=\sup_{0< u\leq \delta}\frac{G_2(u)}{u}, \;\;\;h_\delta:=\rho+(1-\rho)G_1(\delta),      
\end{aligned}  
\end{equation}

By differentiability at $0$ and \Cref{claim:ODE_property_1},
\begin{equation}
\label{eq:exp_tails_limits}
\begin{aligned}
g_\delta\rightarrow G_1'(0)=c\rho, \;\;p_{\delta}\rightarrow G_2'(0)=c, \;\; h_\delta\rightarrow \rho
\end{aligned}
\end{equation}
as $\delta\downarrow 0$. Therefore, 
\begin{align}
    p_{\delta}h_{\delta}\rightarrow c\rho
\end{align}
because $c\rho<1-\beta^2$ by \Cref{claim:exp_tails_1}, we can choose $\delta>0$ sufficiently small that 
\begin{equation}
\label{eq:exp_tails_3}
\begin{aligned}
g_\delta< 1-\beta^2, \;\;\;\;\; p_\delta h_\delta<1-\beta^2 
\end{aligned}
\end{equation}
Fix such a $\delta$ and let $R:=R_\delta$ be chosen according to our tightness guarantee uniform in $L$ as per \eqref{eq:exp_tails_1}. Note that such a $\delta$ exists for any fixed point of the original finite map $S_1(\cdot,\cdot)$ and hence, the proof extends to any fixed point.

\subsubsection{A Weighted Convolution Estimate}
For $L>R$ and a non-negative function $f$ on $[R,L]$, define 
\begin{equation}
    ||f||_{\beta,L}:=\sup_{R\leq x\leq L}e^{\beta(x-R)}f(x)
\end{equation}
We will eventually establish that for 
\begin{align*}
   f_{1,L}(x)=-\frac{da_X(x)}{dx}, \;\; f_{2,L}(x)=-\frac{db_X(x)}{dx}, \;\;f_{3,L}(x)=-\frac{da_Y(x)}{dx}, f_{4,L}(x)=-\frac{db_Y(x)}{dx}, 
\end{align*}
$f_i({\beta,L})=O(1)$ (independent of $L$), which would imply that $f_{i,L}(x)\leq C_{\beta,R} e^{-\beta(x-R)}\leq C_{\beta}e^{-\beta x}$ for $x\geq R$ uniformly in $L$, establishing exponential tails for $\eta-\hat{X}$ and $\eta-\hat{Y}_L$.

Now, we prove the following implication based on the definition of $f(\beta,L)$:
\begin{claim}
\label{claim:exp_tails_2}
For $0<\beta<1$, 
\begin{align}
    \sup_{R\leq x\leq L}e^{\beta (x-R)}\int_{R}^{x}e^{-(x-s)}f(s)ds&\leq \frac{1}{1-\beta}||f||_{\beta,L}\\
    \sup_{R\leq x\leq L}e^{\beta (x-R)}\int_{x}^{L}e^{-(s-x)}f(s)ds&\leq \frac{1}{1+\beta}||f||_{\beta,L}
\end{align}
\end{claim}
\begin{proof}
From the definition, we have that for $x\geq R$, $f(x)\leq ||f||_{\beta,L}e^{-\beta(x-R)}$. Substituting that into the first expression, we have that for any $x:R\leq x\leq L$,
\begin{align*}
    e^{\beta (x-R)}\int_{R}^{x}e^{-(x-s)}f(s)ds&\leq e^{\beta (x-R)}\int_{R}^{x}e^{-(x-s)}||f||_{\beta,L}\cdot e^{-\beta(s-R)}ds\\
    &=e^{-(1-\beta)x}||f||_{\beta,L}\int_{R}^x e^{(1-\beta)s}ds\\
    &\leq \frac{||f||_{\beta,L}}{1-\beta}
\end{align*}
Similarly, for the other expression, 
\begin{align*}
    e^{\beta (x-R)}\int_{x}^{L}e^{-(s-x)}f(s)ds&\leq e^{\beta (x-R)}\int_{x}^{L}e^{-(s-x)}||f||_{\beta,L}e^{-\beta(s-R)}ds\\
    &=e^{(1+\beta)x}||f||_{\beta,L}\int_{x}^L e^{-(1+\beta)s}ds\\
    &\leq \frac{||f||_{\beta,L}}{1+\beta} \qedhere
\end{align*}
\end{proof}

The different denominators $1-\beta$ and $1+\beta$ are important and their product $1-\beta^2<1$ will lead to the exponential tails. 

\subsubsection{Exponential Decay of the Tails of \texorpdfstring{$(\hat{X}_L,\hat{Y}_L)$}{(X̂\string_L, Ŷ\string_L)} Uniformly in \texorpdfstring{$L$}{L}}

We first prove exponential decay for $b_X(x)$ and $a_Y(x)$. Note that on $[R,L]$ tightness implies that $a_X,a_Y,b_X,b_Y$ are all at most $\delta$. We will prove the following lemma:

\begin{lemma}
\label{lem:exp_tails_2}
There exists a constant $C_{2,\beta}'+C_{3,\beta}'$ (independent of $L$) such that for any $x\geq 0$ and $x\leq L$ (for any $L$)
\begin{align}
b_X(x)+a_Y(x)\leq     (C_{2,\beta}'+C_{3,\beta}')e^{-\beta x}
\end{align}
\end{lemma}

Hence, by \eqref{eq:exp_tails_2}, we have that 
\begin{equation}
\label{eq:exp_tails_4}
    \begin{aligned}
    G_2(b_X)\leq p_{\delta}b_X, \;\;\; \rho+(1-\rho)G_1(a_x)\leq h_{\delta}
\end{aligned}
\end{equation}

From the ODE (\cref{eq:ODE_truncated_1}), we have that 
\begin{equation}
\label{eq:exp_tails_5}
  \begin{aligned}
    a_Y'+a_Y=G_2(b_X)
\end{aligned}  
\end{equation}

Integrating from $R$ to $x$ for $x\geq R$, we get that 
\begin{equation}
\label{eq:exp_tails_6}
  \begin{aligned}
   a_Y(x)=e^{-(x-R)}a_Y(R)+\int_R^x e^{-(x-s)}G_2(b_X(s))ds
\end{aligned}  
\end{equation}
Using \eqref{eq:exp_tails_4}, we have that
\begin{equation}
\label{eq:exp_tails_7}
  \begin{aligned}
    a_Y(x)\leq e^{-(x-R)}a_Y(R)+p_{\delta}\int_R^xe^{-(x-s)}b_X(s)ds
\end{aligned}  
\end{equation}
Now, applying \cref{claim:exp_tails_2}, we have that
\begin{equation}
\label{eq:exp_tails_8}
  \begin{aligned}
    ||a_Y||_{\beta,L}\leq a_Y(R)+\frac{p_\delta}{1-\beta}||b_X||_{\beta,L}
\end{aligned}  
\end{equation}
Similarly, the third equation of \cref{eq:ODE_truncated_1} gives 
\begin{equation}
\label{eq:exp_tails_9}
  \begin{aligned}
    b_X'-b_X=-r_X
\end{aligned}
\end{equation}
where $r_X(x):=\p[\hat{X}_L\geq x]=a_Y[\rho+(1-\rho)G_1(a_X)]$.
Now, since $b_X(L)=0$, integrating we get that 
\begin{equation}
\label{eq:exp_tails_bX_integral}
  \begin{aligned}
    b_X(x)=\int_x^L e^{-(s-x)}r_X(s)ds 
\end{aligned}
\end{equation}
By \eqref{eq:exp_tails_4}, 
\begin{equation}
\label{eq:exp_tails_10}
  \begin{aligned}
    b_X(x)&\leq h_\delta\int_x^L e^{-(s-x)}a_Y(s)ds \\
    \implies ||b_X||_{\beta,L}&\leq h_\delta\frac{||a_Y||_{\beta,L}}{1+\beta}
\end{aligned}
\end{equation}
where the last inequality follows from \cref{claim:exp_tails_2}.
Now, substituting \cref{eq:exp_tails_10} into \cref{eq:exp_tails_7}, we have that 
\begin{equation}
\label{eq:exp_tails_11}
  \begin{aligned}
    ||a_Y||_{\beta,L}&\leq a_Y(R)+\frac{p_\delta h_\delta}{1-\beta^2}||a_Y||_{\beta,L}\\
   \implies  ||a_Y||_{\beta,L}&\leq a_Y(R)\cdot \frac{1-\beta^2}{1-\beta^2-p_\delta h_\delta}
\end{aligned}
\end{equation}
where $1-\beta^2-p_\delta h_\delta>0$ by \cref{eq:exp_tails_3}. Hence, we have that 
$||a_Y||_{\beta,L}\leq C_{3,\beta}$ (uniformly in $L$) and again from \cref{eq:exp_tails_10} we have $||b_X||_{\beta,L}\leq C_{2,\beta}$ (uniformly in $L$). Finally, appealing to the definition of $||.||_{\beta,L}$ we get that for $x\geq R$
\begin{equation}
\label{eq:exp_tails_pointwise_aY_bX}
  \begin{aligned}
   a_Y(x)&\leq ||a_Y||_{\beta,L}e^{-\beta(x-R)}\leq C_{3,\beta} e^{-\beta(x-R)}\leq C_{3,\beta}'e^{-\beta x}\\
   b_X(x)&\leq ||b_X||_{\beta,L}e^{-\beta(x-R)}\leq C_{2,\beta} e^{-\beta(x-R)}\leq C_{2,\beta}'e^{-\beta x}
\end{aligned}
\end{equation}
and further, if we choose $C_{3,\beta}'$ (resp. $C_{2,\beta}'$) large enough so that  $C_{3,\beta}'\geq e^{\beta R}$ (resp. $C_{2,\beta}'$), the inequality holds for all $x\geq 0$ which finishes the proof.

Now, we prove the lemma for the other two functions, $a_X(x),b_Y(x)$, using the same strategy as above. Hence, we have the following:

\begin{lemma}
\label{lem:exp_tails_3}
There exists a constant $C_{1,\beta}+C_{4,\beta}$ (independent of $L$) such that for any $x\geq 0$ and $x\leq L$ (for any $L$)
\begin{align}
a_X(x)+b_Y(x)\leq     (C_{1,\beta}+C_{4,\beta})e^{-\beta x}
\end{align}
\end{lemma}

For convenience, define $\ell_X=\p(\hat{X}_L\leq -x)=b_Y(x)+(1-\rho)G_2(b_X(x))(1-b_Y(x))$. 

From the ODE (\cref{eq:ODE_truncated_1}), we have that 
\begin{equation}
\label{eq:exp_tails_12}
  \begin{aligned}
    a_X'+a_X=\ell_X, \;\;\; \ell_X=b_Y+(1-\rho)G_2(b_X)(1-b_Y)
\end{aligned}  
\end{equation}

Hence, by \eqref{eq:exp_tails_2}, on $[R,L]$ we have that 
\begin{equation}
\label{eq:exp_tails_13}
    \begin{aligned}
    G_1(a_X)\leq g_\delta a_X, \;\;\; \ell_X\leq b_Y+(1-\rho)G_2(b_X)\leq b_Y+(1-\rho)p_\delta b_X
\end{aligned}
\end{equation}

Integrating from $R$ to $x$ for $x\geq R$, we get that 
\begin{equation}
\label{eq:exp_tails_14}
  \begin{aligned}
   a_X(x)=e^{(x-R)}a_X(R)+\int_R^x e^{-(x-s)}\ell_X(s)ds
\end{aligned}  
\end{equation}
Using \eqref{eq:exp_tails_13} and \cref{claim:exp_tails_2}, we have that
\begin{equation}
\label{eq:exp_tails_15}
  \begin{aligned}
 ||a_X||_{\beta,L}\leq a_X(R)+\frac{1}{1-\beta}(||b_Y||_{\beta,L}+(1-\rho)p_{\delta}||b_X||_{\beta,L})
\end{aligned}  
\end{equation}
Now, from the fourth equation of \cref{eq:ODE_truncated_1}, we have that
\begin{equation}
\label{eq:exp_tails_16}
  \begin{aligned}
    b_Y'-b_Y=-G_1(a_X)
\end{aligned} 
\end{equation}
Using the fact that $b_Y(L)=0$ and integrating we get that
\begin{equation}
\label{eq:exp_tails_17}
  \begin{aligned}
    b_Y(x)=\int_{x}^L e^{-(s-x)}G_1(a_X(s))ds
\end{aligned}
\end{equation}
Using the fact that $G_1(a_X)\leq a_Xg_{\delta}$ on $[R,L]$, we have from \cref{claim:exp_tails_2}
\begin{equation}
\label{eq:exp_tails_18}
  \begin{aligned}
    ||b_Y||_{\beta,L}\leq \frac{g_\delta}{1+\beta}||a_X||_{\beta,L} 
\end{aligned}
\end{equation}
Now, substituting \cref{eq:exp_tails_18} into \cref{eq:exp_tails_15} and using the bound  $||b_X||_{\beta,L}\leq C_{2,\beta}$  from \Cref{lem:exp_tails_2}, we have that 
\begin{equation}
\label{eq:exp_tails_19}
  \begin{aligned}
     ||a_X||_{\beta,L}&\leq a_X(R)+\frac{1}{1-\beta}\left(\frac{g_\delta}{1+\beta}||a_X||_{\beta,L}+(1-\rho)p_{\delta}C_{2,\beta}\right)\\
 \implies  ||a_X||_{\beta,L}\left(1-\frac{g_\delta}{1-\beta^2}\right)&\leq a_X(R)+\frac{(1-\rho)p_\delta}{1-\beta}C_{2,\beta} 
\end{aligned}
\end{equation}
where $\left(1-\frac{g_\delta}{1-\beta^2}\right)>0$ since $g_\delta<1-\beta^2$ by  \cref{eq:exp_tails_3}. Hence, we have that 
$||a_X||_{\beta,L}\leq C_{1,\beta}$ (uniformly in $L$) and again from \cref{eq:exp_tails_18} we get that $||b_Y||_{\beta,L}\leq C_{4,\beta}$ (uniformly in $L$). Finally, appealing to the definition of $||.||_{\beta,L}$ we get that for $x\geq R$
\begin{equation}
\label{eq:exp_tails_20}
  \begin{aligned}
   a_X(x)&\leq ||a_X||_{\beta,L}e^{-\beta(x-R)}\leq C_{1,\beta} e^{-\beta(x-R)}\leq C_{1,\beta}'e^{-\beta x}\\
   b_Y(x)&\leq ||b_Y||_{\beta,L}e^{-\beta(x-R)}\leq C_{4,\beta} e^{-\beta(x-R)}\leq C_{4,\beta}'e^{-\beta x}
\end{aligned}
\end{equation}
and further, if we choose $C_{1,\beta}'$ (resp. $C_{4,\beta}'$) large enough so that  $C_{1,\beta}'\geq e^{-\beta R}$ (resp. $C_{4,\beta}'$), the inequality holds for all $x\geq 0$ which finishes the proof. 
\end{proof}

\subsection{Uniqueness of the Fixed Point for \texorpdfstring{$S_1(\cdot,\cdot)$}{S₁(·, ·)}}
Now, we will prove that $(\hat{X},\hat{Y})$ is the unique fixed point of $S_1(\cdot,\cdot)$ using the fact from \cref{thm:involutioninvariant_fixed}. But first we will establish that any fixed point $\tilfp$ has a bounded MGF. That is, we claim that it has a bounded MGF in $(-\beta,\beta)$.

\begin{lemma}
\label{appendix_lem:exp_tails_fixed_point_main}
For any fixed point $\tilfp$ of the map $S_1(\cdot,\cdot)$, the following holds for any $0<\beta<\sqrt{1-c\rho}$ and $t\in (-\beta,\beta)$: 
\begin{align}
    \sup_t \E[e^{t\tilde{X}}]+\E[e^{t\tilde{Y}}]\leq C_{\tilfp}<\infty
\end{align}
\end{lemma}
\begin{proof}
This follows from \cref{appendix_lem:exp_tails_1} by the implication that for $0<t<\beta<\sqrt{1-c\rho}$
\begin{align*}
\E[e^{t(\eta-\tilde{Y})}]&=1+t\int_{0}^{\infty}  e^{tx}\bar{F}_{\eta-\tilde{Y}}(x)dx -t\int_{-\infty}^{0}e^{tx}F_{\eta-\tilde{Y}}(x)dx\\
\E[e^{t\eta}]\cdot \E[e^{-t\tilde{Y}}]&\leq 1+tC_{\tilfp}\int_{0}^{\infty}e^{tx}e^{-\beta x}dx\\
\frac{1}{1-t} \cdot \E[e^{-t\tilde{Y}}]&\leq 1+\frac{t}{\beta-t}C_{\tilfp}\\
\E[e^{-t\tilde{Y}}]&\leq \frac{1}{1-t}\left(1+\frac{t}{\beta-t}C_{\tilfp}\right)
\end{align*}
Similarly, for the other tail, consider now 
\begin{align*}
\E[e^{-t(\eta-\tilde{Y})}]&=1-t\int_{0}^{\infty}  e^{-tx}\bar{F}_{\eta-\tilde{Y}}(x)dx +t\int_{-\infty}^{0}e^{-tx}F_{\eta-\tilde{Y}}(x)dx\\
\E[e^{-t\eta}]\cdot \E[e^{t\tilde{Y}}]&\leq 1+tC_{\tilfp}\int_{0}^{\infty}e^{tx}e^{-\beta x}dx\\
\frac{1}{1+t} \cdot \E[e^{t\tilde{Y}}]&\leq 1+\frac{t}{\beta-t}C_{\tilfp}\\
\E[e^{t\tilde{Y}}]&\leq \frac{1}{1+t}\left(1+\frac{t}{\beta-t}C_{\tilfp}\right)
\end{align*}
The proof for $\tilde{X}$ follows in the same way. 
\end{proof}

We now use the properties of the minimum weight perfect matching $H_{\infty,\opt}^{PM}$ on $T_{\infty}^{PM}$ from the following theorem (restated) to claim that the probability that the planted edge is recovered by $H_{\infty,\opt}^{PM}$ on $T_{\infty}^{PM}$ when the root has exactly two incident unplanted edges does not depend on $\tilfp$.
\begin{theorem}
\label{appendix_thm:involutioninvariant_fixed}
 The minimum involution invariant random matching $H_{\infty,\opt}^{PM}$ is a measurable function of the edge lengths $w_{\infty}$.   In other words, $H_{\infty,\opt}^{PM}$ is a fixed matching given the weights $w_{\infty}$ on $T_{\infty}^{PM}$.
\end{theorem}
Recall that $\tilfp$ was the fixed point of the conditional map $S_1(\cdot,\cdot)$ but \cref{lemma:splitRDEinf} tells us that this can be extended to a solution $(X',Y')$ for the original RDE given by \eqref{eqn_fp1},\eqref{eqn_fp2} simply because we only consider those solutions relevant to the minimum weight involution invariant matching. In other words, it is sufficient to consider the uniqueness of the fixed point of $S_1(\cdot,\cdot)$ to conclude that there is a unique pair $(X^*,Y^*)$ used in defining the law of $H_{\infty,\opt}^{PM}$.

Now, using the boundedness of the MGF in an interval $(-\beta,\beta)$ for any solution $\tilfp$ to $S_1(\cdot,\cdot)$, we establish uniqueness. 

Thus, we have the following theorem.
\begin{theorem}
\label{appendix_thm:uniquenessRDE}
The map $S_1(\cdot,\cdot)$ has a unique fixed point $(\hat{X},\hat{Y})$. 
\end{theorem}
\begin{proof}
Consider the joint law $(T_{\infty}^{PM}, H_{\infty,\opt}^{PM})$ where we also have the event that the root $\phi$ has three children, $v_1,v_2,v_3$, where $v_1$ is a planted child and $v_2,v_3$ are unplanted. Now, using \cref{thm:involutioninvariant_fixed} we get that the law of $\mathds{1}[\{\phi,v_1\}\in H_{\infty,\opt}^{PM}]$ does not depend on the choice of fixed point of $S_1(\cdot,\cdot)$. Consider any such fixed point $\tilfp$ for this discussion. Hence, from our message-passing algorithm, we get that 
\begin{align}
    \mathds{1}[\{\phi,v_1\}\in H_{\infty,\opt}^{PM}\cap \text{deg}(\phi)=3]&=\mathds{1}[w_{\infty}(\{\phi,v_1\})-Y_{v_1}< w_{\infty}(\{\phi,v_i\})-X_{v_i}] \cap \mathds{1}[\text{deg}(\phi)=3]
\end{align}
for $i\in\{2,3\}$
where $Y_{v_1}$ denotes the $Y$ message at $v_1$ in the subtree of $v_1$ and $X_{v_2},X_{v_3}$ denote the messages at $v_2,v_3$ from their respective subtrees  in $T_{\infty}^{PM}$. Further, $w_{\infty}(\{\phi,v_i\})\sim \Exp(1)$ independently for $i\in[3]$, and these weights are independent of $Y_{v_1}$ and $X_{v_2},X_{v_3}$. Further, we assumed $Y_{v_1}\sim Y'$ and $X_{v_2},X_{v_{3}}\sim X'$ where $(X',Y')$ are extensions of the fixed point $\tilfp$ for the original RDE given by  \eqref{eqn_fp1},\eqref{eqn_fp2} and as remarked earlier, this is done uniquely in light of \cref{lemma:splitRDEinf}. Now, we compute the expectation of the above random variable conditioning on the edge weights $\eta_1,\eta_2,\eta_3$ along with the event that $\phi$ has degree $3$ to conclude that 
\begin{multline}
    \p [\{\phi,v_1\}\in H_{\infty,\opt}^{PM}\cap \text{deg}(\phi)=3] 
    =\p[\eta_1-Y'<\eta_2-X']\\
    =\p[(Y'-X_1'>\eta_1-\eta_2)\cap (Y'-X_2'>\eta_1-\eta_3)],
\end{multline}
where $\eta_1,\eta_2,\eta_3$ are i.i.d. $\Exp(1)$. Since $(\eta_1-\eta_2 ,\eta_1-\eta_3)$ will take values over all of $\R^2$, the above equation implies that the joint law of $(Y'-X_1',Y'-X_2')$ is independent of the choice of fixed point of the RDE. This further implies that the finite part of the joint law given by $(\tilde{Y}-\tilde{X_1},\tilde{Y}-\tilde{X_2})$ is independent of the choice of fixed point of $S_1(\cdot,\cdot)$ since $\p[Y'=\infty]=\p[X'=-\infty]=\rho$ and $\p[Y'=-\infty]=\p[X'=\infty]=0$. 

Finally, we now define the joint cumulant function $Z(s,t)$ for $s\in (-\beta,\beta)$ and $t\in(-\beta,\beta)$ given by 
\begin{align}
    Z(s,t):=\log (\E[e^{s(\tilde{Y}-\tilde{X_1})+t(\tilde{Y}-\tilde{X_2})}]
\end{align}
This function is well-defined for our choices of $s,t$ due to \cref{appendix_lem:exp_tails_fixed_point_main} and the fact that the MGF is strictly positive here since the laws are finite with probability $1$. Now, we have the following claim:

\begin{claim}
\label{appendix_claim_cumulant_implication}
The function $Z(s,t)$ uniquely determines the MGFs of both $\tilde{X}$ and $\tilde{Y}$.
\end{claim}
\begin{proof}
Consider the following equation for the mixed second derivative of $Z(s,t)$ given by
\begin{align}
    \frac{\partial^2}{\partial t \partial s}Z(s,t)=K_Y''(s+t)
\end{align}
where $K_Y(s+t)=\log M_Y(s+t)$ denotes the MGF of $\tilde{Y}$ at $s+t$. To see this, observe that $Z(s,t)=K_Y(s+t)+K_X(-s)+K_X(-t)$. Differentiating w.r.t. $t$ and $s$ yields the equality above. Now, observe that integrating twice gives 
\begin{align}
    K_Y(s)&=K_Y(0)+sK_Y'(0)+\int_{0}^s (s-u)K_Y''(u)du
\end{align}
where $K_Y'(0)=\E[\tilde{Y}]$. Further, $K_Y(0)=0$ since $\log\E[e^{0\tilde{Y}}]=\log 1=0$. Now, this implies that $K_Y(s)$ is determined in an interval $(-\beta,\beta)$ around $0$ up to fixing the mean $\E[\tilde{Y}]$. But we claim that if $\tilfp$ is a fixed point of $S_1(\cdot,\cdot)$, then this fixed point is not preserved under translations. Hence, consider our map $S_1(\cdot,\cdot)$ and observe that the fixed point equation is given by 
\begin{align}
    \tilde{Y}=\min_{j\leq N}\{\eta_j-\tilde{X}_j\}
\end{align}
for $N\sim (\poi(c(1-\rho))|\geq 1)$. Then, if $\tilde{X}\rightarrow \tilde{X}+d$ for some $d\neq 0$, we get that $\tilde{Y}\rightarrow \tilde{Y}-d$ and hence, $d=0$ and the MGF is uniquely determined since $\E[\tilde{Y}]$ is unique. 
\end{proof}
Therefore, since the MGF of $\tilde{Y}$ is uniquely determined, it follows for $\tilde{X}$ as well and this establishes a unique fixed point $(\hat{X},\hat{Y})$ for $S_1(\cdot,\cdot)$.
\end{proof}

\newcommand{\Y}{\bar{F}_{Y'}}
\newcommand{\X}{\bar{F}_{X'}}
\renewcommand{\Z}{\bar{F}_{Z'}}

\section{Local Weak Convergence Framework}
\label{appendix_section:localweakconvergence}

In this section, we recall the local weak convergence framework for the reader. We recall Appendix $C$ in~\cite{moharrami2021planted} for the convenience of the reader (see also~\cite{van2024random}). We will establish the relevant definitions in this section along with the Poisson Infinite tree for our planted networks. Consider a Borel space $(S,\cal{S})$ consisting of a set $S$ and a $\sigma$-algebra $\cal{S}$.  

In the next two subsections, we describe the local weak limits of the rooted weighted graph $G_n$ in the cases where we have a planted perfect matching or a planted spanning tree. Recall that  $G_n=(V_n,E_n)$ is an Erd\H{o}s--R\'enyi random graph with parameter $c/n$ with the appropriate planted subgraph. We define weights on the edges of the graph $G_n$ where for any edge $e\in E_n$, $w_n(e)\sim \eta$, where $\eta$ is given by $\Exp(1)$. With these weights, we now denote the weighted graph defined above by $(G_n,w_n)$. We will be working with simple loopless undirected graphs $G=(V,E)$. A perfect matching $H\subseteq E$ on this graph is a set of edges such that every vertex $v$ has a unique partner, denoted by $H(v)$, adjacent to it by an edge in $H$. 

A rooted graph $G_o=(V,E,\phi)$ is a graph with a distinguished vertex $\phi\in V$. The height of a vertex $v\in V$ in a rooted graph $G_o=(V,E,\phi)$ is the shortest-path distance from $\phi$ to $v$, i.e., the minimum number of edges among all the paths from $\phi$ to $v$.

A planted graph $G=(V,E,H^{*})$  is a graph together with a planted matching $H^\star\subset E$. Similarly, a rooted planted graph $G_o=(V,E,H^\star,\phi)$ is a planted graph with a distinguished vertex $\phi$. We refer to the edges in $H^\star$ and $E\setminus H^\star$ as planted and unplanted edges, respectively. 

Two planted graphs $G=(V,E,H^\star)$ and $G'=(V',E',H^{\star'})$ are said to be isomorphic if there exists a bijection $\gamma:V\rightarrow V'$ such that $\{v_1,v_2\}\in E$ if and only if $\{\gamma(v_1),\gamma(v_2)\}\in E'$ and $\{v_1,v_2\}\in H^\star$ if and only if $\{\gamma(v_1),\gamma(v_2)\}\in H^{\star'}$. This preserves the unplanted and the planted parts separately. Then, a rooted isomorphism from $G_o=(V,E,H^\star,\phi)$ to $G_o'=(V',E',H^{\star'},\phi)$ is an isomorphism between $G=(V,E,H^\star)$ and $G'=(V',E',H^{\star'})$ such that $\gamma(\phi)=\phi'$.

Further, in the case of weighted graphs, we endow a planted graph with a weight function. A planted network $N=(G,w)$ is a planted graph $G=(V,E,H^\star)$ together with a weight function $w:E\rightarrow \R_+$ that assigns weights to the edges. For the sake of brevity, we write $w(v_1,v_2)$ instead of $w(\{v_1,v_2\})$. 

We use $[n]$ to denote our vertex set, where $n$ is an even integer. 
We define a random function that assigns weights to the planted and unplanted edges of our realized graphs as follows: for each edge $e\in E$, $w_n(e)\sim \eta$. For an $n$-vertex graph, we denote this function by $w_n(.)$. 

Now, we define a metric on planted networks, or rather on the isomorphism classes. Two planted networks $(G,w)$ and $(G',w')$ are isomorphic if there is an isomorphism $\gamma$ between $G$ and $G'$ that preserves the length of the edges, i.e., if $w(v_1,v_2)=w'(\gamma(v_1),\gamma(v_2))$. A rooted planted network $N_o=(G_o,w)$ is a rooted planted graph $G_o$ with a weight function $w(.)$ and we define rooted isomorphism as before. Let $[N_o]$ denote the class of rooted planted networks that are isomorphic to $N_o$. Henceforth, we use $N_o$ to denote a typical member of $[N_o]$. 

Next, we define a distance function $d_w(v,v')$ as the shortest-path weighted distance between vertices with planted edges treated as having zero weight. That is,
\begin{align*}
    d_w(v,v'):=\inf_{\text{paths $p$ from $v$ to $v'$}}\sum_{e\in p} w(e).
\end{align*}
We do not treat planted edges as having weight $0$ but we assign a label $1$ to planted edges and $0$ otherwise and, in the distance function, force the isomorphism to map planted edges to each other.
For any vertex $v\in V$ and any $\rho \in \R_+$, we can consider the neighborhood $N_{\rho}(v)=\{v':d_w(v,v')\leq \rho\}$. A network is locally finite if $|N_{\rho}(v)|$ is finite for all $v$ and all $\rho$. 

Now, let $\mathcal{G}_*$ denote the set of all isomorphism classes $[N_o]$ where $N_o$ ranges over all connected locally finite rooted planted networks. There is a natural way to equip $\mathcal{G}_*$ with a metric. Consider a connected locally finite rooted planted network $N_o=(G_o,w)$. Now, for $\rho\in \R_+$, we can turn the neighborhood $N_{\rho}(\phi)$ into a rooted subgraph $(G_o)_\rho$. To be precise, $(G_o)_\rho=(V_\rho, E_\rho, H_\rho^{*},\phi)$ is given as follows: 
\begin{enumerate}
    \item Vertex set: $V_\rho=N_\rho(\phi)=\{v:d_w(v,\phi)\leq \rho\}$;
    \item Edge set: $(e\in E_\rho)$ if $e\in p$ for some path $p$ starting from $\phi$ such that $\sum_{e\in p}w(e)\leq \rho$.
    \item Planted matching: $H_{\rho}^\star=H^{\star}\cap E_\rho$
\end{enumerate}
Given this definition, for any $[N_o],[N_o']\in\mathcal{G}_*$,  a natural way to define a distance is 
\begin{align*}
    d([N_o],[N_o'])=\frac{1}{R+1}
\end{align*}
where $R$ is the largest $\rho$ at which the corresponding rooted subnetworks $((G_o)_\rho, w)$ and $((G_o')_\rho, w')$ cease to be approximately isomorphic in the following sense:
\begin{align}
    R=\sup\left\{\begin{aligned}
      \rho\geq 0: \text{there exists a rooted isomorphism $\gamma_{\rho}:(G_o)_\rho\rightarrow (G_o')_{\rho}$}\\
      \text{such that $\forall e\in E_{\rho}$, $|w(e)-w'(\gamma(e))|<1/\rho$}  
    \end{aligned}\right\} \label{eqn:localweakconvergence_appdx_1}
\end{align}

Using this distance, we say that a sequence $([N_{n,o}=(G_{n,o},w_n)])_{n=1}^{\infty}$ converges locally to $[N_{\infty,o}]$ and write $[N_{n,o}]\stackrel{\text{loc}}{\rightarrow }[N_{\infty,o}]$ if the following holds: for all $\rho\in\R_{\geq 0}$ such that $N_{\infty,o}$ does not have a  vertex at a distance exactly $\rho$ from the root $\phi$, there is a large positive integer $n_{\rho}$ such that for all $n>n_{\rho}$, there is a rooted isomorphism $\gamma_{n,\rho}:(G_{n,o})_{\rho}\rightarrow (G_{\infty,o})_{\rho}$ such that $w_{n}(\gamma_{n,\rho}^{-1}(e))\rightarrow w_{\infty}(e)$ for all $e\in E_{\rho}$. That is, as $n$ increases, $N_{n,o}$ becomes arbitrarily close to $N_{\infty,o}$ on arbitrarily large neighborhoods. 

Then, $d$ defines a metric on $\cal{G}_{*}$. Moreover, $\cal{G}_{*}$ equipped with this metric is a Polish space: a complete metric space that is separable. Hence, the usual tools of weak convergence are applicable here to study sequences of probability measures on $\cal{G}_{*}$. Define $\mathcal{P}(\cal{G}_*)$ as the set of all probability measures on $\cal{G}_{*}$ and endow this space with the topology of weak convergence: a sequence $\mu_{n}\in\mathcal{P}(\cal{G}_*)$ converges weakly to $\mu_{\infty}$, denoted by $\mu_n\rightarrow \mu_\infty$, if for any continuous function $f:\cal{G}_*\rightarrow \R$,
\begin{align*}
    \int_{\cal{G}_*}f\;d\mu_n \rightarrow \int_{\cal{G}_*}f\;d\mu_\infty .
\end{align*}
Since $\cal{G}_*$ is a Polish space, $\mathcal{P}(\cal{G}_{*})$ is a Polish space with the L\'{e}vy--Prokhorov metric. Also, Skorokhod's theorem implies that $\mu_n$ converges to $\mu_\infty$ weakly if and only if there are random variables $[N_{n,o}]$ and $[N_{\infty,o}]$ defined over the same probability space on $\cal{G}_*$ such that $[N_{n,o}]\sim \mu_n$, $[N_{\infty,o}]\sim \mu_{\infty}$ and $[N_{n,o}]\rightarrow [N_{\infty,o}]$ almost surely. 

This notion of convergence in $\mathcal{G}_*$ was first discussed by Aldous and Steele~\cite{aldous2004objective} and is called local weak convergence to emphasize the fact that this notion of convergence informs us about the local (in the defined metric) properties of the measure around the root. We will use this framework to study the behavior of the minimum weight perfect matching estimator in a local neighborhood around the root. This technique has been applied to a wide variety of random combinatorial optimization problems (e.g.,~\cite{aldous2004objective}). 

In order to apply this machinery to random finite planted networks, consider a finite planted network $N=(G,w)$. For a vertex $v\in V$, let $N_o(v)$ denote the planted network rooted at $v$ consisting of $v$'s connected component. Then we can define a measure $U(N)\in \mathcal{P}(\cal{G}_*)$ as follows: 
\begin{align*}
    U(N)&=\frac{1}{|V|}\sum_{v\in V}\delta_{[N_o(v)]}
\end{align*}
where $\delta_{[N_o(v)]}$ is a Dirac measure that assigns $1$ to $[N_o(v)]\in\cal{G}_*$ and $0$ to any other member of $\cal{G}_*$. In other words, $U(N)$ is the law of $[N_o(\phi)]$ where $\phi$ is picked uniformly at random from $V$. Now, to study the local behavior of a sequence of finite networks $(N_n)_n$, the objective method suggests studying the weak limit of the sequence of measures $(U(N_n))_n$.

\begin{definition}[Random Weak Limit]
A sequence of finite planted networks $(N_n)_{n=1}^{\infty}$ has a random weak limit $\mu\in\mathcal{P}(\cal{G}_*)$  if $U(N_n)\overset{w}{\rightarrow} \mu$.  
\end{definition}

If $N_n$ is a random planted network, we replace $U(N_n)$ in the above definition with $\E[U(N_n)]$, where the expectation is taken w.r.t. the randomness of $N$. For us, we have three sources of randomness:
\begin{enumerate}
    \item First, the Erd\H{o}s--R\'enyi random graph;
    \item The uniformly chosen random perfect matching;
    \item The weights of the observed edges, chosen independently from $\eta\sim \Exp(1)$. 
\end{enumerate}
Since all vertices are symmetric in our case (in other words, all of these sources of randomness are vertex-transitive), it is enough to observe $\E[N_n(v)]$ for any vertex $v$. 

We now introduce the notions of unimodularity of measures and involution invariance. Not all probability measures $\mu\in\mathcal{P}(\cal{G}_*)$ can be weak limits. The uniform rooting in the measure associated with networks implies a modest symmetry property of the asymptotic measure. One necessary condition for a probability measure to be a random weak limit is called unimodularity~\cite{aldous2016processes}.

To define unimodularity, let $\mathcal{G}_{**}$ denote the set of all isomorphism classes $[N_{oo}]$ where $N_{oo}$ ranges over all connected locally finite doubly-rooted planted networks - that is, networks with an ordered pair of distinguished vertices. We define $\mathcal{G}_{**}$ as the set of equivalence classes under isomorphisms that preserve both roots and equip it with a metric analogous to \eqref{eqn:localweakconvergence_appdx_1} to make it complete and separable. A continuous function $f([N_{oo}](\phi, v))$ is then one which we can approximate arbitrarily well by looking at neighborhoods of increasing size that contain both $\phi$ and $v$. Then, we can define unimodularity as follows:
 
\begin{definition}[Unimodularity]
A probability measure $\mu\in\mathcal{P}(\mathcal{G}_*)$ is unimodular if for all Borel functions $f:\mathcal{G}_{**}\rightarrow \R_+$,
\begin{align}
    \int_{\mathcal{G}_*}\sum_{v\in V}f([N_{oo}(\phi, v)])d\mu ([N_{o}(\phi)])&=\int_{\mathcal{G}_*}\sum_{v\in V}f([N_{oo}(v,\phi)])d\mu ([N_{o}(\phi)]) \label{eqn:unimodular_appdx_1}
\end{align}
\end{definition}
In other words, the expectation over $\mu$ of the sum (either finite or $+\infty$) over all $v$ of $f([N_{oo}(\phi, v)])$ remains the same if we swap $\phi$ and $v$. Since in a connected graph we can swap any vertex $v$ with $\phi$ by a sequence of swaps between $\phi$ and its neighbors, each of which moves $v$ closer to the root, this definition is equivalent to one where we restrict $f$ to Borel functions supported on pairs of adjacent vertices. 
\begin{lemma}[Involution Invariance]
 A probability measure $\mu\in\mathcal{P}(\mathcal{G}_*)$ is unimodular if and only if \eqref{eqn:unimodular_appdx_1} holds for all Borel functions $f:\mathcal{G}_{**}\rightarrow \R_+$ such that $f([N_{oo}(\phi,v)])=0$ unless $v\in N(\phi)$ $(\{\phi,v\}\in E)$.    
\end{lemma}

Aldous in \cite{aldous2004objective} uses another characterization of involution invariance. Given a probability measure $\mu\in\mathcal{P}(\mathcal{G}_*)$, define a measure $
\tilde{\mu}$ on $\mathcal{G}_{**}$ as the product measure of $\mu$ and the counting measure on the neighbors of the root, i.e., 
\begin{align}
\tilde{\mu}(\cdot)=\int_{\mathcal{G}_*} \sum_{v:\{\phi,v\}\in E}\mathds{1}([N_{oo}(\phi,v)]\in \cdot )d\mu([N_o(\phi)]), 
\end{align}
where $\mathds{1}(\cdot)$ is the indicator function. Like $\mu$, $\tilde{\mu}$ is a $\sigma$-finite measure. Throughout the following sections, we use the tilde to distinguish a measure associated with doubly-rooted planted networks from the corresponding measure associated with singly rooted ones. 

Then Aldous' definition of involution invariance in \cite{aldous2004objective} is as follows:
\begin{definition}[Involution Invariance]
    A probability measure $\mu\in\mathcal{P}(\mathcal{G}_*)$ is said to be involution invariant if the induced measure $\tilde{\mu}$ on $\mathcal{G}_{**}$ is invariant under the involution map $\imath:\mathcal{G}_{**}\rightarrow \mathcal{G}_{**}$, i.e., 
    \begin{align}
        \tilde{\mu}(A)=\tilde{\mu}(\imath^{-1}(A)) \;\;\text{for all Borel sets $A\subseteq \mathcal{G}_{**}$,}
    \end{align}
    where $\imath ([N_{oo}(\phi, v)])=[N_{oo}(v,\phi)]$.
\end{definition}
\subsection{Local Weak Convergence of Finite Graph Models}
To show local weak convergence, we follow the steps in Appendix $E$ of Moharrami, Moore, and Xu~\cite{MoharramiMooreXu2025}. The idea is to define an exploration process from the random root of the finite graph as follows: For any positive integer $m$, starting from the root $\phi$, reveal at most $m$ of its closest unplanted neighbors according to our shortest-path metric along with its planted neighbors. These neighbors are then referred to as ``explored''. Further, for any explored vertex $v$ with generation $m'\leq m-1$, again reveal at most $m$ of its closest unplanted unexplored neighbors according to our shortest-path metric along with its unexplored planted neighbors. Then, we define a Poisson Weighted Infinite tree (rooted) based on the planted structure and carry out a similar exploration process for it.

The next step is to show an approximate (weight-wise) edge-preserving  isomorphism between the above two rooted subgraphs for any $m$ to establish that the PPIT is the local weak limit of the random rooted graph $G_n$. To establish such an isomorphism between finite explored neighborhoods, we need to show that short cycles (in terms of the number of edges) vanish from finite neighborhoods as $n\rightarrow \infty$ with probability going to $1$ and the descendant distribution in the finite graph case converges to the descendant distribution on the PPIT. We will establish these claims for both the planted models between $(G_n,w_n)$ and $(G_{\infty},w_{\infty})$.

We will establish the following for both our planted graph families: For a fixed vertex $v$ as the root in $G_n$, we will show that its local distribution converges to the appropriate random infinite tree $T_{\infty}$ locally. More specifically, for  $r\leq C\log n$ (for $C$ that may depend on $c$), $\p[(G_{n,r},v,H_{n,r}^\star)=\Phi(T_{\infty,r},\phi,H_{\infty,r}^\star)]\geq 1-n^{-\Omega(1)}$, where $(G_{n,r},v,H_{n,r}^\star)$ represents the $r$-local neighborhood of the vertex $v$ in the finite random graph $G_n$ and similarly, $T_{\infty,r}(\phi)$ represents the $r$-local neighborhood of the root $\phi$ in the infinite tree $T_{\infty}$. The map $\Phi$ represents an isomorphism between their local neighborhoods that maps one root to the other. Once we have that, the extension to the weighted case is trivial since the weights can be perfectly coupled as they are i.i.d. for each edge $e$ from some fixed distribution $\eta$.

\subsection{Local Weak Limit in the Planted Spanning Tree Case}
\label{appendix-sub:plantedst}
Recall the definition of $T_{\infty}^{ST}$ from \cref{sec:planted_ST_Bern_0thlocal} here: There are two types of vertices, unplanted and planted, determining their descendant distributions. The root has $k\sim \poi(c)$ unplanted children $(1,...,k)$
Further, it has $l\sim \poi(1)$ planted children  $(\tilde{1},...,\tilde{l})$ and a designated planted child $\tilde{0}$. We notate vertices by appending the label of the vertex to the notation of the parent, encoding a path from the root to the vertex. All of the edges  have weights drawn from some continuous distribution $\eta$ independently at random. Now, the descendant distributions of these child nodes depend on their type: The $\tilde{0}$ child, along with the unplanted children, has the same descendant distribution as the root; the other children have the same descendant distribution as the root but do not spawn a designated $\tilde{0}$ child.

Then, the proof follows
 the steps in \cite{MoharramiMooreXu2025} Section $E$ to establish the local weak convergence claim. That claim automatically implies that the local limit of $(G_n,w_n,\phi,H_n^*)$ in the planted spanning tree model  is $(T_{\infty}^{ST},w_{\infty},\phi,H_{\infty}^*)$ in the weighted shortest path metric on the space of locally rooted finite graphs since every edge $e$ is such that $w_n(e)$ can be perfectly coupled with $w_{\infty}(\Phi(e))$ for some isomorphism $\Phi$. The same claim applies to the planted matching case.  We state the necessary lemmas for our case.

\begin{lemma}
\label{appendix_lem:STLWC}
There exists a root-preserving isomorphism $\Phi$ between edges in $G_{n,r}$ and $T_{\infty,r}^{ST}$ with a planted spanning tree such that for any $r\leq C\log n$ (where $C$ is some function of $c$),
\begin{align}
    \p[(G_{n,r},v,H_{n,r}^*)\neq \Phi(T_{\infty,r}^{ST},\phi,H_{\infty,r}^*) ]\leq O(\frac{1}{n^{\Omega_c(1)}}) 
\end{align}
where for a planted edge $e\in H_n^
\star$, $\Phi(e)=e'$ for some planted edge $e'\in H_{\infty}^*$ and $\Phi(v)=\phi$. That is, we ensure a bijection between planted edges in both graphs locally.  
\end{lemma}

\subsection{Local Weak Limit of the Planted Matching Case}
\label{appendix-sub:plantedpm}
Recall the definition of $T_{\infty}^{PM}$ from \cref{sec:planted_PM_Bern_0thlocal}: The root $\phi$ has $k$ unplanted children $(1,\dots,  k)$,  where $k\sim \poi(c)$, and one planted child denoted by $0$. Further, every unplanted child has the same descendant distribution as the root, but planted children do not spawn any planted children. The proof is essentially similar to the proof in \cite{moharrami2021planted}.
\begin{lemma}
\label{appendix_lem:PMLWC}
There exists a root-preserving isomorphism $\Phi$ between edges in $G_{n,r}$ and $T_{\infty,r}^{PM}$ with a planted perfect matching such that for any $r\leq C\log n$ (where $C$ is some function of $c$),
\begin{align}
    \p[(G_{n,r},v,H_{n,r}^*)\neq \Phi(T_{\infty,r}^{PM},\phi,H_{\infty,r}^*) ]\leq \frac{1}{n^{\Omega_c(1)}} 
\end{align}
where for a planted edge $e\in H_n^\star$, $\Phi(e)=e'$ for some planted edge $e'\in H_{\infty}^*$ and $\Phi(v)=\phi$. That is, we have a bijection between planted edges in both rooted graphs locally.  
\end{lemma}

\section{The Optimal Involution-Invariant Matching on the PPIT}
\label{appendix:optimal_invo_invar_matching}
In this section, we define the optimal involution invariant random matching $H_{\infty,\opt}^{PM}$ on the planted PPIT $T_{\infty}^{PM}$. More precisely, we show the construction of the joint distribution $(w_{\infty}, H_{\infty,\opt}^{PM})$ in terms of a message-passing algorithm and prove that the matching is optimal and unique. We follow the exposition in Section $E$ of \cite{moharrami2021planted}.

There are several challenges in defining this, but Aldous in~\cite{Aldous2001} showed precisely how to define a minimum weight random matching even though the weight itself should be infinity. This is done by measuring the cost per vertex of the matching edge and choosing that (random) matching that assigns the edge of smallest weight in expectation to the root. That is, we consider $\E[w_{\infty}(\phi, H_{\infty}^{'}(\phi))]$ for an infinite matching $H_{\infty}^{'}(\phi)$ and show that $H_{\infty,\opt}^{PM}$ minimizes this weight. 

Now, since $\mu_n$  is involution invariant and involution invariance is preserved under weak limits, we need to restrict our search for a minimum matching to involution invariant matchings. This restriction is crucial. To show why this is crucial, consider an alternate matching $H_{\infty}^{'}$ on $T_{\infty}^{PM}$ where we match the root to the child joined to it by its minimum weight edge. Further, in a BFS fashion, keep on assigning vertices to their lowest weight available children. Now, observe that 
\begin{align*}
    \E[w_{\infty}(\phi, H_{\infty}^{'}(\phi))]&= \sum_{k= 0}^{\infty}\p[deg(\phi)=k+1]\cdot \E[\min_{0\leq i\leq k}\eta_{\phi, i}]\\
               &=\sum_{k\geq 0}e^{-c}\frac{c^k}{k!}\cdot \E[\eta_{\min}\sim \Exp(k+1)]\\
               &=\frac{1}{c}\sum_{k\geq 0}e^{-c}\frac{c^{k+1}}{(k+1)!}\\
               &=\frac{1}{c}(1-e^{-c})
\end{align*}
where we observe that $\phi$ has degree $k+1$ if and only if it has $k$ unplanted children. Further, in that case, since every edge weight follows an $\Exp(1)$ distribution, their minimum also follows an $\Exp(k+1)$ distribution in the case where the total degree was $k+1$ and the mean of $\Exp(k+1)$ is ${1}/({k+1})$. It can be verified that 
\begin{align*}
    \E[w_{\infty}(\phi, H_{\infty}^{'}(\phi))]< \E[w_{\infty}(\phi, H_{\infty,\opt}^{PM}(\phi))]
\end{align*}
But as Aldous points out~\cite{Aldous2001}, this matching is not involution invariant. To see this, consider the event that $\phi$ is matched to a certain child $v$ and that $v$ has another child $u$ so that $w_{\infty}(\phi, v)<w_{\infty}(v,u)$. This event happens with non-zero probability, but if the matching were involution invariant, from the perspective of $v$, it should have been matched to $u$.  Thus, we now restrict our attention to matchings that are involution invariant. 

Before proceeding, let $\mathcal{M}[N]$ denote the set of all matchings on $N$. A random matching $(w,\mathcal{M})$ on $N$ is a joint distribution of edge weights and matchings. In this definition, consider non-edges to have a weight of $\infty$ by default and the convention we follow is that $\min\{\emptyset\}=\infty$. Unlike in the case of \cite{moharrami2021planted}, the messages in our case can take the value of $\pm \infty$. A random matching can be thought of as a function $\R^E_+\rightarrow \mathcal{M}[N]$, assigning a random matching having conditioned on the weights on the edges. A certain matching $\mathcal{M}'_{\infty}$ may have additional randomness after conditioning on $w_{\infty}$, but we will show that $H_{\infty,\opt}^{PM}$ does not and is, in other words, uniquely determined by the weights of the edges. 

\subsection{Message-Passing Algorithm}
We start by describing a message-passing algorithm on the PPIT that we will use to define $H_{\infty,\opt}^{PM}$. We will restate this construction here and prove the relevant existence properties. 

If $(w_\infty, H_{\infty}^{PM})$ is involution invariant, then $\E[w_\infty (v,H_{\infty}^{PM}(v))]$ is independent of the choice of $v\in V_{\infty}$. Hence, to provide intuition for the message-passing algorithm, we need to pretend that the weight of $H_{\infty,\opt}^{PM}$ is finite and then minimize it recursively using the minimum weight matchings defined just in the subtrees of the children of $\phi$.

Hence, for a vertex $v\in V_{\infty}$, let $T_{\infty}^{PM}(v)$ denote the subtree consisting of $v$ and all its descendants in $T_{\infty}^{PM}$. Let $w_{\infty}(T_{\infty}^{PM}(v))$ denote the pretend cost of the minimum weight matching. Then in this heuristic we consider $w_{\infty}(T_{\infty}(v)\setminus \{v\})$ to be the cost of the minimum weight matching (it can be a near-perfect matching) on the infinite tree $T_{\infty}^{PM}$ but without $v$ being matched. Then, define
\begin{align*}
    X_v:=w_{\infty}(T_{\infty}^{PM}(v))-w_{\infty}(T_{\infty}^{PM}(v)\setminus \{v\}),
\end{align*}
where $X_v$ denotes the cost of matching $v$ with one of its children as opposed to leaving it unmatched. This would be a difference between two infinite quantities, but we will nonetheless show that it is okay to define it this way. Even though we have seen the corresponding RDE earlier, we will define it this way for now. Suppose that in a realization of $H_{\infty,\opt}^{PM}$ the root $\phi$ is matched to its child denoted by $i$. Then, we have the following
\begin{align*}
  w_{\infty}(T_{\infty}^{PM}(\phi))&= w_{\infty}(\phi,i)+  w_{\infty}(T_{\infty}^{PM}(i)\setminus \{i\})+\sum_{j\neq i}w_{\infty}(T_{\infty}^{PM}(j))\\
      &=w_{\infty}(\phi,i) -X_i
\end{align*}
This means in the minimum weight perfect matching $H_{\infty,\opt}^{PM}$ on $T_{\infty}^{PM}$ we want an $i$ that minimizes the cost above. That is, we can now write the following equation for $H_{\infty,\opt}^{PM}$:
\begin{align*}
  X_\phi&=\min_{i} w_{\infty}(\phi,i) -X_i,
\end{align*}
Note that we have said nothing about the distributional relation between $X_{\phi}$ and $X_j$s for the children $j$ of $\phi$.
But a node $u$ in $T_{\infty}^{PM}$ may have $0$ children since its parent is connected to it via the planted edge adjacent to it. In this case, we assign $X_{u}=+\infty$. The rationale for this is as follows: Consider its parent $v$ which is connected to it via a planted edge. The minimization above forces $v$ to be matched to $u$ in $H_{\infty,\opt}^{PM}$ as $X_v=-\infty$ as $X_u=+\infty$ makes $w_{\infty}(v,u)-X_{u}=-\infty$ almost surely. Hence, for the final distributional equations we have to account for the possibility that $X_v$ depends on the type of vertex $v$ - whether it has a planted edge in its subtree or not. This matters since the corresponding descendant distribution in $T_v$ changes based on the type. Hence, if $v$ has a planted edge in its subtree (like $\phi$), we say that $X_v\overset{d}{=}X$ and $X_v\overset{d}{=}Y$ otherwise. Hence, 
   \begin{align*}
X_\phi&\overset{d}{=}\min\{\eta-X_{0},\min_{j\neq 0}\{\eta_{\{\phi,j\}}-X_{j},\infty\}\}, 
\end{align*} 
where $j$ is drawn from a $\poi(c)$ distribution and $0$ denotes the planted child for which we can write a similar equation. That is, an equation similar to the one above can be written for $X_0$ (except that it has no planted child). Based on this, we have the following recursive distributional equation:
\begin{align}
X&\overset{d}{=}\min\{\eta_0-Y_1,\min_{i\sim \text{Poi}(c),j\leq i}\{\eta_j-X_j,\infty\}\}\overset{d}{=}\min\{\eta-Y_1,Y_2\} \label{eqn_appdx_fp_1}\\
Y&\overset{d}{=}\min_{i\sim \text{Poi}(c),j\leq i}\{\eta_j-X_j,\infty\}  \label{eqn_appdx_fp_2}
\end{align}
 where the $\eta_j$s are independent of each other for different indices $j$ and the same goes for $X_a$s and $Y_b$s for distinct $a,b$. As it turns out, the system for $(X,Y)$ has a unique solution on the extended real line $[-\infty,\infty]^2$. 

\subsection{Construction of \texorpdfstring{$H_{\infty,\opt}^{PM}$}{H\string_(∞,opt)\string^PM}}
The construction is similar to the construction for the unplanted model~\cite{Aldous2001} and the more recent work on the planted model with exponential weights~\cite{moharrami2021planted}. We will use the random variable pair $(X^*,Y^*)$, the uniquely defined solution to \eqref{eqn_appdx_fp_1}, \eqref{eqn_appdx_fp_2}, to construct the random infinite minimum weight matching $H_{\infty,\opt}^{PM}$ on $T_{\infty}^{PM}$.  

Define the set of directed edges $\overleftrightarrow{E}_{\infty}=\overrightarrow{E}_{\infty}\cup \overleftarrow{E}_{\infty}$ of $T_{\infty}^{PM}$ by assigning two directions to each edge $e\in E_{\infty}$: for an edge $e=\{i,ij\}$ let $\overrightarrow{e}=(i,ij)\in \overrightarrow{E}_{\infty}$ denote the directed edge downward, i.e., away from the root and let $\overleftarrow{e}=(ij, i)\in \overleftarrow{E}_{\infty}$ denote the edge directed upward toward the root. We use $\overleftrightarrow{e}$ to denote a typical member of $\overleftrightarrow{E}_{\infty}$. We extend the edge weights to $\overleftrightarrow{E}_{\infty}$ as $w_{\infty}(\overleftrightarrow{e})=w_{\infty}(\overleftarrow{e})=w_{\infty}(\overrightarrow{e})$. 

The following lemma shows how to define ``costs'' or messages on $\overleftrightarrow{E}_{\infty}$.

\begin{lemma}
\label{lem:inf_match_construction_1}
Let $(X^{*},Y^*)$ be a solution of the system of recursive distributional equations \eqref{eqn_appdx_fp_1}, \eqref{eqn_appdx_fp_2}. Jointly with the edge weights $w_{\infty}$, we can construct a random function $X:\overleftrightarrow{E}_{\infty}\rightarrow \R\cup \{-\infty,+\infty\}$ such that the following holds:
\begin{enumerate}
    \item For every edge $(u,v)\in \overleftrightarrow{E}_{\infty}$ we have 
    \begin{align}
        X(u,v)=\min_{(v,w)\in E_{\infty}, w\neq u} (w_{\infty}(v,w)-X(v,w)). \label{eqn_appdx_optPM_inft_3}
    \end{align}
    with the convention that $\min \{\emptyset\}=\infty$
    \item For every planted edge $e\in H_{\infty}^*$, $X(\overrightarrow{e})$ and $X(\overleftarrow{e})$ each have the same distribution as $Y^*$;
    \item For every unplanted edge $e\notin H_{\infty}^*$, $X(\overrightarrow{e})$ and $X(\overleftarrow{e})$ each have the same distribution as $X^*$;
    \item For every edge $e\in E_{\infty}$, $X(\overrightarrow{e})$ and $X(\overleftarrow{e})$ are independent. 
\end{enumerate}
\end{lemma}
\begin{proof}
The proof follows by simulating fresh independent $X$ random variables at depth $h$ for each of the edges at that depth and doing an upward sweep to find the functions $X(\overrightarrow{e})$ for $e$ at depth $<h$. We then do the downward sweep to find the $X(\overleftarrow{e})$ for $e$ at depth $<h$ that points in the direction of the root. Hence, the marginals restricted to depth $h-1$ for any $h>0$ obey the conditions of the lemma. By the Kolmogorov consistency theorem, there exists a collection of random variables $\mathcal{X}_{\infty}$ that satisfies the above $4$ conditions such that the marginal distribution restricted to depth $h$ is the same as $\mathcal{X}_h$.
\end{proof}

Based on the above, we have the following corollary:
\begin{corollary}
\label{cor:inf_match_construction_1}
Consider the collection of random variables $\mathcal{X}_{\infty}$ given in \cref{lem:inf_match_construction_1}. 
\begin{enumerate}
    \item Let $e=\{\phi, 0\}$ denote the planted edge incident to the root. Then $X(\overrightarrow{e})$ and $X(\overleftarrow{e})$ are independent and identically distributed as $X^*$, and are independent of $w_{\infty}(e)$.
    \item Suppose we condition on an unplanted edge $e=\{\phi, i\}$ having weight $w_\infty(e)=y$. Then $X(\overrightarrow{e})$ and $X(\overleftarrow{e})$ are independent and identically distributed as $Y^*$, and are independent of $w_{\infty}(e)$.
\end{enumerate}
\end{corollary}
\begin{proof}
 The proof follows immediately from the construction mentioned above.
\end{proof}

The next task is to transform the above construction into a valid random matching $(w_{\infty},H_{\infty,\opt}^{PM})$  on the infinite tree $T_{\infty}^{PM}$ that is also perfect. We give two seemingly different constructions and then show that they are equivalent. Hence, for any vertex $v$, we want to define a function of the $\mathcal{X}_{\infty}$ so that we can determine its neighbor that minimizes the overall cost of matching a particular edge $\{v,w\}$ with $v$.   Hence, we define 
\begin{align}
    H_{\infty,\opt}^{PM}(v)=\argmin_{\{v,w\}\in E_{\infty}} (w_{\infty}(v,w)-X(v,w)) \label{eqn_appdx_constructionPM_inft_1} 
\end{align}
Since it was proved that $w_{\infty}(v,w)$ is independent of $X(v,w)$, we get that there is a unique minimizer for the assignment above almost surely. As described previously, the assignment accounts for the weight of the edge $\{v,w\}$ and in turn, we get back the cost of matching $w$ with one of its other neighbors. 

For the other construction, one can proceed by defining a mark function on $E_{\infty}$ where intuitively, we mark an edge $e=\{v,w\}$ to be $1$ if and only if the cost of including that edge is strictly less than the cost of matching $v$ to its best neighbor excluding $w$ plus the cost of  matching $w$ to its best neighbor excluding $v$. This is captured by the following function:
\begin{align}
    H_{\infty,\opt}^{PM}(e)=\begin{cases}
        1 \;\;\; \text{if } w_{\infty}(e)<X(\overleftarrow{e})+X(\overrightarrow{e})\\
        0 \;\;\; \text{otherwise}
    \end{cases}
\end{align}
Now, it is not clear whether each of these functions results in a perfect matching. The following lemma answers the question in the affirmative:
\begin{lemma}
The following conditions are equivalent for vertices of $T_{\infty}^{PM}$ (similar to \cite{moharrami2021planted} Lemma $14$):
    \begin{enumerate}
        \item $u=\argmin_{\{v,w\}\in E_{\infty}} (w_{\infty}(v,w)-X(v,w))$
        \item $v=\argmin_{\{u,w\}\in E_{\infty}} (w_{\infty}(u,w)-X(u,w))$
        \item $w_{\infty}(e)<X(\overleftarrow{e})+X(\overrightarrow{e})$ for $e=\{u,v\}$. 
    \end{enumerate}
\end{lemma}

Given the symmetric dependence of $H_{\infty,\opt}^{PM}(e)$ on the values of $X(\overrightarrow{e})$ and $X(\overleftarrow{e})$, it is intuitive that the random matching $(w_{\infty},H_{\infty,\opt}^{PM})$ is involution invariant and the proof is very similar to the proof in \cite{moharrami2021planted}.

\begin{claim}
The random matching $(w_{\infty},H_{\infty,\opt}^{PM})$ is involution invariant.
\end{claim}

\section{Optimality of \texorpdfstring{$H_{\infty,\opt}^{PM}$}{H\string_(∞,opt)\string^PM}}

Now that we have shown a rigorous construction of the random  matching $H_{\infty,\opt}^{PM}$, it is time to show that it is the minimum involution invariant random matching. We present here the proof following the steps in \cite{moharrami2021planted}.

As a first step, we are going to prove that $(w_{\infty},H_{\infty,\opt}^{PM})$ is a minimum involution invariant matching: that is, it achieves the minimum expected cost at the root. The proof proceeds as follows:

\begin{lemma}
\label{lem:appendix_inequality_optpm}
Let $(w_{\infty}, H_{\infty,\opt}')$ be an involution invariant random matching on the PPIT. Then 
\begin{align}
    \E[w_{\infty}(\phi,H_{\infty,\opt}'(\phi) )]\geq  \E[w_{\infty}(\phi,H_{\infty,\opt}^{PM}(\phi) )] 
\end{align}
\end{lemma}
\begin{proof}
 Note that in addition to depending on the edge weights $w_{\infty}$, $H_{\infty,\opt}^{'PM}$ might also have additional randomness. However, we can always couple $(w_{\infty}, H_{\infty,\opt}')$ and    $(w_{\infty}, H_{\infty,\opt})$ so that if we condition on $w_{\infty}(\cdot)$, then $H_{\infty,\opt}^{PM}$ and $H_{\infty,\opt}^{'}$ are independent. Let $A$ be the event that $H_{\infty,\opt}^{PM}\neq H_{\infty,\opt}^{'}$. Assume without loss of generality that $\p[A]>0$.

 Conditioned on $A$, there is a doubly infinite alternating path that passes through the root $\phi$, alternating between edges in $H_{\infty,\opt}'$ and $H_{\infty,\opt}^{PM}$. We claim that for such an event to happen, all the message values $X(u,w)$ are finite since otherwise, the path has to be finite by definition of the message-passing construction in \cref{appendix:optimal_invo_invar_matching}. Hence, we have the following claim: 

 \begin{claim}
 \label{appendix_claim:infexclusion}
 There is a doubly infinite alternating path that is the symmetric difference of $H_{\infty,\opt}'$ and $H_{\infty,\opt}^{PM}$ on $T_{\infty}^{PM}$ passing through $\phi$ iff $X_{w,u}$ for any edge $\{w,u\}$ in this path is finite. 
 \end{claim}
 Alternatively, one can view this by observing that any perfect matching $H_\infty'$ on $T_{\infty}^{PM}$ has to include edges \{u,w\} such that $X({u,w})=+\infty$ and exclude edges \{u,w\} such that $X({u,w})=-\infty$. That is to say, there is a doubly infinite sequence of distinct vertices $\cdots, v_{-2},v_{-1},v_0,v_1,v_2,\cdots$ where $v_0=\phi$, $v_1=H_{\infty,\opt}^{PM}(\phi)$ and $v_{-1}=H_{\infty,\opt}'(\phi)$, and where for all even integers $m$ we have that $H_{\infty,\opt}^{PM}(v_m)=v_{m+1}$ and $H_{\infty,\opt}'(v_m)=v_{m-1}$.

 By construction of $H_{\infty,\opt}^{PM}$, we know that $v_1$ achieves the minimum in \eqref{eqn_appdx_constructionPM_inft_1}:
 \begin{align}
     w_{\infty}(v_0,v_1)-X(v_0,v_1) &=\min_{w:\{v,w\}\in E_{\infty}}w_{\infty}(v_0,w)-X(v_0,w)\label{eqn_appdx_optPM_inft_1} 
 \end{align}

We also have the message-passing equation for $v_{-1}$ where we have that 
\begin{align}
     X(v_{-1},v_0)=\min_{w:\{v_0,w\}\in E_{\infty}, w\neq v_{-1}}(w_{\infty}(v_{0},w)-X(v_{0},w)) \label{eqn_appdx_optPM_infT_1}
 \end{align}
The right-hand sides of \eqref{eqn_appdx_optPM_inft_1}, \eqref{eqn_appdx_optPM_infT_1} are the same and excluding $v_{-1}$ makes no difference. Hence, we have that
\begin{align}
    w_{\infty}(v_0,v_1)=X(v_0,v_1)+X(v_{-1},v_0) \label{eqn_appdx_optPM_weight_identity}
\end{align}
On the other hand, \eqref{eqn_appdx_optPM_inft_3} tells us that $X(u,v)\leq w_{\infty}(v,w)-X(v,w)$ for any $u,v,w$ where $u$ and $w$ are distinct neighbors of $v$. Hence,
\begin{align}
    X(v_1,v_0)\leq w_{\infty}(v_0,v_{-1})-X(v_0,v_{-1}) \label{eqn_appdx_optPM_infS_1}
\end{align}
Now, we have that 
\begin{align}
    \E[w_{\infty}(\phi,H_{\infty,\opt}'(\phi))-w_{\infty}(\phi,H_{\infty,\opt}^{PM}(\phi))] &= \E[(w_{\infty}(v_0,v_{-1})-w_{\infty}(v_0,v_1))\mathds{1}_A]\notag\\
             &= \E[(w_{\infty}(v_0,v_{-1})-X({v_0,v_1})-X(v_{-1},v_0))\mathds{1}_A]\label{eqn_appdx_optPM_infS_2}
\end{align}
Now, using involution invariance of both $H_{\infty,\opt}'$ and $H_{\infty,\opt}^{PM}$, we want to claim that 
\begin{align}
\E[X({v_0,v_1})\mathds{1}_A]=\E[X({v_1,v_0})\mathds{1}_A]
\end{align}
and 
\begin{align}
\E[X({v_{-1},v_0})\mathds{1}_A]=\E[X({v_0,v_{-1}})\mathds{1}_A]
\end{align}
This works out since swapping $v_0$ for $v_1$ (or $v_{-1}$) still ensures that the event $A$ happens, which was the event that $H_{\infty,\opt}'$ and $H_{\infty,\opt}^{PM}$ differed at the root. Hence, using the previous two equalities gives us that 
\begin{align}
    \E[w_{\infty}(\phi,H_{\infty,\opt}'(\phi))-w_{\infty}(\phi,H_{\infty,\opt}^{PM}(\phi))] 
             &= \E[(w_{\infty}(v_0,v_{-1})-X({v_0,v_1})-X(v_{-1},v_0))\mathds{1}_A] \notag\\
             &=\E[(w_{\infty}(v_0,v_{-1})-X({v_1,v_0})-X(v_{0},v_{-1}))\mathds{1}_A] \notag\\
             &\geq 0,      
\end{align}
where the last inequality follows from \eqref{eqn_appdx_optPM_infS_1}.
\end{proof}
Now, even with the above claim, it is not a priori clear that there cannot exist another matching $(w_{\infty},H_{\infty,\opt}')$ such that its cost at the root is the same as the cost of $(w_{\infty},H_{\infty,\opt}^{PM})$. Now, it is important to have a unique matching with a minimum weight at the root since we are worried about the overlap at the root with the planted edge. It would be a problem to then determine the limit of the minimum weight perfect matching on $G_n$. 

Hence, we now state the relevant claim from \cite{moharrami2021planted} and \cite{Aldous2001}, whose proof is essentially the same as in those works:

\begin{claim}
\label{claim:appendix_strict_inequality_optpm}
    Let $(w_{\infty},H_{\infty,\opt}')$ be an involution invariant random matching on the planted PPIT. If $\p[H_{\infty,\opt}'(\phi)\neq H_{\infty,\opt}^{PM}(\phi)]>0$, then $\E[w_{\infty}(\phi,H_{\infty,\opt}'(\phi) )]>  \E[w_{\infty}(\phi,H_{\infty,\opt}^{PM}(\phi) )]$.
\end{claim}

An important corollary of the above is the following:

\begin{corollary}
\label{corollary:minPMmeasurable}
 $(w_{\infty},H_{\infty,\opt}^{PM})$ is a deterministic function of the weights $w_{\infty}$. That is, $H_{\infty,\opt}^{PM}$ is a measurable function of the sigma-algebra generated by $w_{\infty}$. 
\end{corollary}

\section{Convergence of the Minimum-Weight Matching on \texorpdfstring{$G_n$}{G\string_n} to \texorpdfstring{$H_{\infty,\opt}^{PM}$}{H\string_(∞,opt)\string^PM}}
At this point, we have constructed $(w_{\infty},H_{\infty,\opt}^{PM})$ and shown that it is the unique involution invariant matching on the planted PPIT that minimizes the weight at the root. It is finally time to show that the minimum weight matching $(w_n,H_{n,\opt}^{PM})$ on $G_n$ in the planted model converges locally weakly to $(w_{\infty},H_{\infty,\opt}^{PM})$. This implies that the joint distribution of weights for these two objects becomes approximately the same locally as $n\rightarrow \infty$. This also implies that the joint distribution of the planted edges in $H_{n,\opt}^{PM}$ converges in a local weak sense to the joint distribution of $H_{\infty,\opt}^{PM}$. In particular, we get that their overlaps converge for the planted edge. 

To make this more precise and to use the framework of local convergence to study the behavior of the minimum weight matching estimator, we append $\{0,1\}$ to the edges of planted networks in $\mathcal{G}_*$. In a slight abuse of terminology, we add a  {\text{hat}
}-$\hat{.}$ and also call $\hat{N}=(G,w,H)$ a planted network where $w$ is the weight function and $H:E\rightarrow \{0,1\}$ is a mark function (which may or may not define a matching). This lets us discuss the joint distribution of edge weights, the planted matching, and the minimum matching of vertex neighborhoods in either model. 

In particular, let $\hat{\mu_n}$ be this distribution in the vicinity of a uniformly random vertex in the finite model, i.e., $\hat{\mu}_n=\E[U(\hat{N}_n)]$ is the law of $[\hat{N_{n,o}}(1)]$ where $\hat{N}_n=(G_n,w_n,H_{n,\opt}^{PM})$, 
and let $\hat{\mu_{\infty}}$ be the analogous distribution at the root of the planted PPIT. Hence, $\hat{\mu}_{\infty}$ is the law of $[\hat{N_{\infty,o}}]$ where $\hat{N}_{\infty}=(T_\infty,w_\infty,H_{\infty,\opt}^{PM})$.
We will show that $\hat{\mu_{\infty}}$ is the local weak limit of $\hat{\mu_{n}}$. Call this extended space of tuples of graphs $\hat{\mathcal{G}_{\star}}$. 

Our metric between two members of $\hat{\mathcal{G}_{\star}}$ given by $\hat{G}_1=(G_1,w_1,H_1)$ and $\hat{G}_2=(G_2,w_2,H_2)$ where $H_i\subseteq E(G_i)$ is such that when we now consider an isomorphism $\nu:E(G_1)\rightarrow E(G_2)$, the distance between an edge $e_1\in E(G_1)$ and $\nu(e_1)\in E(G_2)$ is given by $\max\{|w_1(e_1)-w_2(\nu(e_1))|,|H_1(e_1)-H_2(\nu(e_1))|\}$. Note that the weights here also may be coupled appropriately between edges. 

The convergence argument will be presented in two parts: namely, the easier half and the harder half. In the easier half, a simple compactness argument over measures suffices. In particular, because of compactness any subsequence of probability measures $\hat{\mu_n}$ has a subsequence that converges to an involution invariant random matching on the planted PPIT. Using Skorokhod's theorem, we conclude that the weight of the minimum weight matching on $G_n$ is at least that of $H_{\infty,\opt}^{PM}$:
\begin{align}
 \liminf_{n\rightarrow \infty}\E[w_n(1,H_{n,\opt}^{PM}(1))]\geq \E[w_{\infty}(\phi,H_{\infty,\opt}^{PM}(\phi))]    \label{eqn:convergenceofminmatching_1}
\end{align}
Informally, this follows by contradiction. If $\liminf_n w_n(1,H_{n,\opt}^{PM}(1))$ were smaller than this, then the subsequence of sizes $n$ on which it converges to that smaller value would itself have a subsequence that converges to an involution invariant matching on the planted PPIT with that weight but this would contradict the optimality of $H_{\infty,\opt}^{PM}$. 

In the harder half, using $(w_{\infty}, H_{\infty,\opt}^{PM})$ we follow the strategy of \cite{moharrami2021planted,Aldous2001}. First, we construct an almost-perfect matching on $(G_n,w_n)$ with weight close to $\E[w_{\infty}(\phi, H_{\infty,\opt}^{PM}(\phi))]$. Then we fix this almost-perfect matching to make a perfect matching on $(G_n,w_n)$ without changing the weight too much. This proves that 
\begin{align}
    \limsup_{n\rightarrow \infty}\E[w_n(1,M_{n,\min}(1))]\leq \E[w_{\infty}(\phi,H_{\infty,\opt}^{PM}(\phi))]    \label{eqn:convergenceofminmatching_2}
\end{align}
Combining \eqref{eqn:convergenceofminmatching_1} and \eqref{eqn:convergenceofminmatching_2}, we get that 
\begin{align}
    \lim_{n\rightarrow \infty}\E[w_n(1,H_{n,\opt}^{PM}(1))]= \E[w_{\infty}(\phi,H_{\infty,\opt}^{PM}(\phi))]    \label{eqn:convergenceofminmatching_3}
\end{align}

This helps us establish the expected asymptotic fractional overlap which is just the expected fractional overlap of $H_{\infty,\opt}^{PM}$ in $T_{\infty}^{PM}$. Hence, we have the following theorem. 

\begin{theorem}
The random weak limit of $(G_n,w_n,H_n^*,H_{n,\opt}^{PM})$ is given by $(T_{\infty}^{PM}, w_{\infty}, H_{\infty}^*, H_{\infty,\opt})$.
\end{theorem}
\begin{proof}
Once we have \eqref{eqn:convergenceofminmatching_3}, we get that every subsequence of $\hat{\mu_n}$ has a further subsequence of measures that converges to some involution invariant matching (from compactness) $\hat{\mu_{\infty}}'$ such that this matching also has the same expected weight of the matching edge at the root as $H_{\infty,\opt}$, which implies from \Cref{claim:appendix_strict_inequality_optpm} that $\hat{\mu_{\infty}}'=\hat{\mu_{\infty}}$. 
\end{proof}

\subsection{The Easier Half: A Simple Compactness Argument}

As the first step toward the proof of the local weak convergence of $\hat{\mu_n}$ to $\hat{\mu}_{\infty}$, we show that for any sequence of $n$ that tends to $\infty$, there is a subsequence that converges weakly to some involution invariant random matching $\hat{\mu}_{\infty}'$ on the planted PPIT.  In symbols, for any sequence $(n_k)$, there is an involution invariant $\hat{\mu}_{\infty}'$ and a subsequence $(n_j)\subseteq (n_k)$ such that $\hat{\mu}_{n_j}\rightarrow \hat{\mu}_{\infty}'$.

By \cref{appendix_section:localweakconvergence}, we already know that $\mu_{n_k}\rightarrow \mu_{\infty}$: That is, the two models agree on their local distributions of weighted neighborhoods. Since $\mathcal{G}_*$ is a Polish space, the Prokhorov theorem implies that the sequence $\mu_{n_k}$ is tight, i.e., for every $\varepsilon>0$, there is a compact set $\mathcal{K}\subseteq \mathcal{G}_*$ such that $\p[N_{n_k,o}(1)\in \mathcal{K}]>1-\varepsilon$ (recall that $\mu_{n_k}$ is the law of $[N_{n_k,o}(1)]$). 
Define $\hat{\mathcal{K}}$ by appending $\{0,1\}$ to the edges of each member of $\mathcal{K}$. Since $\mathcal{K}$ is compact, so is $
\hat{\mathcal{K}}$.  Hence, we get that the sequence $\hat{\mu_{n_j}}$ is also tight and by Prokhorov's theorem, there is a further subsequence $n_j$ such that $\hat{\mu_{n_j}}\rightarrow \hat{\mu}_{\infty}'$ where $\hat{\mu_{\infty}}'$ is some random matching on the planted PPIT. Since involution invariance passes through the limit, $\hat{\mu_{\infty}}'$ is involution invariant. Note that we can invoke the Portmanteau theorem to show that $\E[w_{n_j}(\phi,M_{n_j,\min}(\phi))]$ converges to $\E[w_{\infty}(\phi,H_{\infty}'(\phi))]$.  We can also claim that $\max_t\eta_t$ where $t'$ is drawn according to a binomial random variable with $n_j$ trials and probability of success $c/n_j$ where we define $t=t'+1$ is uniformly integrable. So for our case, in particular, this implies that $w_{n_j}(\phi,M_{n_j,\min}(\phi))$ is uniformly integrable since the heaviest edge at the root gives an upper bound on the weight of the minimum weight matching edge at the root. 

But also, we can use the Skorokhod theorem to get that on an alternate probability space, $[\hat{N}_{n_j,o}(1)]\overset{\text{loc}}{\rightarrow} [\hat{N_{\infty,o}}] $ almost surely, where $[\hat{N}_{\infty,o}]\sim \hat{\mu_{\infty}}'$ and $\hat{N_{\infty}}'=(T_{\infty},w_{\infty},H_{\infty,\opt}')$. By the definition of local convergence, 
\begin{align}
    w_{n_j}(\phi, M_{n_j,\min}(\phi))\rightarrow w_{\infty}(\phi,H_{\infty}'(\phi)) \;\; \text{as $n\rightarrow \infty$ almost surely}
\end{align}
Using Fatou's lemma, we have that 
\begin{align}
    \liminf_{n_j\rightarrow \infty} \E[w_{n_j}(\phi, M_{n_j,\min}(\phi))]\geq \E[w_{\infty}(\phi, H_{\infty}'(\phi))]
\end{align}
This finishes the proof of the easier half. 
\subsection{The Harder Half}

We replicate most of the details of the harder half from \cite{moharrami2021planted} here. We are going to prove the inequality \eqref{eqn:convergenceofminmatching_2} in this subsection, and therefore that inequality can be replaced by equality to within an arbitrarily small error $\varepsilon>0$. The key idea is to construct a low weight matching on $(G_n,w_n)$ using $(G_\infty, w_{\infty},H_{\infty,\opt})$. In particular, we want the average weight of this matching to be arbitrarily close to $\E[w_{\infty}(\phi,H_{\infty,\opt}(\phi))]$ for large $n$.

Now, observe that intuitively speaking, $G_n$ with the planted matching  viewed from the planted directed edge $(1,1')$ corresponds to the doubly-rooted planted PPIT viewed from the root's planted edge $(\phi, 0)$ and $G_n$ viewed from an unplanted directed edge such as $(1,2)$ corresponds to the doubly-rooted planted PPIT viewed from an unplanted edge incident to the root, namely, $(\phi,i)$ where $i\in\N$ is arbitrary. 

Using this edge-centric viewpoint and following the approach of Aldous~\cite{Aldous2001}, we will assign possibly fractional values to the edges of $(G_n,w_n)$ such that the value assigned to the edge $e=\{i,j'\}\in E_n$ corresponds to the probability that $H_{\infty,\opt}(e)=1$, assuming its local neighborhood in $(G_n,w_n)$ is a realization of the planted PPIT. 

Consider the $n\times n$ matrix $Q_n$ where $q_{i,j'}$ is the value assigned to the edge $(i,j')\in E_n$. If these values corresponded exactly to probabilities, then $Q_n$ would be doubly-stochastic. Further, the odd set condition for Edmonds' Perfect Matching Polytope can be verified to hold~\cite{schrijver2003combinatorial} to conclude that $Q_n$ would be a fractional matching, i.e., an element of the matching polytope, with weight
\begin{align}
    w_n(Q_n)=\frac{1}{2}\sum_{i\in[n],j'\in[n]}q_{i,j'}w_n(i,j')
\end{align}
Since minimizing the weight is a linear programming problem, there is a vertex of this polytope, i.e., an honest matching $M({\pi})_{i,j'}$ if $j'=\pi(i)$ and $0$ otherwise for some permutation $\pi$, whose weight is less than or equal to $w_n(Q_n)$. Alternatively, we could use the extended Birkhoff theorem~\cite{vazirani2020extension} to write $Q$ as a convex combination of permutation matrices,
\begin{align}
    Q=\sum_{\pi}c_{\pi}M(\pi)
\end{align}
Then if we choose a random matching $\pi$ with probability $c_\pi$, the expected weight would be $w_n(Q_n)$. Finally, if $\frac{1}{n}w_n(Q_n)$ also converges to the expected weight of $H_{\infty,\opt}^{PM}$, then we would be done. 

All of this is almost true. As we will see, we define $Q_n$ by looking at a bi-infinite version of the planted PPIT, extending it in either direction from an edge~\cite{Aldous2001}. By looking at $(w_{\infty}, H_{\infty,\opt}^{PM})$ on large neighborhoods of this edge, we will obtain probabilities that almost, but not quite, sum to $1$, since the true partner of a vertex in $H_{\infty,\opt}^{PM}$ might be outside this neighborhood. As a result, $Q_n$ is almost doubly-stochastic in a certain sense. We then build an almost perfect matching with weight close to that of $H_{\infty,\opt}^{PM}$ and then, by swapping a tiny fraction of edges, convert it into a perfect matching without increasing the weight very much. At this point in the proof, we can use lemmas in \cite{Aldous2001} virtually unchanged. 

\subsubsection{The Bi-Infinite Planted PPIT}

As the first step towards the proof of the harder half, we study the viewpoint from an edge (switched from a vertex), i.e., a doubly rooted infinite version of the PPIT - 1) a random unplanted edge - $\{\phi,i\}$, 2) a random planted edge - $\{\phi,0\}$. The ideas from Sections $F.2.1$ and $F.2.2$ of \cite{moharrami2021planted} apply in essentially the same way here. Define the PPIT rooted at $0$ in $T_{\infty}^{PM}$ to be $T_u$ and the subtree of the PPIT rooted at $0$ to be $T_p$.

That is, for the edge $\{\phi, 0\}$, intuitively, its local neighborhood looks like there are two $T_p$ trees separately attached to $\phi$ and $0$. For a uniformly chosen unplanted edge which we just call $\{\phi,i\}$, its neighborhood looks like there are two $T_u$ trees separately attached to $\phi$ and $i$. All the edges have weights given by i.i.d. $\Exp(1)$ random variables. We can define maps $\psi|_p$ from the planted PPIT with second root $0$ to $T_p^{\leftrightarrow}$ and $\psi|_u$ from the planted PPIT with second root connected to $\phi$ by an unplanted edge.

The next part is to unfold the planted $(G_n,H_n^\star)$ like a tree from the viewpoint of an edge which is done via an unfolding map. Let $T_u^{\leftrightarrow}$ denote the doubly rooted tree
at $\{-\phi,+\phi\}$ with two independent copies of $T_u$ denoted by $T_u^-$ and $T_u^+$. Similarly, define $T_p^{\leftrightarrow}$ to be the doubly rooted tree
at $\{-\phi,+\phi\}$ with two independent copies of $T_p$ denoted by $T_p^-$ and $T_p^+$. We introduce the notation as in \cite{moharrami2021planted} where $G^{\leftrightarrow }_.=(V^{\leftrightarrow }_.,E^{\leftrightarrow }_.,H^{\leftrightarrow }_.,(-\phi,+\phi))$ is a bi-infinite tree.  Further, define $G_{.,B,H}^{\leftrightarrow}$ to be the induced subgraph where the number of unplanted children is restricted to at most $B$ and the depth of the nodes is $H$ or $H+1$ depending on whether the node is a planted child or not at that depth.

\subsubsection{The Unfolding Map}

Having described the PPIT from the perspective of an edge, we can use the same viewpoint in our planted graph $G_n$. This is done via an unfolding map that unfolds $(G_n,w_n)$ viewed from a planted or an unplanted edge. The exposition is essentially the same for us apart from the fact that our unplanted edge is chosen uniformly at random among the unplanted edges in $G_n$. 

The unfolding map resembles an exploration process even here where at most $B$ (or $B+1$) children are exposed at each level of the exploration process. The objective is to construct $U_{B,n}^{\leftrightarrow}(i,j)$ for some random edge $\{i,j\}$. This edge will be either a random unplanted edge or a random planted edge. The exploration process in constructing $U_{B,n}^{\leftrightarrow}(i,j)$ is exactly the same as in \cite{moharrami2021planted} in Section $F.2.2$. $U_{B,n}^{\leftrightarrow}(i,j)$ is constructed until all the vertices in $V_n$ are revealed. Hence, a mapping can be constructed between the vertices in the random variable $U_{B,n}^{\leftrightarrow}(i,j)$ and vertices in the bi-infinite PPIT. We now state the main lemma, whose proof follows in the same vein as in \cite{moharrami2021planted}. The two measures which arise from this construction are denoted by $\mu_{n,u,B,H}(\cdot)$ and $\mu_{n,p,B,H}(\cdot)$ based on the edge $\{i,j\}$ being unplanted or planted. The corresponding measures on $T_u^{\leftrightarrow}$ and $T_p^{\leftrightarrow}$ are given by $\mu_{u,B,H}(\cdot)$ and $\mu_{p,B,H}(\cdot)$, respectively. The only difference in our setting is that we do not need to worry about the weights on the edges since they are i.i.d. $\Exp(1)$. Then we have that

\begin{lemma}
 For any fixed $B,H\in \mathbb{N}_+$, 
 \begin{align}
  \mu_{n,u,B,H}(\cdot) &\rightarrow    \mu_{u,B,H}(\cdot)\\
  \mu_{n,p,B,H}(\cdot) &\rightarrow    \mu_{p,B,H}(\cdot)
 \end{align}
\end{lemma}

\subsubsection{Assigning Values to the Edges of \texorpdfstring{$(G_n,w_n)$}{(G\string_n, w\string_n)}}
Now, we assign fractional values to the edges in $(G_n,w_n)$ using the unfolding map. That is, we use the local neighborhood of the corresponding bi-infinite PPIT for this task. We skip the details again as the exposition is exactly the same as in \cite{moharrami2021planted} in Section $F.2.3$. Toward assigning values to the edges in $(G_n,w_n)$, we need to use the mappings $\psi|_u$ and $\psi|_p$ for mapping between the doubly rooted PPIT and the bi-infinite trees along with the unfolding map between $T_u^{\leftrightarrow}, T_p^{\leftrightarrow}$ and $G_n$. The idea is to use the inverse map of $\psi|_.$ and map the edge $\{-\phi,+\phi\}$ to the corresponding edge on the PPIT. This gives us a function $g:[0,\infty)^{E^{\leftrightarrow}}\rightarrow [0,1]$ which can be further used to assign fractional values to the edges of $(G_n,w_n)$ by conditioning on its neighborhood. The function $g$ can be thought of as the assigned probability that the edge is in the matching.  We skip the technicalities of $g$ since it is the same argument as in \cite{moharrami2021planted} and mention the main lemma that we need for which we define the discrimination factor $\chi(Q_n)$ for the matrix $Q_n$ defined using $g$.  We have that 
\begin{align}
    \chi(Q_n)=\frac{1}{n}\sum_{i=1}^{n}\left|1-\sum_{j=1}^n q_{i,j}\right |
\end{align}
The intuition is that $\E[\chi(Q_n)]\rightarrow 0$ and 
\begin{align}
    \frac{1}{n}\E[\sum_{i,j}q_{i,j} w_n(i,j)]\approx \E[w_\infty(\phi, H_{\infty,\opt}^{PM}(\phi))] 
\end{align}
as $Q_n$ should essentially start behaving like a doubly stochastic matrix, as stated in the next lemma.

\begin{lemma}
\label{appendix_lem:Qcloseto0}
\begin{enumerate}
    \item For any $\varepsilon>0$, there is an $B_0, H_0, n_0$ such that for all $B>B_0,H>H_0,n>n_0$ we have that $\E[\chi(Q_n)]<\varepsilon$. In other words, 
\begin{align}
    \limsup_{B\rightarrow \infty} \limsup_{H\rightarrow \infty} \limsup_{n\rightarrow \infty} \E[\chi (Q_n)]=0
\end{align}
\item For any $\delta>0$, there is an $n_0$ such that for all $n>n_0$, the average expected cost of $Q_n$ is in the $\delta$ neighborhood  of the cost of $H_{\infty,\opt}^{PM}$ on the PPIT for all $B$ and $H$. That is,
\begin{align}
 \limsup_{n\rightarrow \infty }\frac{1}{n}\E[\sum_{i,j}q_{i,j}w_n(i,j)]=\E[w_{\infty}(H_{\infty,\opt}^{PM}(\phi),\phi)]   \;\;\; \text{for all $B$ and $H$}
\end{align}
\end{enumerate}
\end{lemma}

\subsubsection{Construction of the Matching}

Finally, we are going to give the precise construction of the low cost matching on $(G_n,w_n)$ and prove \eqref{eqn:convergenceofminmatching_2}. By \cref{appendix_lem:Qcloseto0}, we know that $Q_n$ becomes arbitrarily close to a doubly-stochastic matrix, i.e., $\chi(Q_n)$ becomes arbitrarily close to $0$ with high probability. Now, using $Q_n$ for sufficiently large $n$, we construct a low cost partial matching which matches most of the vertices and leaves a small fraction of vertices isolated. This is done by having an equivalent of Proposition $7$ in \cite{aldous1992asymptotics}. Then we use a version of Proposition $9$ in \cite{aldous1992asymptotics} and swap some of the edges to obtain a perfect matching on $(G_n,w_n)$ while keeping the cost almost the same. On the rare occasions that we fail to either construct the partial matching or swap the edges, we use $H_n^\star$. Since these events are rare, the use of the planted matching won't affect the total cost. 

Let us begin by describing how to construct a partial matching using an almost doubly stochastic matrix. Our approach is slightly different form the approach described in \cite{moharrami2021planted}.  We say that $Q_n$ is an almost doubly-stochastic matrix if its discrimination factor is close enough to $0$, or more precisely, if $\chi(Q_n)<1/200$. We say $\nu_n:E_n\rightarrow \{0,1,\phi\}$ is a $(1-\theta)$ partial matching if vertices in $U(\nu_n)=\{i\in[n]:\nu_n(i,j')=1 \text{ for some } j'\in[n]\}$ are matched to different vertices in $[n]$ and $|U(\nu_n)|\geq (1-\theta)n$.

We use the perfect matching polytope theorem of Edmonds~\cite{schrijver2003combinatorial} which has the following conditions for edge weights $x_e$ for $e\in E$ for a graph $G=(V,E)$:
\begin{align*}
    x_e&\geq 0 \;\;\;\;\;\;\; \forall e\in E\\
    \sum_{e\ni v} x_e &=1\;\;\;\;\;\;\; v\in V\\
    \sum_{e\in E(S)} x_e &\leq \frac{|S|-1}{2} \;\;\;\;\;\;\; \text{for odd set $S\subset V$}
\end{align*}
The theorem states that if all of the above conditions are satisfied by $x_e$, then $x_e$ can be written as a convex combination of perfect matchings in $G$. If the second inequality is relaxed to $\sum_{e\ni v} x_e \leq 1$, then we get that $x_e$ can be written as a convex combination of matchings in $G$. First, we claim that $Q_n$ satisfies the odd set condition for the matching polytope because the unfolding map always preserves the planted edges which form a perfect matching. Now, 
since the second inequality in Edmonds' condition is almost satisfied, we first state its implication. 

\begin{proposition}[\cite{aldous1992asymptotics}, Proposition $7$]
\label{appendix_harderhalf_construct_prop_1}
Let $Q_n=[q_{i,j'}]$ and $w_n=[w_{n}(i,j')]$ be given non-random $n\times n$ matrices with $0$ diagonals. Suppose $200\chi (Q_n)\leq \theta\leq 1$. Then there exists a random partial matching $M_n$ such that 
\begin{align*}
   \E[\sum_{i\in D(M_n)}q_{i,M_n(i)}w_n(i,M_n(i))]&\leq \sum_{i\in[n]} \sum_{j'\in[n]}q_{i,j'}w_n(i,j')\\
  \p[|M_n|\geq (1-\theta)n]&\geq 1-\frac{3\chi(Q_n)}{\theta} 
\end{align*}
where $D(M_n)$ denotes the vertices matched under $M_n$. More specifically, there exists a deterministic  $(1-\theta)$ partial matching $\nu_n$, i.e., $\nu_n$ covers $(1-\theta)$ fraction of the vertices such that
\begin{align*}
    \sum_{i\in U(\nu_n)} q_{i,\nu_n(i)}w_n(i,\nu_n(i))\leq \left(1+4\sqrt{\chi(Q_n)/{\theta}}\right) \sum_{i\in[n]} \sum_{j'\in [n]}  q_{i,j'}w_n(i,j')
\end{align*}
where $U(\nu_n)$ denotes the vertices matched under $\nu_n$. 
\end{proposition}
\begin{proof}
Starting from $Q_n$, we normalize it as follows: Define a new matrix $A_n=[a_{i,j}]$ and $d_i=\sum_{e\ni i}q_e$ such that 
\begin{align*}
  a_{i,j}=  \frac{q_{i,j}}{\max\{1,d_i\}\cdot \max\{1,d_j\}}
\end{align*}
The rest of the steps are similar to the proof of Proposition $7$ in \cite{aldous1992asymptotics} where the only difference is now we apply Edmonds' matching polytope theorem and verify that the odd set condition is still satisfied for $A_n$.
\end{proof}

Next, we patch the partial matching $\nu_n$ given by the above proposition (which exists for almost all realizations of the edge weights and $Q_n$) to construct a perfect matching without distorting the expected cost and the given partial matching too much. Aldous suggests the greedy algorithm to do that. In our planted setting which is different from that of \cite{moharrami2021planted}, the idea is to simply try to create a perfect matching (from the partial perfect matching of size $(1-\theta)n$) by trying to add planted and unplanted edges adjacent to vertices outside. Since our weights are all i.i.d., it suffices to show that this results in the addition of $f(\theta) n$ edges (we even ignore the edges removed from the matching we get from \cref{appendix_harderhalf_construct_prop_1}) where $f(\theta)\rightarrow 0$ as $\theta\rightarrow 0$. Fortunately, we can always patch new edges and create a new perfect matching owing to the planted perfect matching $H_n^\star$, but we need the edges from $G(n,c/n)$ adjacent to vertices outside the partial perfect matching to show that the patching error is small. We state the proposition from \cite{aldous1992asymptotics} (Proposition $9$) adapted to our setting now.

\begin{proposition}
\label{appendix_harderhalf_construct_prop_2}
Fix $0<\theta<1/10$, and let $k=\lfloor \theta n\rfloor$. Let $w_n=w_n(i,j')$ denote the matrix of the edge weights. Let $\nu_n$ denote a $1-\theta$ partial matching on $V_1\subset V(G_n)$. Then there exist a partial matching $\nu_n'$ that matches the vertices in $V_2=V(G_n)\setminus V_1$, such that $\nu_n(V_1)\cup \nu_n'(V_2)$ contains a perfect matching, and events $\Omega_n$ with $\p[\Omega_n^c]\rightarrow 0$ such that
\begin{align}
    \limsup_{n\rightarrow \infty} \frac{1}{n}\E\left[\mathds{1}_{\Omega_n}\sum_{i:v_i\in V_2}w_n(i,\nu_n'(i)) \right]\leq f(\theta)
\end{align}
for $f(\theta)\rightarrow 0$ as $\theta\rightarrow 0$.
\end{proposition}
\begin{proof}
We only sketch the proof here where the main idea is to show that conditioning on the partial matching of size $(1-\theta)n$ and fixing which edges are planted among them, we can use the conditional independence of the rest of the graph to patch the rest of the vertices in $V_2$ to get a perfect matching. Since the edge weights are i.i.d., it is sufficient to show that the expected size of this patched set of edges is at most $f(\theta)n$, where it will be possible to choose $f(\theta)=C\theta^{1/5}$ for some absolute constant $C$.   

The idea is to observe that $\nu_n\Delta H_n^*$ is a union of alternating cycles and $k$ augmenting paths where $H_n^*$ was the planted perfect matching, where $k\leq \theta n/2$. Divide each augmenting path into blocks containing $T$ planted edges (if possible) for $T=\frac{1}{\varepsilon^4}$ for some small constant $\varepsilon$. Hence each such path has one remainder block containing fewer than $T=O(\varepsilon)$ planted edges. We patch these remainder blocks including the edges in $H_n^\star$ and this causes an addition of at most $O(\theta nT/2)=O(\varepsilon n)$ edges where we will choose $\varepsilon=\theta^{1/5}$. 

The next part will be to patch the blocks at their ends using unplanted edges. So for that purpose, we construct a random directed graph with blocks as vertices (now splitting each block into two parts, one corresponding to the odd sequence and the other to the even sequence). Make a directed edge between blocks (of different types) if there exists an unplanted edge between their tails. Then, with high probability it can be established that each block is part of some directed cycle after which we shave off the corresponding tails of each block and the cycle ensures an extension of $\nu_n$ using unplanted edges. It can be established that the number of additional edges needed in this patching operation is at most $Cn\theta^{1/5} $ for an absolute constant $C$.
\end{proof}
It remains to combine \cref{appendix_harderhalf_construct_prop_1} and \cref{appendix_harderhalf_construct_prop_2} to construct a perfect matching on the entire graph. This is done in the same way as in Lemma $20$ and Lemma $21$ of Section $G$ in \cite{moharrami2021planted}. Observe that in our case, since the planted edges have $\exp(1)$ weights that are independent, the random variable given by the average weight of the planted perfect matching is uniformly integrable.

\end{document}